\UseRawInputEncoding

\documentclass[11pt,a4paper,reqno]{amsart}

\usepackage{setspace}
\usepackage{fullpage}
\usepackage{datetime}
\usepackage{xcolor}

\usepackage{enumitem}
\usepackage{amsmath}
\usepackage{amsfonts}
\usepackage{amssymb}
\usepackage{graphicx}
\usepackage{algorithm}
\usepackage{algpseudocode}
\usepackage{subcaption}
\usepackage{mathrsfs}
\usepackage{mathtools}
\usepackage{hyperref}
\usepackage[margin=2.5cm]{geometry}
\usepackage{tikz}
\usetikzlibrary{fit}
\usetikzlibrary{shapes, positioning, arrows.meta}
\usepackage[normalem]{ulem}

\usepackage{cite}
\allowdisplaybreaks[1]
\usepackage[abbrev,msc-links,backrefs]{amsrefs}
\algrenewcommand\algorithmicrequire{\textbf{Input:}}
\algrenewcommand\algorithmicensure{\textbf{Output:}}
\newtheorem{theorem}{Theorem}[section]
\newtheorem{lemma}[theorem]{Lemma}

\newtheorem{definition}[theorem]{Definition}
\newtheorem{corollary}[theorem]{Corollary}
\newtheorem{fact}[theorem]{Fact}
\newtheorem{question}[theorem]{Question}

\newcommand{\HH}{\mathcal H}

\newcommand{\abs}{\mathrm{abs}}

\newcommand{\col}{\mathrm{col}}

\title{Transversal structures and universality in randomly perturbed graph systems}
\author[W.~Li]{Wencong Li$^{\dag}$}
\author[B.~Liu]{Bin Liu$^{\dag}$}
\author[Y.~Chang]{Yulin Chang$^{\ddag}$}

\begin{document}
	
	\maketitle
	
	\renewcommand{\thefootnote}{}
	\footnotetext{\hspace{2em}This research is partially supported by Natural Science Foundation of Shandong Province (ZR2026MS0029) and Natural Science Foundation of China (12201352).}
	
	\footnotetext{\hspace{2em}$^{\dag}$School of Mathematics Sciences,
		Ocean University of China, Qingdao, 266100, China
		(wcli@stu.ouc.edu.cn,\linebreak~binliu@ouc.edu.cn).}
	
	\footnotetext{\hspace{2em}$^{\ddag}$Corresponding author.
		School of Mathematics Sciences, Ocean University of China,
		Qingdao, 266100, China (ylchang@ouc.edu.cn).}
	
	\begin{abstract}
		A graph system is a family $\mathcal G=\{G_i:i\in[m]\}$ of graphs on the same vertex set $V=[n]$, where each $i\in[m]$ represents a color. A subgraph $H$ is called a transversal of $\mathcal G$ if there exists a bijection $\phi:E(H)\to[m]$ such that $e\in E(G_{\phi(e)})$ for every $e\in E(H)$. We introduce two models of randomly perturbed graph systems, in which each $G_i$ is augmented either by an independent random graph $R_i$ or by a common random graph $R$. For every fixed $\alpha\in(0,1/2)$, we show that under the condition $\delta(G_i)\ge\alpha n$ for every $i\in[m]$, the optimal perturbation probabilities for the existence of transversal Hamilton cycles ($m=n$) and transversal perfect matchings ($m=n/2$) are of orders $n^{-2}$ and $n^{-1}$ in the independent and shared perturbation models, respectively. At the same perturbation orders, for every fixed $\varepsilon>0$, we establish lower bounds of $n^{(2\alpha-\varepsilon)n}$ and $n^{(\alpha-\varepsilon)n}$ on the numbers of distinct transversal Hamilton cycles and perfect matchings, respectively, with asymptotically optimal leading exponents. We also prove that the optimal perturbation probability for Hamilton-universality ($m=n$) is of order $n^{-1}$ in both models, guaranteeing the simultaneous realization of all prescribed Hamilton cycle patterns, including those with repeated colors, with high probability. We further establish transversal vertex-pancyclicity and the existence of transversal cycle factors with prescribed cycle lengths and color sets, provided that each cycle has linear length. Our results extend the classical results of Bohman, Frieze, and Martin and of Krivelevich, Kwan, and Sudakov on randomly perturbed graphs to graph systems.
	\end{abstract}
	
	\date{\today}
	
	\maketitle
	
	{\bf Keywords:} graph systems, random perturbations,
	transversal Hamilton cycles, transversal perfect matchings,
	absorption method
	\section{Introduction}
	A central theme in extremal graph theory is to determine conditions that force spanning structures, with \textit{perfect matchings} and \textit{Hamilton cycles} being two fundamental examples. A perfect matching in a graph $G=(V,E)$ is a collection of pairwise vertex-disjoint edges covering $V$, whereas a Hamilton cycle is a cycle containing every vertex of $G$. Despite their simple definitions, the two structures differ substantially from an algorithmic perspective. The existence of a perfect matching is characterized by Hall's theorem~\cite{Hall_1935} for bipartite graphs and by Tutte's theorem~\cite{Tutte_1947} for general graphs; moreover, a perfect matching can be found in polynomial time whenever one exists~\cite{Edmonds_1965}. In contrast, Hamiltonicity is NP-complete~\cite{Karp_1972} in general, motivating the study of structural conditions that guarantee Hamilton cycles. A cornerstone of this problem is Dirac's theorem~\cite{Dirac_1952}, which states that every graph $G$ on $n\geq 3$ vertices with minimum degree $\delta(G)\geq n/2$ contains a Hamilton cycle; in particular, when $n$ is even, $G$ contains a perfect matching.
	
	\subsection{Rainbow spanning structures in graph systems}
	Rainbow structures in graph systems have received considerable attention
	in recent years. For instance, one might look for rainbow structures for matchings~\cite{JoosKim,Kupa_2023,Lu2022Rainbow,Lu2023Better,Montgomery2022}, cycles~\cite{Aharoni,JoosKim,Bradshaw,BradshawHalaszStacho,Cheng_2025,ChengWangZhao}, and pancyclicity~\cite{Bradshaw,ChengWangZhao}. 
	For a positive integer $m$, write $[m]\coloneqq\{1,\ldots,m\}$. A \emph{graph system} is a family $\mathcal{G}=\{G_i:i\in[m]\}$ of not necessarily distinct graphs on the same vertex set $V=[n]$, where each index of $[m]$ is regarded as a \emph{color}. A \emph{color assignment} for a graph $H$ with $V(H)\subseteq V$ and $|E(H)|\le m$ is an injection $\phi:E(H)\to[m]$ such that $e\in E(G_{\phi(e)})$ for every $e\in E(H)$. We say that $H$ is \emph{rainbow} if it admits a color assignment. When $|E(H)|=m$, the color assignment $\phi$ is necessarily bijective, so every prescribed color is used exactly once; such an $H$ is also called a \emph{transversal}. In particular, a transversal Hamilton cycle uses all $n$ colors of a system with $m=n$, while a transversal perfect matching uses all $n/2$ colors of a system with $m=n/2$ when $n$ is even. 
	A transversal analogue of Dirac's theorem was conjectured by Aharoni et al.~\cite{Aharoni}. Cheng, Wang, and Zhao~\cite{ChengWangZhao} proved an asymptotic version, and Joos and Kim~\cite{JoosKim} subsequently confirmed the conjecture in full.
	\begin{theorem}[\cite{JoosKim}]\label{JK_RHC}
		Let $n\in\mathbb N$ and $n\geq 3$. Suppose that $\mathcal G=\{G_i:i\in[n]\}$ is a graph system on the same vertex set $V=[n]$ with $\delta(G_i)\geq n/2$ for every $i\in[n]$. Then $\mathcal G$ contains a transversal Hamilton cycle.
	\end{theorem}
	Joos and Kim also established the corresponding result for perfect matchings.
	\begin{theorem}[\cite{JoosKim}]\label{JK_RPM}
		Let $n\in\mathbb N$ and $n\geq 2$ even. Suppose that $\mathcal G=\{G_i:i\in[n/2]\}$ is a graph system on the same vertex set $V=[n]$ with $\delta(G_i)\geq n/2$ for every $i\in[n/2]$. Then $\mathcal G$ contains a transversal perfect matching.
	\end{theorem}
	
	Beyond Hamiltonicity, rainbow cycles of prescribed
	lengths in graph systems have also been investigated.
	A graph system $\mathcal G=\{G_i:i\in[n]\}$ on
	$V=[n]$ is \emph{transversal pancyclic} if it
	contains a rainbow cycle of every length
	$3\le\ell\le n$. It is \emph{transversal vertex-pancyclic} if, for every vertex $v\in V$
	and every integer $3\le\ell\le n$, it contains
	a rainbow cycle of length $\ell$ passing through $v$.
	Clearly, transversal vertex-pancyclicity implies
	both transversal pancyclicity and transversal
	Hamiltonicity.
	Cheng, Wang, and Zhao~\cite{ChengWangZhao}
	proved the existence of rainbow cycles of every
	length from $3$ to $n-1$ under the minimum degree
	condition $\delta(G_i)\ge(n+1)/2$ for every
	$i\in[n]$. Li, Li, and Li~\cite{LiLiLi_2023} subsequently established the following transversal vertex-pancyclic result.
	
	\begin{theorem}[{\cite[Theorem 1.5]{LiLiLi_2023}}]
		\label{thm:LLL-vertex-pancyclic}
		Let $\mathcal G=\{G_i:i\in[n]\}$ be a graph system
		on the same vertex set $V=[n]$ satisfying
		$\delta(G_i)\ge(n+1)/2$ for every $i\in[n]$.
		Then $\mathcal G$ is transversal vertex-pancyclic.
	\end{theorem}
	Li, Li, and Li~\cite{LiLiLi_2024} further showed that the Dirac-type condition $\delta(G_i)\ge n/2$ for every $i\in[n]$ guarantees transversal pancyclicity, except when $n$ is even and every graph in the system is a copy of $K_{n/2,n/2}$.
	
	Several subsequent works have extended transversal versions of classical spanning theorems. Bradshaw~\cite{Bradshaw} obtained transversal analogues of bipancyclicity and perfect matching results for dense balanced bipartite graph systems. Montgomery, M\"uyesser, and Pehova~\cite{Montgomery2022} established transversal versions of results on factors and spanning trees. Cheng, Han, Wang, and Wang~\cite{ChengHanWangWang_2023} investigated rainbow clique-factors and perfect matchings in graph and hypergraph systems. More generally, Gupta et al.~\cite{GuptaHamannMuyesserParczykSgueglia_2023} developed a framework for transversal versions of Dirac-type theorems.
	
	Beyond existence, counting and robustness
	questions have also received considerable
	attention.
	Bradshaw, Halasz, and
	Stacho~\cite{BradshawHalaszStacho}
	established factorial lower bounds for transversal
	Hamilton cycles and analogous counting results
	for transversal perfect matchings.
	Here, a transversal includes its color assignment,
	so distinct transversals need not correspond to
	distinct underlying edge sets.
	Anastos and Chakraborti~\cite{AnastosChakraborti}
	obtained stronger counting results for transversal
	Hamilton cycles and studied robustness under
	random edge sparsification.
	Cheng and Staden~\cite{ChengStaden_2025}
	established stability results for transversal
	Hamilton cycles and paths.
	In a different random setting, Ferber, Han, and
	Mao~\cite{FHM_2024} established local resilience
	results for transversal Hamilton cycles and
	perfect matchings in systems of independent
	binomial random graphs.
	For a broader account of transversal structures,
	see the survey of Sun, Wang, and Wei~\cite{Sun2026}.
	
	For an integer $t\ge0$, a \emph{color word} of length $t$ over $[m]$ is a map $\chi:[t]\to[m]$. We identify $\chi$ with the sequence $(\chi(1),\ldots,\chi(t))$ and allow colors to repeat. The unique word of length zero is the empty word. A \emph{Hamilton cycle pattern} is a color word $f:[n]\to[m]$ of length $n$. A cycle $C=v_1v_2\cdots v_nv_1$ \emph{realizes} $f$ in $\mathcal G$ if $v_iv_{i+1}\in E(G_{f(i)})$ for every $i\in[n]$, where $v_{n+1}=v_1$. We say that $\mathcal G$ is \emph{Hamilton-universal} if it realizes every Hamilton cycle pattern $f:[n]\to[m]$. Unlike a transversal Hamilton cycle, which requires a bijective assignment of colors when $m=n$, Hamilton-universality requires the realization of every prescribed pattern, including those with repeated colors. Bowtell, Morris, Pehova, and Staden~\cite{BowtellMorrisPehovaStaden_2025} proved that, for every fixed $\varepsilon>0$ and all sufficiently large $n$, every graph system $\mathcal G=\{G_i:i\in[m]\}$ on $[n]$ satisfying $\delta(G_i)\ge(1/2+\varepsilon)n$ for every $i\in[m]$ is Hamilton-universal. More recently, Christoph, Martinsson, and Milojevi\'c~\cite{ChristophMartinssonMilojevic_2025} established a corresponding result for random graph systems, showing that there exists an absolute constant $C>0$ such that, if $R_1,\ldots,R_n$ are independent samples of $G(n,p)$ with $p\ge C\log n/n$, then w.h.p.\ the graph system $\mathcal R=\{R_i:i\in[n]\}$ is Hamilton-universal. The study of Hamilton-universality has also been extended to powers of Hamilton cycles. Heath, Hyde, Morrison, and Ogden~\cite{HeathHydeMorrisonOgden_2025} established minimum degree conditions guaranteeing the realization of arbitrary prescribed color patterns, including those with repeated colors.

	The preceding results highlight the role played by minimum degree conditions in guaranteeing transversal structures and universality properties in graph systems. However, for any fixed $\alpha\in(0,1/2)$, the condition $\delta(G_i)\ge\alpha n$ for every $i\in[m]$ does not suffice to guarantee the existence of transversal Hamilton cycles or transversal perfect matchings, nor to ensure Hamilton-universality, even when all members of the system are identical. This naturally raises the question of whether a sparse random perturbation can circumvent such deterministic obstructions.
	
	\subsection{Random perturbations of dense graphs}
	We write $G(n,p)$ for the binomial random graph on $[n]$, in which every pair of vertices forms an edge independently with probability $p$. An event holds \emph{with high probability} (or \textit{w.h.p.}, for short) if its probability tends to $1$ as $n\to\infty$. The theory of random graphs originated in the work of Erd\H{o}s and R\'enyi~\cite{Erdos_1960}. The order of the threshold for Hamiltonicity in $G(n,p)$ is $\log n/n$, as established through the work of P\'osa~\cite{P_1976} and Kor\v{s}unov~\cite{Kors}. This result was later refined by Koml\'{o}s and Szemer\'{e}di~\cite{KS1983} and independently by Bollob\'as~\cite{Bollobas_1984}. For even $n$, the threshold for a perfect matching is $p=\log n/n$, by a classical result of Erd\H{o}s and R\'enyi~\cite{Erdos_1966}. 
	
	Bohman, Frieze, and Martin~\cite{BFM_2003}
	introduced the model of a \emph{randomly perturbed graph},
	in which a deterministic graph $G$ is augmented by
	an independent random graph $R\sim G(n,p)$ on the
	same vertex set. Their Hamiltonicity theorem shows
	that a linear expected number of random edges suffices
	when $G$ has linear minimum degree.
	\begin{theorem}[\cite{BFM_2003}]
		\label{thm:BFM}
		For every $\alpha>0$, there exists $C=C(\alpha)>0$ such that the following holds. If $G$ is an $n$-vertex graph with $\delta(G)\ge\alpha n$ and $R\sim G(n,C/n)$ is a random graph on the same vertex set, then w.h.p. $G\cup R$ contains a Hamilton cycle.
	\end{theorem}
	
	For even $n$, taking alternate edges of a Hamilton cycle yields a perfect matching. Consequently, Theorem~\ref{thm:BFM} immediately implies the following.
	\begin{corollary}[\cite{BFM_2003}]
		\label{cor:uncolored-perfect-matching}
		For every $\alpha>0$, there exists $C=C(\alpha)>0$ such that the following holds for even $n$. If $G$ is an $n$-vertex graph with $\delta(G)\ge\alpha n$ and $R\sim G(n,C/n)$, then w.h.p. $G\cup R$ contains a perfect matching.
	\end{corollary}
	This is also a special case of the general theory of perfect $H$-tilings in randomly perturbed dense graphs developed by Balogh, Treglown, and Wagner~\cite{BTW_2019}, where a perfect $H$-tiling is a family of vertex-disjoint copies of $H$ covering every vertex (with $H=K_2$ corresponding to a perfect matching).
	
	Beyond Hamiltonicity, one may ask whether the
	perturbed graph contains cycles of every possible
	length. A graph on $n$ vertices is \emph{pancyclic}
	if it contains a cycle of every length
	$3\le\ell\le n$. Krivelevich, Kwan, and
	Sudakov~\cite{KKS_2016} obtained the following
	pancyclic strengthening of Theorem~\ref{thm:BFM}.
	\begin{theorem}[{\cite{KKS_2016}}]
		\label{thm:KKS-pancyclic}
		For every $\alpha>0$, there exists $C=C(\alpha)>0$ such that the following holds. If $G$ is an $n$-vertex graph with $\delta(G)\ge\alpha n$ and $R\sim G(n,C/n)$, then w.h.p. $G\cup R$ is pancyclic.
	\end{theorem}
	
	These results show that a linear expected number of random edges suffices to guarantee Hamilton cycles, perfect matchings, and pancyclicity in graphs with any fixed positive linear minimum degree. This naturally raises the question of whether analogous phenomena persist in graph systems,
	where the edges of a desired spanning structure must be assigned distinct colors from the corresponding graphs.
	\begin{question}\label{que:degree-graph-systems}
		Let $\mathcal G=\{G_i:i\in[m]\}$ be a graph system on the same vertex set $V=[n]$. Given a property $\mathcal P$ of graph systems, what conditions on the deterministic graphs and what order of random perturbation suffice to guarantee that the randomly perturbed graph system satisfies $\mathcal P$ with high probability?
	\end{question}
	
	In particular, we are interested in graph systems satisfying $\delta(G_i)\ge\alpha n$ for every $i\in[m]$, where $\alpha>0$ is fixed, and in determining the optimal order of the random perturbation required for various spanning structures. In this paper, we investigate Question~\ref{que:degree-graph-systems} for two fundamental spanning structures, namely transversal Hamilton cycles and perfect matchings, under two natural random perturbation models: independent perturbations and a shared perturbation. For these structures, we establish both existence and counting results. Beyond these fundamental cases, we further prove transversal vertex-pancyclicity and the existence of transversal spanning structures consisting of long cycles with prescribed cycle lengths and color sets. Furthermore, we demonstrate that a linear expected total number of random edges suffices in both models and determine the optimal perturbation orders up to constant factors. We also establish Hamilton-universality, showing that a random perturbation of order $1/n$ in each graph suffices to realize all Hamilton cycle patterns simultaneously with high probability. This perturbation order is also optimal up to constant factors. Our models and main results are presented in the next section.
	\section{Our Results}
	\label{sec:main-results}
	\subsection{Two perturbation models}
	Fix $\alpha\in(0,1)$, and let $\mathcal G=\{G_i:i\in[m]\}$ be a graph system on the same vertex set $V=[n]$ satisfying $\delta(G_i)\ge\alpha n$ for every $i\in[m]$. A \emph{randomly perturbed graph system} is obtained by augmenting the graphs in $\mathcal G$ with random edges. We introduce and study two perturbation models, depending on whether the random edges are added independently to each color graph or shared by all colors.
	
	\smallskip
	\noindent
	\textbf{Model A: independent perturbations.}
	Let $R_1,\ldots,R_m$ be independent samples of $G(n,p)$ on $V=[n]$. The resulting randomly perturbed graph system is $\mathcal{H}_{\mathrm{A}}=\{G_i\cup R_i:i\in[m]\}$.
	
	\smallskip
	\noindent
	\textbf{Model B: a shared perturbation.}
	Let $R\sim G(n,p)$ be a random graph on $V=[n]$. The resulting randomly perturbed graph system is $\mathcal{H}_{\mathrm{B}}=\{G_i\cup R:i\in[m]\}$. In particular, every edge of $R$ may be assigned any color in $[m]$.
	
	\smallskip
	
	In this paper, we address Question~\ref{que:degree-graph-systems} for two fundamental transversal spanning structures, namely Hamilton cycles and perfect matchings, under both perturbation models. For $\alpha\ge 1/2$, Theorems~\ref{JK_RHC} and~\ref{JK_RPM} already guarantee the existence of these structures without random perturbation; hence we focus on $\alpha\in(0,1/2)$. Our results show that $\Theta(n)$ sampled random edges suffice in both models: in Model~A, the probability per color graph is of order $n^{-2}$, whereas in Model~B the shared random graph has edge probability of order $n^{-1}$. These orders correspond to a linear expected total number of sampled edges in either model, but the color availability differs: a random edge in Model~B is usable in every color, while an edge sampled in Model~A is generally available in only one color.
	\subsection{Independent perturbations}
    We first present our results for Model~A. Our first two theorems establish sufficient conditions for the existence of a transversal Hamilton cycle and for Hamilton-universality, respectively.
	\begin{theorem}\label{thm:main}
		For every $\alpha\in(0,1/2)$, there exists a constant $C=C(\alpha)>0$ such that the following holds. Let $\{G_i:i\in[n]\}$ be a graph system on the same vertex set $V=[n]$ satisfying $\delta(G_i)\ge\alpha n$ for every $i\in[n]$. Let $R_1,\ldots,R_n$ be independent samples of $G(n,C/n^2)$ on $V$. Then w.h.p. the graph system $\{G_i\cup R_i:i\in[n]\}$ contains a transversal Hamilton cycle.
	\end{theorem}
    \begin{theorem}\label{thm:universal}
	For every $\alpha\in(0,1/2)$, there exists a constant $C=C(\alpha)>0$ such that the following holds. Let $\{G_i:i\in[n]\}$ be a graph system on the same vertex set $V=[n]$ satisfying $\delta(G_i)\ge \alpha n$ for every $i\in[n]$. Let $R_1,\ldots,R_n$ be independent samples of $G(n,C/n)$ on $V$. Then w.h.p. the graph system $\{G_i\cup R_i:i\in[n]\}$ is Hamilton-universal.
    \end{theorem}
    
    \noindent\textbf{Independent work.}
    We obtained Theorem~\ref{thm:main} and~\ref{thm:universal} independently of Aigner-Horev and Hefetz~\cite[Theorems~1.1 and~1.3]{AignerHorevHefetz_2026}, who proved the same random perturbation results. Our proofs differ from theirs in the absorbing constructions. For Theorem~\ref{thm:main}, we use a robustly matchable bipartite template to construct an absorbing structure that simultaneously absorbs prescribed sets of vertices and colors. For Theorem~\ref{thm:universal}, we develop a different local absorbing construction that preserves the prescribed color sequence.
    
	We also establish the corresponding result for transversal
	perfect matchings in graph systems with exactly $n/2$ colors.
	\begin{theorem}\label{thm:rainbow-perfect-matching}
		For every $\alpha\in(0,1/2)$, there exists a constant $C=C(\alpha)>0$ such that the following holds for even $n$. Let $\{G_i:i\in[n/2]\}$ be a graph system on the same vertex set $V=[n]$ satisfying $\delta(G_i)\ge\alpha n$ for every $i\in[n/2]$. Let $R_1,\ldots,R_{n/2}$ be independent samples of $G(n,C/n^2)$ on $V$. Then w.h.p.\ the graph system $\{G_i\cup R_i:i\in[n/2]\}$ contains a transversal perfect matching.
	\end{theorem}
	
	Theorems~\ref{thm:main} and~\ref{thm:rainbow-perfect-matching} provide randomly perturbed analogues to the results of Joos and Kim~\cite{JoosKim} in Theorems~\ref{JK_RHC} and~\ref{JK_RPM}, respectively. They show that sparse independent perturbations relax the minimum degree requirement from $n/2$ to $\alpha n$ for any fixed $0<\alpha<1/2$, while using only a linear expected total number of random edges. Although an ordinary Hamilton cycle on an even number of vertices contains a perfect matching, taking alternate edges of a transversal Hamilton cycle does not directly yield Theorem~\ref{thm:rainbow-perfect-matching}. Indeed, the selected edges need not use all the prescribed colors of a system with $n/2$ colors. The perfect-matching result therefore requires a separate argument that simultaneously covers every vertex and uses every prescribed color exactly once.
	
	Beyond these existence results, we obtain counting strengthenings for both transversal Hamilton cycles and perfect matchings. For a graph system $\HH=\{H_i:i\in[m]\}$ on the same vertex set $V=[n]$, let $N_{\mathrm{hc}}(\HH)$ and $N_{\mathrm{pm}}(\HH)$ denote the number of distinct transversal Hamilton cycle edge sets when $m=n$, and the number of distinct transversal perfect matching edge sets when $n$ is even and $m=n/2$, respectively. In both cases, the count is taken over distinct underlying edge sets that admit at least one compatible color assignment.
	
	\begin{theorem}
		\label{thm:counting-rainbow-HC}
		For every $\alpha\in(0,1/2)$ and every $\varepsilon>0$, there exists a constant $C=C(\alpha,\varepsilon)>0$ such that the following holds. Let $\{G_i:i\in[n]\}$ be a graph system on the same vertex set $V=[n]$ satisfying $\delta(G_i)\ge\alpha n$ for every $i\in[n]$. Let $R_1,\ldots,R_n$ be independent samples of $G(n,C/n^2)$, and let $\mathcal H_{\mathrm{A}}=\{G_i\cup R_i:i\in[n]\}$. Then, w.h.p.,
		\[
		N_{\mathrm{hc}}(\mathcal H_{\mathrm{A}})\ge n^{(2\alpha-\varepsilon)n}.
		\]
	\end{theorem}
	
	\begin{theorem}\label{thm:counting-rainbow-perfect-matching}
		For every $\alpha\in(0,1/2)$ and every $\varepsilon>0$, there exists a constant $C=C(\alpha,\varepsilon)>0$ such that the following holds for all sufficiently large even $n$. Let $\{G_i:i\in[n/2]\}$ be a graph system on the same vertex set $V=[n]$ satisfying $\delta(G_i)\ge\alpha n$ for every $i\in[n/2]$. Let $R_1,\ldots,R_{n/2}$ be independent samples of $G(n,C/n^2)$, and let $\mathcal H_{\mathrm{A}}=\{G_i\cup R_i:i\in[n/2]\}$. Then, w.h.p.,
		\[
		N_{\mathrm{pm}}(\mathcal H_{\mathrm{A}})\ge n^{(\alpha-\varepsilon)n}.
		\]
	\end{theorem}
	
	We next strengthen our Hamiltonicity result by establishing transversal vertex-pancyclicity under sparse independent random perturbations.
	\begin{theorem}\label{thm:vertex-pancyclic}
		For every $\alpha\in(0,1/2)$, there exists a constant $C=C(\alpha)>0$ such that the following holds. Let $\{G_i:i\in[n]\}$ be a graph system on the same vertex set $V=[n]$ satisfying $\delta(G_i)\ge \alpha n$ for every $i\in[n]$. Let $R_1,\ldots,R_n$ be independent samples of $G(n,C/n^2)$ on $V$. Then w.h.p. the graph system $\{G_i\cup R_i:i\in[n]\}$ is transversal vertex-pancyclic.
	\end{theorem}
	
	Beyond individual rainbow cycles, we also consider spanning structures consisting of pairwise vertex-disjoint cycles. We show that such a structure can be constructed with prescribed cycle lengths and prescribed color sets, provided that every cycle has length linear in $n$. More precisely, for a sequence of integers $\boldsymbol{\ell}=(\ell_1,\dots,\ell_r)$ and a partition $\boldsymbol{I}=(I_1,\dots,I_r)$ of $[n]$ with $|I_j|=\ell_j$ for every $j\in[r]$, a collection of pairwise vertex-disjoint rainbow cycles $Q_1,\dots,Q_r$ is called a \emph{transversal $(\boldsymbol{\ell},\boldsymbol{I})$-factor} if it covers all vertices and $\operatorname{col}(Q_j)=I_j$ for every $j\in[r]$. 
	\begin{theorem}
		\label{thm:long-cycle-factors}
		For every $\alpha\in(0,1/2)$ and $\beta\in(0,1)$, there exists a constant $C=C(\alpha,\beta)>0$ such that the following holds. Let $\{G_i:i\in[n]\}$ be a graph system on the same vertex set $V=[n]$ satisfying $\delta(G_i)\ge\alpha n$ for every $i\in[n]$. Let $R_1,\dots,R_n$ be independent samples of $G(n,C/n^2)$. Then, w.h.p., the following holds simultaneously for every integer $r$ with $1\le r\le \lfloor 1/\beta\rfloor$, every sequence of integers $\boldsymbol{\ell}=(\ell_1,\dots,\ell_r)$ satisfying $\beta n\le\ell_j\le n$ for every $j\in[r]$ and $\sum_{j=1}^r\ell_j=n$, and every partition $\boldsymbol{I}=(I_1,\dots,I_r)$ of $[n]$ with $|I_j|=\ell_j$ for every $j\in[r]$: the graph system $\{G_i\cup R_i:i\in[n]\}$ contains a transversal $(\boldsymbol{\ell},\boldsymbol{I})$-factor.
	\end{theorem}
	Theorems~\ref{thm:counting-rainbow-HC} and~\ref{thm:counting-rainbow-perfect-matching} strengthen the corresponding existence results by guaranteeing at least the stated number of distinct transversal Hamilton cycles and perfect matchings, respectively. Theorems~\ref{thm:vertex-pancyclic} and~\ref{thm:long-cycle-factors} provide two further extensions of our Hamiltonicity result. The former establishes a randomly perturbed analogue to the vertex-pancyclicity theorem of Li, Li, and Li (Theorem~\ref{thm:LLL-vertex-pancyclic}), relaxing the minimum degree requirement from $(n+1)/2$ to $\alpha n$ for any fixed $\alpha\in(0,1/2)$ through sparse random perturbations. The latter guarantees transversal $(\boldsymbol{\ell},\boldsymbol{I})$-factors with prescribed linear cycle lengths and prescribed color sets.
	
	\subsection{Shared perturbations}
	We next transfer the preceding results to Model~B. The key observation is that the union of the
	independent random graphs in Model~A can be coupled
	as a subgraph of a shared random graph whose edge
	probability is of order $n^{-1}$. Since the properties considered here are monotone increasing under edge addition in each member of the graph system, this coupling yields the corresponding conclusions for Model~B.
	
	We first present our results on the existence of transversal Hamilton cycles and perfect matchings, as well as Hamilton-universality, in the shared perturbation model.
	\begin{theorem}\label{cor:shared}
		For every $\alpha\in(0,1/2)$, there exists a constant $C=C(\alpha)>0$ such that the following holds. Let $\{G_i:i\in[n]\}$ be a graph system on the same vertex set $V=[n]$ satisfying $\delta(G_i)\ge\alpha n$ for every $i\in[n]$. If $R\sim G(n,C/n)$ is a random graph on $V$, then w.h.p.\ the graph system $\{G_i\cup R:i\in[n]\}$ contains a transversal Hamilton cycle.
	\end{theorem}
	
	\begin{proof}
		Let $C=C(\alpha)>0$ be the constant given by Theorem~\ref{thm:main}, and let $R_1,\ldots,R_n$ be independent samples of $G(n,C/n^2)$. Set $R^*=\bigcup_{i=1}^n R_i$. By independence, $R^*\sim G(n,q)$, where
		\[
		q=1-\left(1-\frac{C}{n^2}\right)^n
		\le\frac{C}{n}.
		\]
		Hence, we may couple $R^*$ with $R\sim G(n,C/n)$ so that $R^*\subseteq R$ almost surely. Under this coupling, we have $G_i\cup R_i\subseteq G_i\cup R$ for every $i\in[n]$.Since the existence of a transversal Hamilton cycle is monotone under edge addition in the graph system, the conclusion follows directly from Theorem~\ref{thm:main}.
	\end{proof}
	\begin{theorem}\label{cor:shared-universal}
    For every $\alpha\in(0,1/2)$, there exists a constant $C=C(\alpha)>0$ such that the following holds. Let $\mathcal G=\{G_i:i\in[n]\}$ be a graph system on the same vertex set $V=[n]$ satisfying $\delta(G_i)\ge\alpha n$ for every $i\in[n]$. Let $R\sim G(n,C/n)$ on $V$. Then w.h.p.\ the graph system $\{G_i\cup R:i\in[n]\}$ is Hamilton-universal.
	\end{theorem}
    
	\begin{theorem}\label{cor:shared-perfect-matching}
		For every $\alpha\in(0,1/2)$, there exists a constant $C=C(\alpha)>0$ such that the following holds for even $n$. Let $\{G_i:i\in[n/2]\}$ be a graph system on the same vertex set $V=[n]$ satisfying $\delta(G_i)\ge\alpha n$ for every $i\in[n/2]$. If $R\sim G(n,C/n)$ is a random graph on $V$, then w.h.p.\ the graph system $\{G_i\cup R:i\in[n/2]\}$ contains a transversal perfect matching.
	\end{theorem}

Beyond these existence results, the counting strengthenings for both
transversal Hamilton cycles and perfect matchings also extend to Model~B.
	\begin{theorem}\label{cor:shared-counting-rainbow-HC}
		For every $\alpha\in(0,1/2)$ and every $\varepsilon>0$, there exists a constant $C=C(\alpha,\varepsilon)>0$ such that the following holds. Let $\{G_i:i\in[n]\}$ be a graph system on the same vertex set $V=[n]$ satisfying $\delta(G_i)\ge\alpha n$ for every $i\in[n]$. If $R\sim G(n,C/n)$ is a random graph on $V$ and $\mathcal H_{\mathrm{B}}=\{G_i\cup R:i\in[n]\}$, then w.h.p.,
		\[
		N_{\mathrm{hc}}(\mathcal H_{\mathrm{B}})\ge n^{(2\alpha-\varepsilon)n}.
		\]
	\end{theorem}
	
	\begin{theorem}\label{cor:shared-counting-rainbow-PM}
		For every $\alpha\in(0,1/2)$ and every $\varepsilon>0$, there exists a constant
		$C=C(\alpha,\varepsilon)>0$ such that the following holds for even $n$.
		Let $\{G_i:i\in[n/2]\}$ be a graph system on the same
		vertex set $V=[n]$ satisfying
		$\delta(G_i)\ge\alpha n$ for every $i\in[n/2]$.
		If $R\sim G(n,C/n)$ is a random graph on $V$ and
		$\mathcal H_{\mathrm{B}}=\{G_i\cup R:i\in[n/2]\}$, then w.h.p.,
		\[
		N_{\mathrm{pm}}(\mathcal H_{\mathrm{B}})\ge n^{(\alpha-\varepsilon)n}.
		\]
	\end{theorem}
	
	The corresponding results on transversal vertex-pancyclicity and
	$(\boldsymbol{\ell},\boldsymbol{I})$-factor also hold in Model~B.
	\begin{theorem}\label{cor:shared-pancyclic}
		For every $\alpha\in(0,1/2)$, there exists a constant $C=C(\alpha)>0$ such that the following holds. Let $\{G_i:i\in[n]\}$ be a graph system on the same vertex set $V=[n]$ satisfying $\delta(G_i)\ge \alpha n$ for every $i\in[n]$. If $R\sim G(n,C/n)$ is a random graph on $V$, then w.h.p. the graph system $\{G_i\cup R:i\in[n]\}$ is transversal vertex-pancyclic.
	\end{theorem}
	\begin{theorem}\label{cor:shared-long-cycle-factors}
		For every $\alpha\in(0,1/2)$ and $\beta\in(0,1)$, there exists a constant $C=C(\alpha,\beta)>0$ such that the following holds. Let $\{G_i:i\in[n]\}$ be a graph system on the same vertex set $V=[n]$ satisfying $\delta(G_i)\ge\alpha n$ for every $i\in[n]$, and let $R\sim G(n,C/n)$. Then, w.h.p., the following holds simultaneously for every sequence of integers $\ell_1,\ldots,\ell_r$ satisfying $\beta n\leq\ell_j\leq n$ for every $j\in[r]$ and $\sum_{j=1}^r\ell_j=n$, and every partition $[n]=I_1\cup\cdots\cup I_r$ with $|I_j|=\ell_j$ for every $j\in[r]$: the graph system $\{G_i\cup R:i\in[n]\}$ contains a transversal $(\boldsymbol{\ell},\boldsymbol{I})$-factor.
	\end{theorem}
	
	The proofs of Theorems~\ref{cor:shared-perfect-matching}, \ref{cor:shared-counting-rainbow-HC}, \ref{cor:shared-counting-rainbow-PM}, \ref{cor:shared-pancyclic}, and \ref{cor:shared-long-cycle-factors} follow from the same coupling argument as in the proof of Theorem~\ref{cor:shared}, together with the corresponding Model~A results, and are omitted. Theorem~\ref{cor:shared-universal} follows directly from the proof of Theorem~\ref{thm:universal} in Section~\ref{sec:proof-universal}. Indeed, the proof uses only the marginal distributions of the random graphs $R_1,\ldots,R_n$ and does not require independence across colors. Thus, the argument remains valid when $R_i=R$ for every $i\in[n]$.
	
	Theorems~\ref{cor:shared}, \ref{cor:shared-perfect-matching}, and \ref{cor:shared-pancyclic} extend the classical results on Hamilton cycles, perfect matchings, and pancyclicity in randomly perturbed graphs to graph systems. In particular, taking $G_1 = G_2 = \cdots = G_m = G$ for an $n$-vertex graph $G$ with $\delta(G)\ge\alpha n$ recovers the classical randomly perturbed graph setting; choosing $m=n$ and $m=n/2$ accordingly yields Theorem~\ref{thm:BFM}, Theorem~\ref{cor:uncolored-perfect-matching}, and Theorem~\ref{thm:KKS-pancyclic}, respectively.
	\subsection{Optimality of the perturbation orders}
	We establish the optimality of the perturbation orders in our results up to constant factors for every fixed $\alpha\in(0,1/2)$, and examine the bounds on the numbers of transversal Hamilton cycles and perfect matchings. Both analyses rely on the same unbalanced complete bipartite graph construction.
	
	Let $a=\lceil\alpha n\rceil$ and $b=n-a$, and partition $V=A\cup B$ with $|A|=a$ and $|B|=b$. Consider the graph system $\mathcal G=\{G_i:i\in[m]\}$ in which $G_i=K_{a,b}$ for every $i\in[m]$, with bipartition $(A,B)$. Here $m=n$ for Hamilton cycles and $m=n/2$ for perfect matchings. For sufficiently large $n$, we have $a<b$ and $\delta(G_i)=a\ge\alpha n$ for every $i\in[m]$.
	
	For a graph $J$ on $V$, let $e_J(A)$ and $e_J(B)$ denote the numbers of edges of $J$ within $A$ and $B$, respectively. 
	Comparing the degree sums over $A$ and $B$ yields $e_Q(B)-e_Q(A)=b-a$ for every Hamilton cycle $Q$, and $e_M(B)-e_M(A)=(b-a)/2$ for every perfect matching $M$.
	Thus, every Hamilton cycle requires at least $b-a$ edges within $B$, and every perfect matching requires at least $(b-a)/2$ such edges. Since none of these edges belongs to any $G_i$, they must all be supplied by the random perturbation. As
	$b-a=(1-2\alpha)n-O(1)$,
	there exists a constant $\xi=\xi(\alpha)>0$ such that, for sufficiently large $n$, either spanning structure requires at least $\xi n$ random edges within $B$.
	
	We now show that sufficiently sparse perturbations fail to supply the required number of random edges in either model.
	
	\medskip
	\noindent\textbf{Model A: independent perturbations.}
	Recall that $\mathcal H_{\mathrm{A}}=\{G_i\cup R_i:i\in[m]\}$,
	where $R_1,\ldots,R_m$ are independent samples of $G(n,p)$. Let $X_A=\sum_{i=1}^m |E(R_i)|$ be the total number of random edges sampled across all $m$ graphs. Clearly $X_A\sim\operatorname{Bin}\left(m\binom{n}{2},p\right)$.
	Since $m\le n$, if $p\le c_0/n^2$ for a sufficiently small constant $c_0=c_0(\alpha)>0$, we have 
	\[
	\mathbb E[X_A]
	=m\binom{n}{2}p
	\le\frac{c_0n}{2}.
	\]
	By further requiring $c_0\le\xi$, we ensure $\mathbb E[X_A]\le\xi n/2$. Hence, the Chernoff's inequality in Lemma~\ref{lem:chernoff_hyper} yields 
	\[
	\mathbb P(X_A\ge\xi n)
	\le
	\exp\left(
	-\frac{(\xi n-\mu_A)^2}{\xi n+\mu_A}
	\right)
	\le \exp\left( -\frac{\xi n}{6}\right)
	=o(1).
	\]
	Consequently, w.h.p., the total number of sampled random edges is insufficient to supply the required $\xi n$ edges. Thus, $\mathcal H_{\mathrm{A}}$ contains no transversal Hamilton cycle when $m=n$, and no transversal perfect matching when $m=n/2$.
	
	\medskip
	\noindent\textbf{Model B: a shared perturbation.}
	Recall that
	$\mathcal H_{\mathrm{B}}=\{G_i\cup R:i\in[m]\}$,
	where $R\sim G(n,p)$. Let $X_B=|E(R)|$, so that $X_B\sim\operatorname{Bin}\left(\binom{n}{2},p\right)$. Similarly, if $p\le c_0/n$ for a constant $c_0=c_0(\alpha)>0$ chosen sufficiently small so that
	\[
	\mathbb E[X_B]
	=\binom{n}{2}p
	\le\frac{c_0n}{2}\le\frac{\xi n}{2},
	\]
	then the same Chernoff's inequality yields
	\[
	\mathbb P(X_B\ge\xi n)
	\le \exp\left( -\frac{\xi n}{6}\right) 
	=o(1).
	\]
	Hence, w.h.p., the shared perturbation also fails to supply enough random edges, so $\mathcal H_{\mathrm{B}}$ contains no corresponding transversal spanning structure.
	
	Since the counting results imply the existence of the corresponding transversal structures, the lower bounds on the perturbation orders also apply to Theorems~\ref{thm:counting-rainbow-HC} and~\ref{thm:counting-rainbow-perfect-matching}. Moreover, transversal vertex-pancyclicity implies transversal Hamiltonicity, while Theorem~\ref{thm:long-cycle-factors} includes transversal Hamiltonicity as the special case $r=1$. Hence the same perturbation-order lower bounds apply to Theorems~\ref{thm:vertex-pancyclic} and~\ref{thm:long-cycle-factors}.
	Combining these lower bounds with our upper bounds, we conclude that, for every fixed $\alpha\in(0,1/2)$, the perturbation orders $n^{-2}$ per color graph in Model A and $n^{-1}$ in Model B are optimal up to constant factors for all our results concerning transversal Hamilton cycles, perfect matchings, their counting strengthenings, transversal vertex-pancyclicity, and transversal $(\boldsymbol{\ell},\boldsymbol{I})$-factors with prescribed long cycles.
	
	For Hamilton-universality, the perturbation order $n^{-1}$ is optimal up to constant factors in both models. Indeed, realizing the constant pattern $f\equiv 1$ requires a Hamilton cycle in $G_1\cup R_1$ in Model~A and in $G_1\cup R$ in Model~B. Since $R_1$ and $R$ are identically distributed, the preceding argument for Model~B rules out such a cycle w.h.p.\ whenever $p\le c_0/n$. 
    
    We next use this construction to derive upper bounds on the counting exponents.
	Fix $\varepsilon>0$ and choose $C=C(\alpha,\varepsilon)>0$ sufficiently
	large for Theorems~\ref{thm:counting-rainbow-HC},
	\ref{thm:counting-rainbow-perfect-matching},
	\ref{cor:shared-counting-rainbow-HC},
	and~\ref{cor:shared-counting-rainbow-PM}.
	Set $p=C/n^2$ in Model~A and $p=C/n$ in Model~B, and denote by
	$\mathcal H$ the resulting perturbed graph system.
	Put $R^*=\bigcup_{i=1}^m R_i$ in Model~A and $R^*=R$ in Model~B.
	Since $m\le n$, a Chernoff bound gives $|E(R^*[B])|=O_C(n)$ w.h.p.
	Every Hamilton cycle $Q$ in $K_{a,b}\cup R^*$ is determined by
	the two edges incident to each vertex of $A$ and by $E(Q[B])$,
	giving at most $n^{2a}2^{O_C(n)}$ possibilities.
	Similarly, a perfect matching is determined by the matching neighbor
	of each vertex of $A$ and its edges within $B$, giving at most
	$n^a2^{O_C(n)}$ possibilities.
	Since $a=\alpha n+O(1)$, the counting theorems and a union bound yield,
	in the respective settings, w.h.p.
	\begin{align*}
		n^{(2\alpha-\varepsilon)n}
		&\le N_{\mathrm{hc}}(\mathcal H)
		\le n^{2a}2^{O_C(n)}
		=n^{(2\alpha+o(1))n},\\
		n^{(\alpha-\varepsilon)n}
		&\le N_{\mathrm{pm}}(\mathcal H)
		\le n^a2^{O_C(n)}
		=n^{(\alpha+o(1))n}.
	\end{align*}
	Thus the coefficients $2\alpha$ and $\alpha$ in the exponent are
	optimal up to an arbitrarily small fixed error, provided the
	perturbation constant may depend on this error. It remains open
	whether these conclusions imply the corresponding lower bounds with
	an $o(1)$ error in the exponent for a single constant $C=C(\alpha)$.
	
	\medskip
	\noindent\textbf{Organization of the paper.} Section~\ref{notation} introduces the notation and preliminary results. Sections~\ref{sec:rainbow-HC} and~\ref{sec:rainbow-perfect-matchings} establish the existence of transversal Hamilton cycles and perfect matchings under independent random perturbations, respectively, while Section~\ref{sec:proof-universal} addresses Hamilton-universality in both models. Section~\ref{sec:counting} provides the corresponding counting lower bounds with asymptotically optimal exponents. Sections~\ref{sec:rainbow-pancyclicity} and~\ref{sec:long-cycle-factors} establish transversal vertex-pancyclicity and the existence of transversal $(\boldsymbol{\ell},\boldsymbol{I})$-factors with prescribed cycle lengths and color sets, respectively.
	\section{Notation and Preliminaries}\label{notation}
	We collect the notation and auxiliary results used throughout the paper. In particular, we establish two uniform properties of the random perturbations that will be used repeatedly to construct rainbow connections and absorbing structures.
	\subsection{Basic notation}
	We assume that $n$ is sufficiently large, unless stated otherwise. We use the convention $[0]=\varnothing$. For a graph $G$, write $V(G)$ and $E(G)$ for its vertex and edge sets, respectively. For $v\in V(G)$, let $N_G(v)\coloneqq\{u\in V(G):uv\in E(G)\}$ and $\deg_G(v)\coloneqq|N_G(v)|$. For $X\subseteq V(G)$, write $N_G(v,X)\coloneqq N_G(v)\cap X$ and $\deg_G(v,X)\coloneqq|N_G(v,X)|$. For $U\subseteq V(G)$, let $N_G(U)\coloneqq\bigl(\bigcup_{u\in U}N_G(u)\bigr)\setminus U$ denote the external neighborhood of $U$ in $G$. For $W\subseteq V(G)$, write $G[W]$ for the subgraph induced by $W$, $G-W\coloneqq G[V(G)\setminus W]$, and $e_G(W)\coloneqq|E(G[W])|$. For $E'\subseteq E(G)$, let $G-E'$ denote the graph obtained by deleting the edges in $E'$ from $G$. For disjoint sets $X,Y\subseteq V(G)$, let $G[X,Y]$ denote the bipartite graph with parts $X$ and $Y$ whose edges are precisely the edges of $G$ with one endpoint in $X$ and the other in $Y$, and write $e_G(X,Y)\coloneqq|E(G[X,Y])|$. For distinct vertices $x,y\in V(G)$, an \emph{$x$-$y$ path} is a path in $G$ with endpoints $x$ and $y$. Whenever a rainbow graph $H$ is considered, we fix a compatible color assignment $\phi$ unless stated otherwise, and write $\operatorname{col}(H)\coloneqq\phi(E(H))$.
	
	For any statement $\mathcal S$, let $\mathbf{1}_{\{\mathcal S\}}$ denote its indicator, which equals $1$ if $\mathcal S$ holds and $0$ otherwise. For functions $f,g:\mathbb N\to\mathbb R_{>0}$, we write $f(n)=o(g(n))$ if $f(n)/g(n)\to0$ as $n\to\infty$. If there exists a constant $h>0$ such that $|f(n)|\le h\cdot g(n)$ for all sufficiently large $n$, we write $f(n)=O(g(n))$ and $g(n)=\Omega(f(n))$. If both $f(n)=O(g(n))$ and $f(n)=\Omega(g(n))$, we write $f(n)=\Theta(g(n))$.
	\subsection{Preliminary lemmas}
	We use the following standard probability inequalities. For the Chernoff bounds, see~\cite[Appendix~A.1]{AS_2016} and~\cite[Sections~21.4 and~21.5]{FM_2016}.
	
	\begin{lemma}[Chernoff's inequality]
		\label{lem:chernoff_hyper}
		Let $X$ be either a sum of independent Bernoulli
		random variables or a hypergeometric random variable,
		and put $\mu=\mathbb E[X]$.
		Then, for every $0\le\lambda\le1$,
		\[
		\mathbb P\bigl(X\le(1-\lambda)\mu\bigr)
		\le
		\exp\left(-\frac{\lambda^2\mu}{2}\right).
		\]
		Moreover, if $X$ is a sum of independent Bernoulli
		random variables, then, for every $t>0$,
		\[
		\mathbb P(X\ge\mu+t)
		\le
		\exp\left(-\frac{t^2}{2\mu+t}\right).
		\]
	\end{lemma}
	The following lemma establishes a uniform connection property of the independent random perturbations. It guarantees the existence of a random edge between any two disjoint vertex sets using a color from any prescribed set of the same size.
	\begin{lemma}\label{lem:uniform-connection}
		Let $0<\theta<1$ and put $k=\lceil\theta n\rceil$.
		There exists a constant $K_1=K_1(\theta)>0$ such that,
		if $R_1,\ldots,R_n$ are independent samples of
		$G(n,K_1/n^2)$ on $V=[n]$, then, with probability at least
		$1-\exp(-n)$, the following property holds:
		\begin{enumerate}[
			label=\textnormal{(E)},
			ref=\textnormal{(E)},
			leftmargin=2.5em
			]
			\item\label{prop:uniform-E}
			For all disjoint sets $X,Y\subseteq V$ and every color set
			$S\subseteq[n]$ with $|X|=|Y|=|S|=k$, there exist
			$a\in X$, $b\in Y$, and $j\in S$ such that $ab\in R_j$.
		\end{enumerate}
	\end{lemma}
	
	\begin{proof}
		Fix disjoint sets $X,Y\subseteq V$ and a color set $S\subseteq[n]$
		with $|X|=|Y|=|S|=k$.
		Because $X$ and $Y$ are disjoint, the $k^2$ unordered edges $ab$ with $a\in X$ and $b\in Y$ are distinct. Across the $k$ colors indexed by $S$, the corresponding random graphs yield $k^3$ independent edge--color trials. Thus the probability that
		there is no edge between $X$ and $Y$ in any $R_j$ with
		$j\in S$ is
		$$
		\left(1-\frac{K_1}{n^2}\right)^{k^3}
		\le
		\exp\left(-\frac{K_1k^3}{n^2}\right)
		\le
		\exp(-K_1\theta^3n).
		$$
		There are at most $(2^n)^3=8^n$ choices of the triple $(X,Y,S)$ (ignoring the disjointness and size restrictions).
		The union bound therefore shows that the probability of
		failure is at most
		$$
		8^n\exp(-K_1\theta^3n)
		=
		\exp\bigl(-(K_1\theta^3-\log 8)n\bigr).
		$$
		We choose $K_1$ large enough so that
		$K_1\theta^3>\log 8+1$. Then the failure probability
		is at most $\exp(-n)$. This proves the lemma.
	\end{proof}
	
	We say that a graph system $\{R_i:i\in[n]\}$ satisfies
	property~\ref{prop:uniform-E} with parameter $k$ if it satisfies
	the conclusion in Lemma~\ref{lem:uniform-connection}
	for this value of $k$.
	
	\begin{lemma}\label{lem:three-edge}
		Let $\{G_i:i\in[n]\}$ and $\{R_i:i\in[n]\}$ be graph systems
		on the same vertex set $V=[n]$, and suppose that
		$\{R_i:i\in[n]\}$ satisfies property~\ref{prop:uniform-E}
		with parameter $k$.
		Let $u,v\in V$ be distinct, let
		$Z\subseteq V\setminus\{u,v\}$ with $|Z|\ge 2k$, and let $J\subseteq[n]$
		satisfy $|J|\ge k+1$.
		Suppose that $c\in[n]\setminus J$ and $d\in J$ satisfy
		$|N_{G_c}(u)\cap Z|\ge 2k$ and
		$|N_{G_d}(v)\cap Z|\ge 2k$.
		Then there is a rainbow path $uabv$ in
		$\{G_i\cup R_i:i\in[n]\}$ with $a,b\in Z$ whose edge
		colors, in this order, are $c,j,d$ for some
		$j\in J\setminus\{d\}$.
	\end{lemma}
	
	\begin{proof}
		Choose $X\subseteq N_{G_c}(u)\cap Z$ with $|X|=k$.
		Since $|X|=k$ and $|N_{G_d}(v)\cap Z|\ge 2k$, at least $k$ vertices of $N_{G_d}(v)\cap Z$ lie outside $X$. We may therefore choose $Y\subseteq(N_{G_d}(v)\cap Z)\setminus X$ with $|Y|=k$.
		Choose $S\subseteq J\setminus\{d\}$ with $|S|=k$.
		By property~\ref{prop:uniform-E}, there exist $a\in X$,
		$b\in Y$, and $j\in S$ such that $ab\in R_j$.
		The path $uabv$, with edge colors $c,j,d$, has the
		required properties.
	\end{proof}
	We now introduce a robust matching structure, a bipartite template that will serve as the foundational skeleton in the absorption arguments of the subsequent sections.
	\begin{lemma}[{\cite[Lemma 5.5]{GKKO_2022}}]
		\label{lem:template}
		For every sufficiently large integer $m$, there is a
		$256$-regular bipartite graph $\mathcal M$ with vertex
		classes $L$ and $R$, each of size $7m$, and flexible
		sets $L_{\mathrm{flex}}\subseteq L$ and
		$R_{\mathrm{flex}}\subseteq R$, each of size $2m$,
		such that the following holds.
		For all $L'\subseteq L_{\mathrm{flex}}$ and
		$R'\subseteq R_{\mathrm{flex}}$ with
		$|L'|=|R'|\le m$, the graph
		$\mathcal M-(L'\cup R')$ has a perfect matching.
	\end{lemma}
	\section{Transversal Hamilton cycles}
	\label{sec:rainbow-HC}
	In this section, we prove Theorem~\ref{thm:main} by combining a rainbow absorbing structure with an almost spanning rainbow path. The absorbing strategy originates in the work of R\"{o}dl, Ruci\'{n}ski, and Szemer\'{e}di~\cite{RRS2006}; here the construction must simultaneously absorb prescribed vertices and prescribed colors.
	\subsection{Rainbow absorption}
\begin{figure}[htbp]
		\centering
		\includegraphics[scale=1.25]{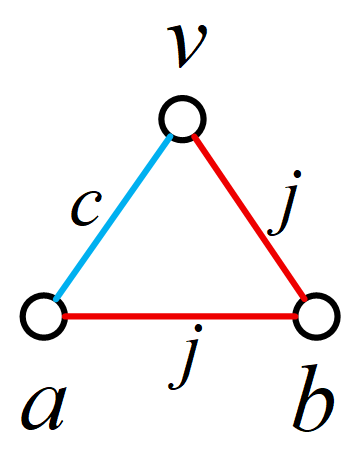}
		\caption{A rainbow $(v;c)$-absorber.}
		\label{absorber_fig}
	\end{figure}

	We begin with a local gadget that can absorb one vertex together with one prescribed color.
	\begin{definition}\label{def:triangle-absorber}
		Let $\{G_i:i\in[n]\}$ and $\{R_i:i\in[n]\}$ be graph systems on the same vertex set $V=[n]$.
		For $v\in V$ and $c\in[n]$, a triple $(a,b;j)$ is a \emph{rainbow $(v;c)$-absorber} if $a,b,v$ are pairwise distinct, $j\ne c$, and
		\[ av\in E(G_c),\qquad vb\in E(G_j),\qquad ab\in E(R_j). \]
	\end{definition}
	\textbf{Remark.} Figure~\ref{absorber_fig} illustrates a rainbow $(v;c)$-absorber defined in Definition~\ref{def:triangle-absorber}. The edge $ab$ with color $j$ can then be replaced by the path $avb$ with colors $c,j$. This operation absorbs the vertex $v$ and the color $c$ while preserving the endpoints $a,b$ and the color $j$. The order of $a$ and $b$ is part of the definition: in general, $(a,b;j)$ and $(b,a;j)$ are different absorbers.
	
	The next lemma guarantees the existence of such an absorber uniformly over the prescribed vertex and color, even after excluding small sets of vertices and colors. This uniformity will allow us to choose many pairwise disjoint absorbers greedily.
	\begin{lemma}\label{lem:triangle}
		Let $0<\alpha<1/2$ and put $\nu=\alpha/16$.
		There exists a constant $K_2=K_2(\alpha)>0$ such that the following holds.
		Let $\{G_i:i\in[n]\}$ be a graph system on the same vertex set $V=[n]$
		satisfying $\delta(G_i)\ge \alpha n$ for every $i\in[n]$,
		and let $R_1,\ldots,R_n$ be independent samples of
		$G(n,K_2/n^2)$ on $V$.
		Then, with probability at least $1-\exp(-n)$,
		the following property holds:
		for every $v\in V$, every $c\in[n]$, and all sets
		$F\subseteq V$ and $B\subseteq[n]$ with $|F|,|B|\le \nu n$,
		there exist distinct vertices $a,b\in V\setminus(F\cup\{v\})$
		and a color $j\in[n]\setminus(B\cup\{c\})$ such that $(a,b;j)$ is a rainbow $(v;c)$-absorber.
	\end{lemma}
	
	\begin{proof}
		Fix $v,c,F,B$ as in the statement, and fix a color $j\in[n]\setminus(B\cup\{c\})$. Since $\nu=\alpha/16$, we have
		$|N_{G_c}(v)\setminus F|\ge \alpha n-\nu n\ge\alpha n/2$. Furthermore, for every $a\in N_{G_c}(v)\setminus F$, it holds that $|N_{G_j}(v)\setminus(F\cup\{a\})|\ge \alpha n-\nu n-1\ge \alpha n/2$.
		It follows that there are at least $\alpha^2n^2/4$ ordered
		pairs $(a,b)$ of distinct vertices such that
		$a\in N_{G_c}(v)\setminus F$ and
		$b\in N_{G_j}(v)\setminus F$.
		Each unordered pair corresponds to at most two ordered pairs. Hence, for this fixed color $j$, there are at least $\alpha^2n^2/8$ distinct candidate edges $ab$ whose presence in $R_j$ produces a rainbow $(v;c)$-absorber.
		The probability that none of these edges is present is at most
		$$
		\left(1-\frac{K_2}{n^2}\right)^{\alpha^2n^2/8}
		\le \exp\left(-\frac{K_2\alpha^2}{8}\right).
		$$
		
		Since $|B|\le\nu n$, at least $n-|B|-1\ge n/2$ colors $j$ are eligible. The corresponding random graphs are mutually independent. Hence the probability that no suitable triple $(a,b;j)$ exists is at most
		$\exp(-K_2\alpha^2n/16)$.
		There are at most $n^2 4^n$ choices for $(v,c,F,B)$.
		Consequently, a union bound shows that the probability that the required property fails is at most
		$$
		n^2 4^n\exp\left(-\frac{K_2\alpha^2}{16}n\right).
		$$
		We choose $K_2$ large enough so that $K_2\alpha^2/16 > \ln 4 + 1$. Then for sufficiently large $n$, the failure probability is at most $\exp(-n)$.
		This proves the lemma.
	\end{proof}
	We now establish an absorbing set that can simultaneously absorb leftover vertices and colors. This construction relies on the bipartite template in Lemma~\ref{lem:template}.
	\begin{lemma}\label{lem:absorbing-quant}
		Let $0<\alpha<1/2$ and $0<\gamma<1$, and put
		$$
		\nu=\frac{\alpha}{16},
		\qquad
		\mu=\frac{\min\{\gamma,\nu\}}{20000},
		\qquad
		\eta=\frac{\alpha\mu}{100}.
		$$
		There exists a constant $K_{\abs}=K_{\abs}(\alpha,\gamma)>0$ such that the following holds.
		Let $\{G_i:i\in[n]\}$ be a graph system on the same vertex set $V=[n]$
		satisfying $\delta(G_i)\ge\alpha n$ for every $i\in[n]$,
		and let $R_1,\ldots,R_n$ be independent samples of
		$G(n,K_{\abs}/n^2)$.
		Then, with probability at least $1-2\exp(-n)$,
		there exist sets $A\subseteq V$ and
		$C_A\subseteq[n]$ with $|A|\le\gamma n$ and
		$|C_A|=|A|-1$ such that, for every
		$U\subseteq V\setminus A$ and
		$D\subseteq[n]\setminus C_A$ satisfying
		$2\le |U|=|D|\le\eta n$, and every pair of distinct
		vertices $x,y\in U$, there is a rainbow $x$-$y$ path
		$P_{\abs}$ in $\{G_i\cup R_i:i\in[n]\}$ satisfying
		$V(P_{\abs})=A\cup U$ and
		$\col(P_{\abs})=C_A\cup D$.
	\end{lemma}
	
	\begin{proof}
		Let $\theta=\alpha\mu/1000=\eta/10$,
		$m=\lfloor\mu n\rfloor$, and $k=\lceil\theta n\rceil$.
		Let $K_1=K_1(\theta)$ and $K_2=K_2(\alpha)$ be the constants
		supplied by Lemmas~\ref{lem:uniform-connection}
		and~\ref{lem:triangle}, respectively, and choose
		$K_{\abs}\ge\max\{K_1,K_2\}$.
		Both properties are increasing under the addition of edges.
		Hence, by monotone coupling, the graph system
		$\{R_i:i\in[n]\}$ satisfies property~\ref{prop:uniform-E}
		with parameter $k$ with failure probability at most $\exp(-n)$,
		and satisfies the uniform absorber property of
		Lemma~\ref{lem:triangle} with failure probability at most
		$\exp(-n)$.
		A union bound shows that both properties hold simultaneously
		with probability at least $1-2\exp(-n)$.
		It remains to construct $A$ and $C_A$ deterministically whenever these two properties hold.
		
		We first choose a set $W\subseteq V$ of size $2m$ satisfying $|N_{G_i}(v)\cap W|\ge\alpha m$ for every $v\in V$ and $i\in[n]$. To establish its existence, let $\widetilde W$ be a uniformly random $2m$-element subset of $V$. For each $v\in V$ and $i\in[n]$, the random variable $X_{v,i}\coloneqq|N_{G_i}(v)\cap\widetilde W|$ has a hypergeometric distribution with expectation at least $2\alpha m$. By Lemma~\ref{lem:chernoff_hyper},
		$$
		\mathbb P(X_{v,i}<\alpha m)
		\le
		\mathbb P\left(X_{v,i}\le\frac{\mathbb E[X_{v,i}]}{2}\right)
		\le
		\exp\left(-\frac{\mathbb E[X_{v,i}]}{8}\right)
		\le
		\exp(-\alpha m/4).
		$$
		Consequently, a union bound gives
		$$
		\mathbb P\left(\exists\,v\in V,\ i\in[n]:
		|N_{G_i}(v)\cap\widetilde W|<\alpha m\right)
		\le
		n^2\exp(-\alpha m/4)
		=o(1).
		$$
		Hence a set $W$ with the required property exists. Fix one such set $W$, depending only on $\{G_i:i\in[n]\}$, and choose an arbitrary set $T\subseteq[n]$ of size $2m$.
		
		We now use the template from Lemma~\ref{lem:template} to organise the absorbers. Apply Lemma~\ref{lem:template} with parameter $m$.
		Label its left vertex class by a set
		$V_{\mathcal M}\subseteq V$ of size $7m$ containing $W$,
		and its right vertex class by a set
		$C_{\mathcal M}\subseteq[n]$ of size $7m$ containing $T$,
		so that $W$ and $T$ are the flexible sets.
		Such labels can be chosen since $7m\le n$.
		We regard the vertex labels and color labels as belonging
		to disjoint classes.
		Write $E(\mathcal M)=\{e_1,\ldots,e_t\}$, where
		$t=256\cdot7m=1792m$.
		
		For every edge $e=(v,c)\in E(\mathcal M)$, we choose a rainbow
		$(v;c)$-triangle absorber $(a_e,b_e;j_e)$.
		These absorbers are chosen successively.
		We define the \emph{forbidden vertex set} and the
		\emph{forbidden color set} to consist of the vertices
		and colors that have already been used, respectively.
		Initially, these sets are $V_{\mathcal M}$ and
		$C_{\mathcal M}$, respectively. Each absorber is chosen
		so that its two internal vertices lie outside the forbidden
		vertex set and its color lies outside the forbidden color set. After choosing an absorber, its two vertices $a_e,b_e$ and its color $j_e$ are added to the corresponding forbidden sets.
		During this construction, the forbidden sets have sizes at most
		$7m+2t=3591m$ and $7m+t=1799m$, respectively.
		Our choice of $\mu$ gives
		$3591m\le \frac{3591}{20000}\min\{\gamma,\nu\}n<\min\{\gamma,\nu\}n$.
		In particular, both forbidden sets have size less than $\nu n$,
		so Lemma~\ref{lem:triangle} applies at every choice.
		We thus obtain pairwise disjoint sets $\{a_e,b_e\}$,
		all contained in $V\setminus V_{\mathcal M}$, and
		pairwise distinct colors $j_e$, all outside
		$C_{\mathcal M}$, such that
		$a_ev\in G_c$, $vb_e\in G_{j_e}$, and
		$a_eb_e\in R_{j_e}$ whenever $e=(v,c)$.
		Put
		$V_0=\bigcup_{e\in E(\mathcal M)}\{a_e,b_e\}$ and
		$J_0=\{j_e:e\in E(\mathcal M)\}$.
		
		We next join these absorbers in the order
		$e_1,\ldots,e_t$.
		For each $1\le i<t$, we construct a rainbow path $L_i$
		of length $3$ from $b_{e_i}$ to $a_{e_{i+1}}$.
		Its internal vertices will avoid
		$V_{\mathcal M}\cup V_0$ and all previously chosen
		internal vertices, and its colors will avoid
		$C_{\mathcal M}\cup J_0$ and all previously used
		connection colors.
		Suppose that $L_1,\ldots,L_{i-1}$ have been chosen.
		Let $F_i=V_{\mathcal M}\cup V_0\cup
		\bigcup_{\ell<i}V(L_\ell)$ and
		$B_i=C_{\mathcal M}\cup J_0\cup
		\bigcup_{\ell<i}\col(L_\ell)$.
		Since $t=1792m$, we have
		$|F_i|\le 7m+2t+2(t-1)=7175m-2$ and
		$|B_i|\le 7m+t+3(t-1)=7175m-3$.
		By the choice of $\mu$,
		$7175m\le 7175\mu n
		=\frac{7175}{20000}\min\{\gamma,\nu\}n
		<\min\{\gamma,\nu\}n$.
		Set $Z=V\setminus F_i$, choose $c\in[n]\setminus B_i$,
		and put $J=[n]\setminus(B_i\cup\{c\})$.
		Then $|J|\ge(1-\nu)n-1\ge k+1$.
		Choose any $d\in J$.
		Since $|F_i|<\nu n$, for every $v\in V$ and $a\in[n]$
		we have $|N_{G_a}(v)\cap Z|
		\ge\alpha n-|F_i|\ge(\alpha-\nu)n\ge2k$.
		Moreover, $b_{e_i}$ and $a_{e_{i+1}}$ are distinct
		vertices in $V_0\subseteq F_i$.
		By Lemma~\ref{lem:three-edge}, there exists a rainbow
		$b_{e_i}$-$a_{e_{i+1}}$ path $L_i$ of length $3$
		with internal vertices in $Z$ and edge colors $c,j,d$
		for some $j\in J\setminus\{d\}$.
		Thus $L_i$ satisfies the required vertex and color
		disjointness conditions.
		Let $P_0$ be the rainbow path obtained by concatenating the edges $a_{e_i}b_{e_i}$, each with color $j_{e_i}$, and the paths $L_i$. Its endpoints are $w\coloneqq a_{e_1}$ and $w'\coloneqq b_{e_t}$, so $P_0$ is a rainbow $w$-$w'$ path. By construction, $V(P_0)\cap V_{\mathcal M}=\emptyset$ and $\col(P_0)\cap C_{\mathcal M}=\emptyset$. Moreover, $|V(P_0)|=2t+2(t-1)=4t-2$ and $|\col(P_0)|=t+3(t-1)=4t-3$. Set $A=V_{\mathcal M}\cup V(P_0)$ and $C_A=C_{\mathcal M}\cup\col(P_0)$. It follows that $|A|=7m+4t-2=7175m-2\le\gamma n$ and $|C_A|=7m+4t-3=|A|-1$.
		
		We now show that the sets $A$ and $C_A$ have the required universal absorption property.
		Fix $U\subseteq V\setminus A$ and
		$D\subseteq[n]\setminus C_A$ with
		$2\le |U|=|D|=r\le\eta n$, and fix distinct
		$x,y\in U$.
		Write $D=\{c_0,\ldots,c_{r-1}\}$ and
		$U\setminus\{x,y\}=\{z_1,\ldots,z_{r-2}\}$.
		Set $z_0=x$ and $z_{r-1}=w$.
		We will construct, for every $0\le i\le r-2$, a rainbow $z_i$-$z_{i+1}$ path $L'_i$ of length $3$, and one further rainbow $w'$-$y$ path $L'_{r-1}$ of length $3$.
		The paths $L'_0,\dots,L'_{r-2}$ will use, respectively, $c_0,\dots,c_{r-2}$ as their first edge colors, and the path $L'_{r-1}$ will use $c_{r-1}$ as its first edge color.
		All internal vertices will be chosen from $W$,
		and the other two colors of each path will be
		chosen from $T$.
		To verify that these paths can be chosen, suppose that for some $0\le j\le r-1$, the paths $L'_{j'}$ for all $0\le j'<j$ have already been constructed. We now construct the path $L'_j$.
		Let $W_{\mathrm{used}}\subseteq W$ and
		$T_{\mathrm{used}}\subseteq T$ denote the internal vertices
		and the colors from $T$ used so far, respectively.
		Set $Z=W\setminus W_{\mathrm{used}}$ and
		$J=T\setminus T_{\mathrm{used}}$.
		By the choice of the parameters, we have
		\[
		|Z|=|J|=2m-2j\ge2m-2r
		\ge2(\mu n-1)-2\eta n\ge k+1.
		\]
		Choose an arbitrary color $d\in J$.
		Let $u,v$ be the endpoints of $L'_j$, where
		$(u,v)=(z_j,z_{j+1})$ for $0\le j\le r-2$
		and $(u,v)=(w',y)$ for $j=r-1$.
		Since $u,v\in U\cup\{w,w'\}$ and
		$(U\cup\{w,w'\})\cap W=\emptyset$, we have $u,v\notin Z$.
		Moreover, $c_j\in D$ and $J\subseteq T\subseteq C_A$
		imply that $c_j\notin J$.
		By the defining property of $W$, for every $q\in V$
		and $a\in[n]$, we have
		\begin{align*}
			|N_{G_a}(q)\cap Z|
			\ge\alpha m-2r
			\ge\alpha(\mu n-1)-2\eta n
			=\frac{98}{100}\alpha\mu n-\alpha
			\ge2k.
		\end{align*}
		In particular, $|N_{G_{c_j}}(u)\cap Z|\ge2k$ and
		$|N_{G_d}(v)\cap Z|\ge2k$.
		Lemma~\ref{lem:three-edge} therefore yields a rainbow
		$u$-$v$ path $L'_j$ of length $3$ with internal vertices
		in $Z$, first edge color $c_j$, and the remaining two
		colors in $J$.
		
		Since $z_0=x$ and $z_{r-1}=w$, concatenating the paths $L'_0,\dots,L'_{r-2}$ gives a rainbow $x$-$w$ path $Q_L$, while $L'_{r-1}$ is itself a rainbow $w'$-$y$ path $Q_R$.
		When $r=2$, these are simply the connections from
		$x$ to $w$ and from $w'$ to $y$.
		The paths $Q_L$ and $Q_R$ are vertex-disjoint and
		have disjoint color sets.
		For the final used sets, we have $V(Q_L)\cup V(Q_R)=U\cup W_{\mathrm{used}}\cup\{w,w'\}$, $\col(Q_L)\cup\col(Q_R)=D\cup T_{\mathrm{used}}$, and $|W_{\mathrm{used}}|=|T_{\mathrm{used}}|=2r$.
		Since $2r\le2\eta n=\alpha\mu n/50\le m$, Lemma~\ref{lem:template}
		provides a perfect matching $M$ in bipartite graph
		$\mathcal M-(W_{\mathrm{used}}\cup T_{\mathrm{used}})$.
		For every $e=(v,c)\in M$, replace the edge $a_eb_e$
		of $P_0$ by the path $a_evb_e$, assigning colors
		$c,j_e$ to its two edges.
		For each $e\notin M$, retain the edge $a_eb_e$
		with color $j_e$.
		The matching $M$ covers every vertex of
		$V_{\mathcal M}\setminus W_{\mathrm{used}}$ and
		every color of $C_{\mathcal M}\setminus T_{\mathrm{used}}$
		exactly once.
		Since $V(P_0)$ is disjoint from $V_{\mathcal M}$ and $\col(P_0)$ is disjoint from $C_{\mathcal M}$, these replacements yield a rainbow $w$-$w'$ path $P_M$ with $V(P_M)=V(P_0)\cup(V_{\mathcal M}\setminus W_{\mathrm{used}})=A\setminus W_{\mathrm{used}}$ and $\col(P_M)=\col(P_0)\cup(C_{\mathcal M}\setminus T_{\mathrm{used}})=C_A\setminus T_{\mathrm{used}}$.
		The path $Q_L$ meets $P_M$ only at $w$, and $Q_R$
		meets $P_M$ only at $w'$.
		Their color sets are pairwise disjoint.
		Hence their concatenation is a rainbow $x$-$y$
		path $P_{\abs}$ with $V(P_{\abs})=A\cup U$ and
		$\col(P_{\abs})=C_A\cup D$, as desired.
	\end{proof}
	\subsection{A long rainbow path}
	In the previous subsection, we established the rainbow absorbing lemma. To complete the proof of the main theorem, it remains to find a rainbow path covering almost all remaining vertices. In this subsection, we obtain such a path via a rainbow variant of depth-first search.
	
	\textbf{Rainbow DFS algorithm.} Depth-first search (DFS) explores a graph by extending a path whenever possible and backtracking when no further extension is available. Aigner-Horev and Hefetz~\cite{AH_2021} used a rainbow version of this procedure for edge-colored graphs. We use a variant adapted to graph systems, with the additional restriction that every color, once used, remains
	unavailable throughout the search. In particular, a color is not made available again when its edge is removed from the current path.
	
	Let $\{R_i:i\in[n]\}$ be a graph system on the same vertex set $V=[n]$, and fix a nonempty set $W\subseteq V$ and a set $J\subseteq[n]$ of available colors. Using an edge $uv$ with color $j$ means that $uv\in E(R_j)$. If an edge belongs to several members of the system, we choose one of the corresponding available colors when using it. We shall use the following procedure to search for a rainbow path whose vertices lie in $W$ and whose colors are chosen from $J$.
	
	The algorithm maintains a stack $U$, a set $B$ of vertices whose exploration is complete, a set $Z$ of unvisited vertices, and a set $F\subseteq J$ of colors used so far. Whenever $U$ is nonempty, let $P$ denote the vertex sequence given by the stack order, with the top of the stack appearing last. We will verify below that $P$, together with the edges and colors selected by the algorithm, is always a rainbow path. In particular, the top of the stack is the last vertex of $P$. Initially, $U=B=F=\emptyset$ and $Z=W$. Fix arbitrary orderings of $W$ and $J$ to resolve all choices. The search proceeds according to the following rules.
	\begin{enumerate}
		\item If the stack $U$ is empty and $Z$ is nonempty, choose a vertex $v\in Z$, remove it from $Z$, and place it on the stack. We call each vertex introduced in this way a \textit{root}. No color is used in this step. 
		
		\item If the stack $U$ is nonempty, write $U=\{u_1,\ldots,u_t\}$ in stack order and write $Z=\{z_1,\ldots,z_m\}$ according to the fixed orderings. 
		\begin{itemize}
			\item If there exist $z_i\in Z$ and $j\in J\setminus F$ such that $u_tz_i\in E(R_j)$, then for the smallest such $i$, append $z_i$ to the rainbow path $P$ using color $j$, push $z_i$ onto the stack $U$, remove $z_i$ from $Z$, and add $j$ to $F$. 
			\item If no such $z_i\in Z$ is found, then $u_t$ is popped from $U$ and added to $B$. If $P$ contains an edge incident with $u_t$, that edge is also removed from $P$, but its color remains in $F$.
		\end{itemize}
	\end{enumerate}
	The search terminates when $U=Z=\emptyset$. In every step of the algorithm, either one vertex is moved from $Z$ to $U$ or one vertex is moved from $U$ to $B$. Consequently, the procedure terminates after finitely many steps. To make the procedure easier to follow, we summarize it in pseudocode in Algorithm~\ref{alg:rainbow-dfs}.
	\begin{algorithm}[htbp]
		\caption{Rainbow DFS algorithm}
		\label{alg:rainbow-dfs}
		\begin{algorithmic}[1]
			\Require graph system $\{R_i:i\in[n]\}$, nonempty $W\subseteq V$, $J\subseteq[n]$
			\Ensure stack $U$, sets $B,Z,F$
			\State \textbf{Initialization:} $U\gets\emptyset$, $B\gets\emptyset$, $Z\gets W$, $F\gets\emptyset$
			\While{$U\neq\emptyset$ \textbf{or} $Z\neq\emptyset$}
			\If{$U=\emptyset$}
			\State choose first $v\in Z$; remove $v$ from $Z$; push $v$ onto $U$
			\Comment{$v$ is a root}
			\Else
			\State let $u$ be the top of $U$
			\If{$\exists z\in Z,\ j\in J\setminus F$ with $uz\in E(R_j)$}
			\State choose first such $z$ and first eligible $j$
			\State push $z$ onto $U$ using color $j$; remove $z$ from $Z$; $F\gets F\cup\{j\}$
			\Else
			\State pop $u$ from $U$; $B\gets B\cup\{u\}$
			\State remove from the current path any edge incident with $u$
			\Comment{its color remains in $F$}
			\EndIf
			\EndIf
			\EndWhile
		\end{algorithmic}
	\end{algorithm}
	We next record the following properties of this algorithm.
	\begin{fact}\label{fact:dfs-properties}
		At every stage of the rainbow DFS algorithm, the following hold.
		\begin{enumerate}[label=\textnormal{(\roman*)}]
			\item If $h$ is the number of roots introduced so far, then $|F|=|W|-|Z|-h$.
			\item For every color $j\in J\setminus F$, there is no edge between $B$ and $Z$ in $R_j$.
			\item The sets $B$, $Z$, and $U$ are pairwise disjoint and satisfy $ W=B\cup Z\cup U $, and the stack $U$ is either empty or its vertices, in stack order, form a rainbow path with colors in $J$.
		\end{enumerate}
	\end{fact}
	\begin{proof}
		
		We first prove (i). Let $h$ be the number of roots introduced so far. The vertices that have been visited are exactly those in $W\setminus Z$, and there are $|W|-|Z|$ of them. Among these, exactly $h$ are roots, which are introduced without using any color. Every other visited vertex is introduced by extending the current path, and each such extension uses a distinct color from $J$, which is then added to $F$. Since colors are never removed from $F$, the set $F$ consists precisely of the colors used in these extensions. Therefore, $|F|$ equals the number of non-root visited vertices, that is, $|F|=|W|-|Z|-h$. 
		
		For (ii), consider the moment when a vertex $b$ is moved into $B$. By the algorithm, $b$ was the top vertex of $U$ and no extension was possible. Hence there is no $z\in Z$ and no $j\in J\setminus F$ with $bz\in E(R_j)$. Thus, at that moment, there is no edge between $b$ and $Z$ in any $R_j$ with $j\in J\setminus F$.
		After this moment, $Z$ only decreases and $F$ only increases, so the set of available colors $J\setminus F$ only decreases. Therefore, the absence of such edges remains true at every later stage. Since $b$ was arbitrary, the same holds for every vertex in $B$. Hence for every $j\in J\setminus F$, there is no edge between $B$ and $Z$ in $R_j$.
		
		Finally, (iii) is immediate by induction. Initially the stack is empty and $W=B\cup Z\cup U$ holds trivially. In every step, either one vertex is moved from $Z$ to $U$, or one vertex is moved from $U$ to $B$. When a vertex is moved from $Z$ to $U$, it either enters an empty stack without using an edge, in which case the rainbow path property holds trivially, or extends the current path by an edge of a new color, in which case the property is preserved because the new color is distinct. When a vertex is moved from $U$ to $B$, the last edge of the current path, if any, is deleted, and the remaining stack still forms a rainbow path. Hence the partition $W=B\cup Z\cup U$ and the rainbow path property are both preserved.
	\end{proof}
	
	
	The following deterministic consequence of property~\ref{prop:uniform-E} provides the almost spanning rainbow path needed for the final step.
	
	\begin{lemma}\label{lem:long-path}
		Let $\{R_i:i\in[n]\}$ be a graph system on $V$ satisfying
		property~\ref{prop:uniform-E} with parameter $k$.
		Let $W\subseteq V$ and $J\subseteq[n]$ satisfy
		$|W|\ge 2k$ and $|J|\ge |W|-1$.
		Then there is a rainbow path $P$ with vertices in $W$
		and colors in $J$ such that $|V(P)|\ge |W|-2k+1$.
	\end{lemma}
	
	\begin{proof}
		Run rainbow DFS on $W$ using the color set $J$. Every vertex is eventually moved into $B$, and each such move increases $|B|$ by one. Hence there is a first moment when $|B|=k$. At this moment, let $h\ge 1$ be the number of roots introduced so far. By property (i) of Fact~\ref{fact:dfs-properties}, we have
		$|F|=|W|-|Z|-h$, and hence
		$$
		|J\setminus F|
		=|J|-|F|
		\ge |W|-1-(|W|-|Z|-h)
		=|Z|+h-1
		\ge |Z|.
		$$
		
		Suppose that $|Z|\ge k$. Choose $X\subseteq Z$
		and $S\subseteq J\setminus F$ with $|X|=|S|=k$.
		By property (ii) of Fact~\ref{fact:dfs-properties}, there is no edge
		between $B$ and $X$ in any $R_j$ with $j\in S$.
		Since $B$ and $X$ are disjoint and both have size $k$,
		this contradicts property~\ref{prop:uniform-E} applied
		to $B$, $X$, and $S$.
		Therefore $|Z|\le k-1$. By property (iii) of Fact~\ref{fact:dfs-properties}, the stack $U$ has size $|W|-|B|-|Z|\ge |W|-2k+1$, and since $|W|\ge 2k$, it is nonempty and forms the required rainbow path $P$.
	\end{proof}
	
	\textbf{Remark.} Lemma~\ref{lem:long-path} leaves at most $2k-1$ vertices of $W$ uncovered. In particular, if $|W|\ge\beta n$ and $k\le\epsilon n$ for constants $0<2\epsilon<\beta<1$, then $|V(P)|\geq (\beta-2\epsilon)n+1$. Thus, when $\epsilon$ is sufficiently small compared with $\beta$, the rainbow path $P$ covers all but a small fraction of the vertices of $W$.
	
	\subsection{Proof of Theorem~\ref{thm:main}}
	Combining Lemma~\ref{lem:absorbing-quant} with Lemma~\ref{lem:long-path}, we state the resulting Hamiltonicity bound with an exponential failure probability, which is useful for subsequent applications.
	\begin{lemma}\label{lem:quant-HC}
		For every $\alpha\in(0,1/2)$, there exist constants
		$K=K(\alpha)>0$ and $m_0=m_0(\alpha)$ such that the following holds for every $m\ge m_0$. Let $\{H_i:i\in[m]\}$ be a graph system on the same vertex set $W_0=[m]$ with $\delta(H_i)\ge\alpha m$ for every $i\in[m]$. Let $S_1,\ldots,S_m$ be independent samples of $G(m,K/m^2)$ on $W_0$. Then
		\[
		\mathbb P\bigl(\{H_i\cup S_i:i\in[m]\}\text{ \emph{contains no transversal Hamilton cycle}}\bigr)\le \exp(-m/2).
		\]
	\end{lemma}
	\begin{proof}
		Fix $0<\alpha<1/2$ and put $\gamma=\alpha/100$. Let
		\[
		\nu=\frac{\alpha}{16},\qquad
		\mu=\frac{\min\{\gamma,\nu\}}{20000},\qquad
		\eta=\frac{\alpha\mu}{100},\qquad
		\theta=\frac{\eta}{10},\qquad
		k=\lceil\theta m\rceil.
		\]
		Let $K_{\abs}=K_{\abs}(\alpha,\gamma)$ be the constant from
		Lemma~\ref{lem:absorbing-quant}, let
		$K_1=K_1(\theta)$ be the constant from
		Lemma~\ref{lem:uniform-connection}, and set
		$K=K_{\abs}+K_1$.
		
		We expose the perturbation in two independent rounds. For each $i\in[m]$, generate $S_i^{(1)}\sim G(m,K_{\mathrm{abs}}/m^2)$ and $S_i^{(2)}\sim G(m,K_1/m^2)$, with all $2m$ random graphs mutually independent. For every $i\in\mathcal [n]$, the union of $S_i^{(1)}$ and $S_i^{(2)}$ has distribution $G(m,q)$, where
		\[
		q=1-\left(1-\frac{K_{\abs}}{m^2}\right)\left(1-\frac{K_1}{m^2}\right)
		=\frac{K}{m^2}-\frac{K_{\abs}K_1}{m^4}\le\frac{K}{m^2}.
		\]
		Thus these unions can be coupled as subgraphs of independent
		samples $S_i\sim G(m,K/m^2)$. By monotonicity, it suffices to find
		a transversal Hamilton cycle in
		$\bigl\{H_i\cup S_i^{(1)}\cup S_i^{(2)}:i\in[m]\bigr\}$.
		
		By Lemma~\ref{lem:absorbing-quant}, with probability
		at least $1-2\exp(-m)$, there exist sets $A\subseteq W_0$ and
		$C_A\subseteq[m]$ with $|A|\le\gamma m$ and $|C_A|=|A|-1$
		having the asserted absorption property in
		$\{H_i\cup S_i^{(1)}:i\in[m]\}$.
		Moreover, by Lemma~\ref{lem:uniform-connection},
		the graph system $\{S_i^{(2)}:i\in[m]\}$ satisfies
		property~\ref{prop:uniform-E} with parameter $k$ with
		probability at least $1-\exp(-m)$.
		By a union bound, both properties hold simultaneously
		with probability at least $1-3\exp(-m)\ge1-\exp(-m/2)$
		for sufficiently large $m$.
		Assuming that both properties hold, we shall construct
		a transversal Hamilton cycle in
		$\{H_i\cup S_i^{(1)}\cup S_i^{(2)}:i\in[m]\}$.
		
		Put $V'=W_0\setminus A$ and $C'=[m]\setminus C_A$.
		The identity $|C_A|=|A|-1$ gives the crucial balance $|C'|=|V'|+1$ and $|V'|\ge(1-\gamma)m\ge2k$ for
		sufficiently large $m$. Since property~\ref{prop:uniform-E}
		holds for all eligible vertex sets and color sets
		simultaneously, Lemma~\ref{lem:long-path} applies with
		$W=V'$ and $J=C'$. We obtain a rainbow path $P$ in
		$\bigl\{S_i^{(2)}:i\in[m]\bigr\}$ with vertices in $V'$, colors in
		$C'$, and $|V(P)|\ge|V'|-2k+1$. In particular, $P$ has at
		least three vertices for sufficiently large $m$. Let $x,y$
		be its endpoints and put $L=V'\setminus V(P)$, so that
		$|L|\le2k-1$.
		
		Set $U=L\cup\{x,y\}$ and $D=C'\setminus\col(P)$.
		Since $P$ is rainbow and has $|V(P)|-1$ edges,
		\[
		|D|=|C'|-|\col(P)|=(|V'|+1)-(|V(P)|-1)
		=|V'|-|V(P)|+2=|L|+2=|U|.
		\]
		Moreover, $|U|\ge2$, and for sufficiently large $m$,
		$|U|\le2k+1\le2\theta m+3=\eta m/5+3\le\eta m$.
		We also have $U\subseteq W_0\setminus A$ and
		$D\subseteq[m]\setminus C_A$. The absorption property
		therefore gives a rainbow $x$-$y$ path $P_{\abs}$ in
		$\bigl\{H_i\cup S_i^{(1)}:i\in[m]\bigr\}$ such that
		$V(P_{\abs})=A\cup U$ and
		$\col(P_{\abs})=C_A\cup D$.
		
		The paths $P$ and $P_{\abs}$ intersect exactly in their
		endpoints $x,y$, and their color sets are disjoint.
		Furthermore,
		$V(P)\cup V(P_{\abs})=V(P)\cup A\cup L=W_0$ and
		$\col(P)\cup\col(P_{\abs})
		=\col(P)\cup C_A\cup(C'\setminus\col(P))=[m]$. Both paths have at least two edges, and they meet only at $x,y$. The union of $P$ and $P_{\abs}$ is therefore a cycle that covers all vertices and uses every color exactly once, yielding a transversal Hamilton cycle in $\bigl\{H_i\cup S_i^{(1)}\cup S_i^{(2)}:i\in[m]\bigr\}$. This completes the proof.
	\end{proof}
	From Lemma~\ref{lem:quant-HC}, it is easy to complete the proof of Theorem~\ref{thm:main}.
	\begin{proof}[Proof of Theorem~\ref{thm:main}]
		Let $K=K(\alpha)$ and $m_0=m_0(\alpha)$ be the constants from Lemma~\ref{lem:quant-HC}. Set $C=K$. For every $n\ge m_0$, applying the lemma with $m=n$, $H_i=G_i$ and $S_i=R_i$ yields
		\[
		\mathbb P\bigl(\{G_i\cup R_i:i\in[n]\}\text{ contains no transversal Hamilton cycle}\bigr)
		\le \exp(-n/2)=o(1).
		\]
		Therefore, w.h.p., the graph system $\{G_i\cup R_i:i\in[n]\}$ contains a transversal Hamilton cycle.
	\end{proof}
	\section{Transversal perfect matchings}
	\label{sec:rainbow-perfect-matchings}
	In this section, we prove
	Theorem~\ref{thm:rainbow-perfect-matching}.
	As in the Hamiltonian case, our proof combines
	an absorbing structure with an almost spanning
	rainbow structure. However, the matching setting
	requires a different absorption mechanism,
	which simultaneously absorbs two uncovered
	vertices and one unused color.
	We first construct a suitable rainbow absorbing
	structure, then find an almost spanning rainbow
	matching using a maximality argument, and finally
	absorb the remaining vertices and colors to obtain
	a transversal perfect matching.
	
	Throughout this section, we assume that $n$ is even and write
	$\mathcal C=[n/2]$ for the color set. 
	We use property~\ref{prop:uniform-E} with the color set
	$\mathcal C=[n/2]$: for all disjoint sets
	$X,Y\subseteq V$ and every $S\subseteq\mathcal C$
	with $|X|=|Y|=|S|=k$, there exist
	$x\in X$, $y\in Y$, and $j\in S$ such that
	$xy\in R_j$.
	The proof of Lemma~\ref{lem:uniform-connection}
	applies verbatim to this smaller color set.
	Hence, for every fixed $0<\theta<1/2$,
	there exists a constant $K_1=K_1(\theta)>0$
	such that independent random graphs
	$R_i\sim G(n,K_1/n^2)$, $i\in\mathcal C$,
	satisfy property~\ref{prop:uniform-E} with
	$k=\lceil\theta n\rceil$ with probability
	at least $1-\exp(-n)$.
	\subsection{An absorbing lemma}
\begin{figure}[htbp]
		\centering
		\includegraphics[scale=1.35]{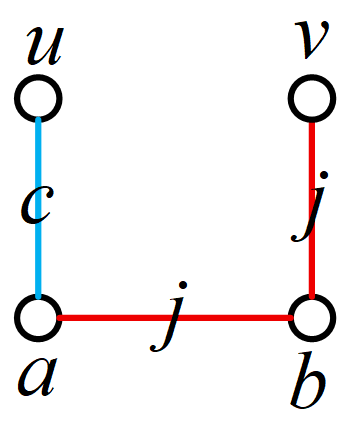}
		\caption{A rainbow $(u,v;c)$-absorber.}
		\label{PM_absorber_fig}
	\end{figure}

	Analogously to Definition~\ref{def:triangle-absorber}, we introduce the corresponding absorber for the perfect matching setting.
	\begin{definition}\label{def:PM-absorber}
		Let $\{G_i:i\in\mathcal C\}$ and $\{R_i:i\in\mathcal C\}$ be graph systems on the same vertex set $V=[n]$.
		For distinct $u,v\in V$ and $c\in\mathcal C$, a triple $(a,b;j)$ is called a rainbow $(u,v;c)$-absorber if $a,b,u,v$ are distinct,
		$j\ne c$, and
		\[ ua\in G_c,\qquad vb\in E(G_j),\qquad ab\in E(R_j). \]
	\end{definition}
	\textbf{Remark.} The non-absorbing state consists of the edge $ab$ with color $j$,
	while the absorbing state consists of the disjoint edges $ua$ and
	$vb$ with colors $c$ and $j$, respectively; see
	Figure~\ref{PM_absorber_fig}. 
	
	The following analogue of Lemma~\ref{lem:triangle} guarantees the existence of an absorber after excluding arbitrary small sets of vertices and colors.
	\begin{lemma}\label{lem:pm-uniform-absorber}
		Let $0<\alpha<1/2$ and put $\nu=\alpha/16$. There exists a constant $K_{\mathrm{pm}}=K_{\mathrm{pm}}(\alpha)>0$ such that the following holds for even $n$. Let $\{G_i:i\in\mathcal C\}$ be a graph system on the same vertex set $V=[n]$ satisfying $\delta(G_i)\ge\alpha n$ for every $i\in\mathcal C$, and let $R_i$, $i\in\mathcal C$, be independent samples of $G(n,K_{\mathrm{pm}}/n^2)$ on $V$. Then w.h.p. the following property holds: for every pair of distinct vertices $u,v\in V$, every $c\in\mathcal C$, and all sets $F\subseteq V$ and $B\subseteq\mathcal C$ with $|F|,|B|\le\nu n$, there exist distinct vertices $a,b\in V\setminus(F\cup\{u,v\})$ and a color $j\in\mathcal C\setminus(B\cup\{c\})$ such that $(a,b;j)$ is a rainbow $(u,v;c)$-absorber.
	\end{lemma}
	\begin{proof}
		Fix distinct vertices $u,v\in V$, a color $c\in\mathcal C$, and sets $F\subseteq V$ and $B\subseteq\mathcal C$ with $|F|,|B|\le\nu n$. For each color $j\in\mathcal C\setminus(B\cup\{c\})$, consider ordered pairs $(a,b)$ satisfying $a\in N_{G_c}(u)\setminus(F\cup\{u,v\})$ and 
		$b\in N_{G_j}(v)\setminus(F\cup\{u,v,a\})$.
		Since $\nu=\alpha/16$, there are at least $\alpha n-\nu n-1\ge\alpha n/2$ choices for $a$. For each such choice, there are at least $\alpha n-\nu n-2\ge\alpha n/2$ choices for $b$. Thus there are at least $\alpha^2n^2/4$ eligible ordered pairs. Since each unordered pair is represented by at most two ordered pairs, these give at least $\alpha^2n^2/8$ distinct candidate edges in $R_j$. Consequently, the probability that $R_j$ contains none of these candidate edges is at most
		$$
		\left(1-\frac{K_{\mathrm{pm}}}{n^2}\right)^{\alpha^2n^2/8}
		\le
		\exp\left(-\frac{K_{\mathrm{pm}}\alpha^2}{8}\right).
		$$
		The number of available colors is at least $n/2-\nu n-1\ge n/3$. Since the random graphs associated with distinct colors are independent, the probability that no suitable absorber exists for the fixed choice of $(u,v,c,F,B)$ is at most
		$$
		\exp\left(-\frac{K_{\mathrm{pm}}\alpha^2}{24}n\right).
		$$
		There are at most $n^3 4^n$ choices of $(u,v,c,F,B)$. Hence a union bound shows that the required uniform property fails with probability at most
		$$
		n^3 4^n
		\exp\left(-\frac{K_{\mathrm{pm}}\alpha^2}{24}n\right).
		$$
		We choose $K_{\mathrm{pm}}$ sufficiently large so that $K_{\mathrm{pm}}\alpha^2/24>\log 4+1$, which completes the proof.
	\end{proof}
	We use the template construction of
	Lemma~\ref{lem:absorbing-quant},
	with the template supplied by
	Lemma~\ref{lem:template}. Each left vertex of the template
	will represent a pair of vertices, and each selected absorber
	will replace one edge by two disjoint edges.
	
	\begin{lemma}
		\label{lem:matching-absorbing}
		Let $0<\alpha<1/2$ and $0<\gamma<1$, and put
		$$
		\nu=\frac{\alpha}{16},
		\qquad
		\mu=\frac{\min\{\gamma,\nu\}}{10000},
		\qquad
		\eta=\frac{\alpha\mu}{100}.
		$$
		There exists a constant
		$K_{\mathrm{abs}}^{\mathrm{pm}}
		=K_{\mathrm{abs}}^{\mathrm{pm}}(\alpha,\gamma)>0$
		such that the following holds for even $n$.
		Let $\{G_i:i\in\mathcal C\}$ be a family of graphs
		on $V=[n]$ satisfying $\delta(G_i)\ge\alpha n$
		for every $i\in\mathcal C$, and let
		$R_i$, $i\in\mathcal C$, be independent samples of
		$G(n,K_{\mathrm{abs}}^{\mathrm{pm}}/n^2)$.
		Then w.h.p. there exist a set $A\subseteq V$ of
		even size and a set $C_A\subseteq\mathcal C$ with
		$|A|\le\gamma n$ and $|C_A|=|A|/2$ such that
		the following holds.
		For every $U\subseteq V\setminus A$ and
		$D\subseteq\mathcal C\setminus C_A$ satisfying
		$|U|=2|D|$ and $|D|\le\eta n$,
		there is a rainbow perfect matching on $A\cup U$
		whose color set is precisely $C_A\cup D$.
	\end{lemma}
	
	\begin{proof}
		Let $m=\lfloor\mu n\rfloor$, $\theta=\eta/10$, and $k=\lceil\theta n\rceil$. Let $K_{\mathrm{pm}}=K_{\mathrm{pm}}(\alpha)$ and $K_1=K_1(\theta)$ be the constants from Lemma~\ref{lem:pm-uniform-absorber} and property~\ref{prop:uniform-E} (with parameter $k$ for the color set $\mathcal C$), respectively, as established at the beginning of this section. Choose $K_{\mathrm{abs}}^{\mathrm{pm}}\ge\max\{K_{\mathrm{pm}},K_1\}.$
		By monotone coupling and a union bound, the graph system
		$\{G_i\cup R_i:i\in\mathcal C\}$ satisfies the conclusion
		of Lemma~\ref{lem:pm-uniform-absorber}, and
		$\{R_i:i\in\mathcal C\}$ satisfies
		property~\ref{prop:uniform-E}, simultaneously with
		probability $1-o(1)$.
		Fix a realization for which both properties hold.
		
		We next fix a set $W\subseteq V$ of size $4m$ such that $|N_{G_i}(v)\cap W|\ge2\alpha m$ for every $v\in V$ and $i\in\mathcal C$. To establish its existence, let $\widetilde W$ be a uniformly random $4m$-element subset of $V$. For each $v\in V$ and $i\in\mathcal C$, the variable $|N_{G_i}(v)\cap\widetilde W|$ is hypergeometric with expectation at least $4\alpha m$. Lemma~\ref{lem:chernoff_hyper} therefore gives
		$$
		\mathbb P\left(|N_{G_i}(v)\cap\widetilde W|<2\alpha m\right)
		\le
		\exp\left( -\frac{\alpha m}{2}\right) .
		$$
		A union bound over all $v\in V$ and $i\in\mathcal C$
		shows that the probability of a violation is at most
		$n^2\exp(-\alpha m/2)=o(1)$. Hence such a set $W$ exists. Fix one chosen solely as a function of the deterministic graph system.
		
		Partition $W$ into $2m$ pairs and extend the resulting
		family $\mathcal P_{\mathrm{flex}}$ to a family
		$\mathcal P$ of $7m$ pairwise disjoint pairs in $V$.
		Write $V_{\mathcal P}=\bigcup_{P\in\mathcal P}P$ and note that $|V_{\mathcal P}|=14m$.
		Choose sets
		$T\subseteq C_{\mathcal M}\subseteq\mathcal C$
		with $|T|=2m$ and $|C_{\mathcal M}|=7m$.
		Apply Lemma~\ref{lem:template}, labelling the left
		class of the template $\mathcal M$ by
		$\mathcal P$ and its right class by
		$C_{\mathcal M}$.
		Its flexible sets are
		$\mathcal P_{\mathrm{flex}}$ and $T$.
		For each $P\in\mathcal P$, fix an ordering
		$P=\{u_P,v_P\}$.
		Let $t=|E(\mathcal M)|=1792m.$
		
		For each $e\in E(\mathcal M)$, choose an absorber
		$(a_e,b_e;j_e)$ for $(u_P,v_P;c)$ as in
		Lemma~\ref{lem:pm-uniform-absorber}, with all absorber
		vertices distinct and outside $V_{\mathcal P}$, and all
		colors $j_e$ distinct and outside $C_{\mathcal M}$.
		This is possible because the forbidden vertex set and the forbidden color set have sizes at most $14m+2t=3598m<\nu n$ and $7m+t=1799m<\nu n$, respectively. Here the forbidden vertex and color sets consist of
		the vertices and colors already used, respectively. Let $A=V_{\mathcal P}\cup\bigcup_{e\in E(\mathcal M)}\{a_e,b_e\}$ and $C_A=C_{\mathcal M}\cup\{j_e:e\in E(\mathcal M)\}$. Then $|A|=3598m\le\gamma n$ and $|C_A|=1799m=|A|/2$.
		
		It remains to verify the absorption property. Fix $U\subseteq V\setminus A$ and $D\subseteq\mathcal C\setminus C_A$ with $|U|=2|D|=2s$ and $s\le\eta n$. Write $D=\{c_1,\ldots,c_s\}$ and partition $U$ into pairs $\{u_\ell,v_\ell\}$ for $\ell\in[s]$. Let $\sigma:W\to W$ be the bijection defined by $\sigma(w)=w'$, where $w'\in W$ is the unique vertex such that $\{w,w'\}\in\mathcal P_{\mathrm{flex}}$.
		For each $\ell\in[s]$, we aim to absorb the pair $\{u_\ell,v_\ell\}$ and the color $c_\ell$ by constructing a rainbow matching with three edges. This matching covers $u_\ell,v_\ell$ and two previously unused flexible pairs from $\mathcal P_{\mathrm{flex}}$, and uses the colors $c_\ell$ and two previously unused colors from $T$.
		Suppose that some steps have been completed.
		Let $W_{\mathrm{used}}$ be the union of the
		flexible pairs used so far, and let
		$T_{\mathrm{used}}\subseteq T$ be the colors
		used from $T$.
		Put $Z=W\setminus W_{\mathrm{used}}$.
		Since $W_{\mathrm{used}}$ is a union of flexible
		pairs, $\sigma$ restricts to a bijection of $Z$.
		At every stage, at most $4s$ vertices of $W$ and at most $2s$ colors of $T$ have been used. Since $\eta=\alpha\mu/100$, $\theta=\eta/10$, and $s\le\eta n$, we have, for every $q\in V$ and $i\in\mathcal C$,
		\begin{align*}
			|N_{G_i}(q)\cap Z|
			\ge 2\alpha m-4s
			\ge 2\alpha(\mu n-1)-4\eta n
			=\frac{196}{100}\alpha\mu n-2\alpha
			\ge 4k.
		\end{align*}
		The number of unused colors in $T$ satisfies
		\[
		|T\setminus T_{\mathrm{used}}|
		\ge 2m-2s
		\ge 2(\mu n-1)-2\eta n
		\ge k+1.
		\]
		For each $\ell\in[s]$, choose
		$d\in T\setminus T_{\mathrm{used}}$, followed by disjoint
		sets $X\subseteq\sigma(N_{G_{c_\ell}}(u_\ell)\cap Z)$
		and $Y\subseteq\sigma(N_{G_d}(v_\ell)\cap Z)
		\setminus(X\cup\sigma(X))$ with $|X|=|Y|=k$. By the preceding neighborhood bounds and the estimate
		$|T\setminus T_{\mathrm{used}}|\ge k+1$, we can choose
		disjoint sets
		$X\subseteq\sigma(N_{G_{c_\ell}}(u_\ell)\cap Z)$ and
		$Y\subseteq\sigma(N_{G_d}(v_\ell)\cap Z)
		\setminus(X\cup\sigma(X))$,
		together with a set
		$S\subseteq T\setminus(T_{\mathrm{used}}\cup\{d\})$,
		such that $|X|=|Y|=|S|=k$.
		Property~\ref{prop:uniform-E} yields $x\in X$, $y\in Y$,
		and $j\in S$ such that $xy\in R_j$.
		Since $x,\sigma(x),y,\sigma(y)$ are pairwise distinct,
		the edges $u_\ell\sigma(x)$, $v_\ell\sigma(y)$, and $xy$,
		with respective colors $c_\ell,d,j$, form a rainbow
		matching. We then include the pairs containing $x$ and $y$
		in the set of used pairs and add $d$ and $j$ to
		$T_{\mathrm{used}}$.
		
		Let $\mathcal P_{\mathrm{used}}\subseteq\mathcal P_{\mathrm{flex}}$
		denote the set of used pairs, and let $N_U$ be the union
		of the constructed matchings. Then we can obtain $V(N_U)=U\cup\bigcup_{P\in\mathcal P_{\mathrm{used}}}P$, $\col(N_U)=D\cup T_{\mathrm{used}}$, and $|\mathcal P_{\mathrm{used}}|=|T_{\mathrm{used}}|=2s$. If $s=0$, take all these used sets and $N_U$ to be empty.
		Since $2s\le m$, Lemma~\ref{lem:template}
		gives a perfect matching
		$M^*$ in $\mathcal M-
		(\mathcal P_{\mathrm{used}}\cup T_{\mathrm{used}})$.
		For every $e=(P,c)\in M^*$, use
		the absorbing state of its absorber, namely
		$u_Pa_e$ and $v_Pb_e$ with colors $c,j_e$.
		For every $e\notin M^*$, retain
		$a_eb_e$ with color $j_e$.
		These edges form a rainbow matching covering
		all absorber vertices and all pairs in
		$\mathcal P\setminus\mathcal P_{\mathrm{used}}$.
		Its color set is
		$\{j_e:e\in E(\mathcal M)\}
		\cup
		\bigl(C_{\mathcal M}\setminus T_{\mathrm{used}}\bigr)$.
		This matching is vertex-disjoint and color-disjoint from $N_U$. Their union is therefore a rainbow perfect matching on $A\cup U$ with color set exactly $C_A\cup D$. This proves the lemma.
	\end{proof}
	
	\subsection{An almost covering lemma}
	
	For perfect matchings, the almost covering lemma is simpler than the long path lemma for Hamilton cycles. We say that a rainbow matching $M$ is \emph{maximal} if no edge can be added to $M$ while preserving both vertex-disjointness and the requirement that the assigned colors remain distinct. Property~\ref{prop:uniform-E} ensures that every maximal
	rainbow matching with balanced vertex and color sets leaves at most $2k-2$ vertices uncovered.
	
	\begin{lemma}
		\label{lem:matching-almost-covering}
		Let $\{R_i:i\in\mathcal C\}$ be a graph system
		on $V$ satisfying property~\ref{prop:uniform-E}
		with parameter $k$.
		Let $W\subseteq V$ and $J\subseteq\mathcal C$
		satisfy $|W|=2|J|$.
		Then there is a rainbow matching $M$ with vertices in $W$ and colors in $J$ such that $|V(M)| \geq |W| - 2k + 2$.
	\end{lemma}
	
	\begin{proof}
		Choose a maximal rainbow matching $M$ with vertices in $W$ and colors in $J$. Let $U=W\setminus V(M)$ and $D=J\setminus\col(M)$.
		Since $M$ covers $2|M|$ vertices and uses
		$|M|$ colors, the equality $|W|=2|J|$ gives
		$|U|=|W|-2|M|=2\bigl(|J|-|M|\bigr)=2|D|$.
		
		If $|D|\ge k$, then $|U|\ge2k$, so we may choose disjoint sets $X,Y\subseteq U$ with $|X|=|Y|=k$, and a set $S\subseteq D$ with $|S|=k$.
		Property~\ref{prop:uniform-E} gives an edge
		$xy\in R_j$ for some $x\in X$, $y\in Y$, and $j\in S$. Both endpoints are uncovered by $M$, and color $j$ is unused. Hence adding this edge with color $j$ to $M$ contradicts its maximality. Therefore $|D|\le k-1$, completing the proof.
	\end{proof}
	We now prove Theorem~\ref{thm:rainbow-perfect-matching}
	by applying Lemmas~\ref{lem:matching-almost-covering}
	and~\ref{lem:matching-absorbing}.
	\begin{proof}[Proof of
		Theorem~\ref{thm:rainbow-perfect-matching}]
		Fix $0<\alpha<1/2$ and put $\gamma=\alpha/100$. Throughout the proof, $n$ is even.
		Let
		$$
		\nu=\frac{\alpha}{16},
		\qquad
		\mu=\frac{\min\{\gamma,\nu\}}{10000},
		\qquad
		\eta=\frac{\alpha\mu}{100},
		\qquad
		\theta=\frac{\eta}{10},
		\qquad
		k=\lceil\theta n\rceil.
		$$
		Let
		$K_{\mathrm{abs}}^{\mathrm{pm}}
		=K_{\mathrm{abs}}^{\mathrm{pm}}(\alpha,\gamma)$
		be given by Lemma~\ref{lem:matching-absorbing}.
		Let $K_4=K_4(\theta)$ be a constant such that
		property~\ref{prop:uniform-E} holds with parameter $k$
		for the color set $\mathcal C=[n/2]$.
		Set
		$C=K_{\mathrm{abs}}^{\mathrm{pm}}+K_4$.
		
		We expose the perturbation in two independent rounds. For each $i\in\mathcal C$, independently generate
		$R_i^{(1)}
		\sim G\left(n,K_{\mathrm{abs}}^{\mathrm{pm}}/n^2\right)$ and $R_i^{(2)}\sim G\left(n,K_4/n^2\right)$,
		with all these random graphs mutually independent. For every $i\in\mathcal C$, the union of $R_i^{(1)}$ and $R_i^{(2)}$ has distribution $G(n,q)$, where
		$$
		\begin{aligned}
			q
			=
			1-
			\left(1-\frac{K_{\mathrm{abs}}^{\mathrm{pm}}}{n^2}\right)
			\left(1-\frac{K_4}{n^2}\right)
			=
			\frac{C}{n^2}
			-
			\frac{K_{\mathrm{abs}}^{\mathrm{pm}}K_4}{n^4}
			\le
			\frac{C}{n^2}.
		\end{aligned}
		$$
		Consequently, these unions can be coupled
		as subgraphs of independent samples
		$R_i\sim G(n,C/n^2)$.
		By monotonicity, it suffices to find a transversal
		perfect matching in $\bigl\{G_i\cup R_i^{(1)}\cup R_i^{(2)}:i\in\mathcal C\bigr\}$.
		
		By Lemma~\ref{lem:matching-absorbing}, w.h.p.
		there exist sets $A\subseteq V$ and
		$C_A\subseteq\mathcal C$ such that
		$|A|\le\gamma n$, $|C_A|=|A|/2$, and
		the asserted absorption property holds in
		$\bigl\{G_i\cup R_i^{(1)}:i\in\mathcal C\bigr\}$.
		Also, w.h.p. the graph system
		$\bigl\{R_i^{(2)}:i\in\mathcal C\bigr\}$ satisfies
		property~\ref{prop:uniform-E} with parameter $k$.
		
		Let $V'=V\setminus A$ and $C'=\mathcal C\setminus C_A$. Since $|\mathcal C|=n/2$ and $|C_A|=|A|/2$, we have $|V'|=n-|A|=2(n/2-|C_A|)=2|C'|$.
		Apply Lemma~\ref{lem:matching-almost-covering}
		to the graph system $\bigl\{R_i^{(2)}:i\in\mathcal C\bigr\}$
		with $W=V'$ and $J=C'$.
		This follows from property~\ref{prop:uniform-E}
		holding simultaneously for all admissible
		vertex and color sets.
		We obtain a rainbow matching $M_0$ with vertices in $V'$ and colors in $C'$ such that, setting $U=V'\setminus V(M_0)$ and $D=C'\setminus\col(M_0)$, we have $|U|=2|D|$ and $|D|\le k-1<\theta n\le\eta n$. Moreover, $U\subseteq V\setminus A$ and $D\subseteq\mathcal C\setminus C_A$.
		
		Lemma~\ref{lem:matching-absorbing} yields a transversal
		perfect matching $M_A$ on $A\cup U$ in
		$\{G_i\cup R_i^{(1)}:i\in\mathcal C\}$ with
		$\col(M_A)=C_A\cup D$.
		The matchings $M_0$ and $M_A$ are vertex-disjoint
		and color-disjoint. Moreover,
		$V(M_0)\cup V(M_A)=V(M_0)\cup A\cup U=V$ and
		$\col(M_0)\cup\col(M_A)=\col(M_0)\cup C_A\cup D
		=\mathcal C$.
		Consequently, $M_0\cup M_A$ is a transversal perfect
		matching in
		$\{G_i\cup R_i^{(1)}\cup R_i^{(2)}:i\in\mathcal C\}$.
	\end{proof}
	
	\section{Proof of the counting theorem}
	\label{sec:counting}
	
	In this section, we prove
	Theorems~\ref{thm:counting-rainbow-HC}
	and~\ref{thm:counting-rainbow-perfect-matching}.
	We count distinct transversal structures according to
	their edge sets, provided that each edge set admits
	a compatible color assignment.
	Our counting arguments use an auxiliary random graph
	$F\sim G(n,L/n)$, where $L>0$ is a sufficiently large
	constant.
	Given a graph system
	$\{G_i:i\in[m]\}$, we consider the sampled
	system $\mathcal G_F=\{G_i\cap F:i\in[m]\}$.
	We construct large rainbow subgraphs in $\mathcal G_F$
	and extend them to transversal spanning structures
	in the perturbed system
	$\mathcal H_{\mathrm{A}}=\{G_i\cup R_i:i\in[m]\}$,
	while retaining a sufficiently large number of edges
	of $F$. This yields lower bounds on the numbers of
	distinct transversal Hamilton cycles
	and perfect matchings.
	
	Let $\{G_i:i\in[m]\}$ be a graph system
	on the same vertex set $V=[n]$, and let $F$ be a graph on $V$.
	For every $i\in[m]$ and $U\subseteq V$, define
	\begin{equation}\label{eq:def_Gamma}
		\Gamma_i(U)
		=\{v\in V:|N_{G_i\cap F}(v)\cap U|\ge3\}.
	\end{equation}
	We first establish two auxiliary lemmas used in the proofs.
	\begin{lemma}\label{lem:counting-sampling}
		Let $0<\tau<\alpha<1$, $0<\lambda\le1$ be fixed constants, and
		let $1\le m\le n$. Then there exists a constant $L=L(\tau,\lambda)>0$ such that the following hold. Suppose that
		$\{G_i:i\in[m]\}$ is a graph system on the same vertex set
		$V=[n]$ satisfying $\delta(G_i)\ge\alpha n$
		for every $i\in[m]$, and let
		$F\sim G(n,L/n)$.
		Then, w.h.p., $|\Gamma_i(U)|\ge(\alpha-\tau)n$
		simultaneously for every $i\in[m]$ and every
		$U\subseteq V$ with $|U|\ge\lambda n$.
	\end{lemma}
	
	\begin{proof}
		Let $0<\tau<\alpha<1$ and $0<\lambda\le1$ be fixed constants. Choose $L=L(\tau,\lambda)>0$ sufficiently large so that $L\lambda\tau/16>\log4+2$.
		
		Fix an arbitrary $i\in[m]$ and arbitrary sets
		$U,X\subseteq V$ satisfying
		$|U|\ge\lambda n$ and $|X|<(\alpha-\tau)n$.
		Let $\mathcal E_i(U,X)$ denote the set of edges of
		$G_i$ with one endpoint in $U$ and the other in
		$V\setminus X$.
		For every $u\in U$ and every $i\in[m]$, the minimum degree condition
		$\delta(G_i)\ge\alpha n$ implies that
		\begin{equation}\label{eq:counting-N_{G_i}}
			|N_{G_i}(u)\setminus X|
			\ge\deg_{G_i}(u)-|X|
			\ge\alpha n-|X|>\tau n.
		\end{equation}
		Moreover, by~\eqref{eq:counting-N_{G_i}}, we have
		\begin{equation}\label{eq:size_E_i}
			|\mathcal E_i(U,X)|
			\ge\frac{\sum_{u\in U}|N_{G_i}(u)\setminus X|}{2}
			>\frac{|U|\tau n}{2}
			\ge\frac{\lambda\tau n^2}{2}.
		\end{equation}
		Set
		$ Y_i(U,X)\coloneqq|E(F)\cap\mathcal E_i(U,X)| $. Since $F\sim G(n,L/n)$, we have
		$Y_i(U,X)\sim
		\operatorname{Bin}\left(|\mathcal E_i(U,X)|,\frac Ln\right)$. Consequently, by~\eqref{eq:size_E_i}, we obtain
		\begin{equation}\label{eq:counting-sampling-mean}
			\mathbb E\left[ Y_i(U,X)\right]
			=\frac Ln|\mathcal E_i(U,X)|
			\ge\frac{L\lambda\tau n}{2}>4n,
		\end{equation}
		where the last inequality follows from the choice
		of $L$.
		
		If $\Gamma_i(U)\subseteq X$, then, by the definition
		of $\Gamma_i(U)$ given in~\eqref{eq:def_Gamma}, we have
		$ |N_{G_i\cap F}(v)\cap U|\le2 $
		for every $ v\in V\setminus X $.
		Consequently, 
		\[
		Y_i(U,X)
		\le\sum_{v\in V\setminus X}
		|N_{G_i\cap F}(v)\cap U|
		\le 2|V\setminus X|
		\le 2n.
		\]
		Since $2n<\mathbb E\left[ Y_i(U,X)\right]/2$ by
		\eqref{eq:counting-sampling-mean},
		Lemma~\ref{lem:chernoff_hyper} yields
		\[
		\begin{aligned}
			\mathbb P\bigl(\Gamma_i(U)\subseteq X\bigr)
			&\le\mathbb P\left(Y_i(U,X)\le2n\right)\\
			&\le\mathbb P\left(Y_i(U,X)
			\le\frac{\mathbb E\left[ Y_i(U,X)\right]}2\right)\\
			&\le\exp\left(-\frac{\mathbb E\left[ Y_i(U,X)\right]}8\right)\\
			&\le\exp\left(-\frac{L\lambda\tau n}{16}\right).
		\end{aligned}
		\]
		A union bound over all $i\in[m]$ and all pairs of sets
		$U,X\subseteq V$ with $|U|\ge\lambda n$ and
		$|X|<(\alpha-\tau)n$ gives a failure probability of at most
		\[
		m4^n\exp\left(-\frac{L\lambda\tau n}{16}\right)
		\le n\exp(-2n)=o(1),
		\]
		since $L\lambda\tau/16>\log4+2$. This proves the lemma.
	\end{proof}
	
	\begin{lemma}\label{lem:counting-large-matching}
		Let $0<\tau<\alpha<1$, $0<\lambda\le1$, and 
		$0\le\gamma<\alpha-\tau$.
		Let $\{G_i:i\in[m]\}$ be a graph system
		on the same vertex set $V=[n]$, and let $F$ be a graph
		on $V$ satisfying
		$|\Gamma_i(U)|\ge(\alpha-\tau)n$ for every $i\in[m]$
		and every $U\subseteq V$ with $|U|\ge\lambda n$.
		Let $A\subseteq V$ satisfy $|A|\le\gamma n$,
		and let $M_0$ be a matching on $V$, possibly empty.
		Set $t=\lfloor(\alpha-\tau-\gamma)n\rfloor\ge1$.
		If $J\subseteq[m]$ satisfies $|J|\ge t+1$ and
		$|V\setminus A|-2(t-1)\ge\lambda n$, then the graph
		system
		$ \left\{
		\bigl((G_i\cap F)[V\setminus A]-E(M_0):i\in J
		\right\} $
		contains a rainbow matching of size $t$.
	\end{lemma}
	
	\begin{proof}
		For each $i\in J$, let $F_i$ be the graph on $V\setminus A$ with edge set
		$E((G_i\cap F)[V\setminus A])- E(M_0)$.
		Choose a rainbow matching $M$ of maximum size in
		$\{F_i:i\in J\}$. Suppose that $|M|<t$, and set
		$U=V\setminus(A\cup V(M))$.
		Then $|U|\ge\lambda n$, and there are two distinct
		colors $c_1,c_2\in J\setminus\col(M)$.
		For $i\in[2]$, let $X_i=\Gamma_{c_i}(U)\setminus A$; then
		\begin{equation}\label{eq:size_X}
			|X_i|
			=|\Gamma_{c_i}(U)\setminus A|
			\ge|\Gamma_{c_i}(U)|-|A|
			\ge(\alpha-\tau-\gamma)n
			\ge t>|M|.
		\end{equation}
		Moreover, since $M_0$ is a matching,
		$\deg_{M_0}(x)\le1$ for every $x\in V$.
		Thus, for every $i\in[2]$ and $x\in X_i$,
		\begin{equation}\label{eq:counting-large-matching-neighborhood}
			|N_{F_{c_i}}(x)\cap U|
			\ge |N_{G_{c_i}\cap F}(x)\cap U|-\deg_{M_0}(x)
			\ge 2.
		\end{equation}
		We claim that $X_i\subseteq V(M)$ for each
		$i\in[2]$. Suppose, for contradiction, that there
		exist $i\in[2]$ and $x\in X_i\setminus V(M)$.
		Since $X_i\subseteq V\setminus A$ and
		$U=V\setminus(A\cup V(M))$, we have $x\in U$.
		By \eqref{eq:counting-large-matching-neighborhood},
		there exists $y\in N_{F_{c_i}}(x)\cap U$.
		Thus, $xy\in E(F_{c_i})$, and both endpoints of $xy$
		are uncovered by $M$. Since $c_i\notin\col(M)$,
		adding $xy$ to $M$ with color $c_i$ yields a larger
		rainbow matching, contradicting the maximality of $M$.

		Let $\sigma:V(M)\to V(M)$ be the bijection defined by
		$\sigma(v)=u$ whenever $uv\in M$.
		Thus, we have $|\sigma(X_1)|=|X_1|$. Moreover, by~\eqref{eq:size_X}, we have
		\[
		|\sigma(X_1)|+|X_2|
		=|X_1|+|X_2|
		>2|M|=|V(M)|.
		\]
		It follows that
		$\sigma(X_1)\cap X_2\ne\varnothing$.
		Consequently, there exists an edge $xy\in M$
		such that $x\in X_1$ and $y\in X_2$.
		By the definition of $\Gamma_{c_1}(U)$ and
		$\Gamma_{c_2}(U)$ given in~\eqref{eq:def_Gamma}, and since deleting the edges of
		$M_0$ removes at most one incident edge at each
		vertex, both $x$ and $y$ have at least two neighbors
		in $U$ in their respective graphs $F_{c_1}$ and $F_{c_2}$.
		We may therefore choose distinct vertices
		$ u\in N_{F_{c_1}}(x)\cap U $ and $ v\in N_{F_{c_2}}(y)\cap U $.
		Replacing the edge $xy$ by the two edges $xu$
		and $yv$, assigned colors $c_1$ and $c_2$,
		respectively, produces a rainbow matching of size
		$|M|+1$. This contradicts the maximality of $M$.
		Hence $|M|\ge t$, and any $t$ edges of $M$
		form the required rainbow matching.
	\end{proof}
	
	\subsection{Counting transversal Hamilton cycles}
	\label{subsec:counting-HC}
	
	To prove Theorem~\ref{thm:counting-rainbow-HC},
	we first construct a rainbow linear forest with sufficiently
	many edges in the sampled graph and then extend it to a
	transversal Hamilton cycle while retaining most of its edges. We shall also need the following directed analogue of Lemma~\ref{lem:long-path}.
	
	\begin{lemma}\label{lem:counting-directed-path}
		Let $\{D_j:j\in J\}$ be a system of directed graphs
		on the same vertex set $W$, and let $k\ge1$ be an integer.
		Suppose that $|W|\ge2k$, $|J|\ge|W|-1$, and that for
		any disjoint sets $X,Y\subseteq W$ and any color set
		$S\subseteq J$ with $|X|=|Y|=|S|=k$, there exist
		$x\in X$, $y\in Y$, and $j\in S$ such that
		$D_j$ contains an arc from $x$ to $y$.
		Then there is a directed rainbow path $P$ such that
		$|V(P)|\ge|W|-2k+1$.
	\end{lemma}
	
	\begin{proof}
		The proof follows that of Lemma~\ref{lem:long-path},
		with the rainbow DFS algorithm restricted to extensions
		along arcs directed from the top of the stack to unvisited
		vertices. As before, colors remain unavailable after
		backtracking. Properties \textnormal{(i)}--\textnormal{(iii)}
		of Fact~\ref{fact:dfs-properties} remain valid, with
		\textnormal{(ii)} asserting that there is no arc from $B$
		to $Z$ in $D_j$ for every $j\in J\setminus F$, and the
		rainbow path in \textnormal{(iii)} being directed.
		The argument in the proof of Lemma~\ref{lem:long-path}
		then yields a directed rainbow path $P$ with
		$|V(P)|\ge|W|-2k+1$.
	\end{proof}
	We also use the following lemma, which bounds the number of short cycles in the random sample $F$.
	\begin{lemma}\label{lem:counting-short-cycles}
		Let $L>0$ and let $h\ge3$ be a fixed integer.
		If $F\sim G(n,L/n)$, then w.h.p.\ $F$ contains
		at most $\sqrt n$ cycles of length at most $h$.
	\end{lemma}
	
	\begin{proof}
		For each integer $\ell$ with $3\le\ell\le h$,
		let $Z_\ell$ denote the number of cycles of length
		$\ell$ in $F$, and put
		$ Z_{\le h}\coloneqq\sum_{\ell=3}^h Z_\ell $.
		There are $\binom n\ell(\ell-1)!/2$ possible cycles
		of length $\ell$, each of which appears in $F$
		with probability $(L/n)^\ell$. Hence
		\[
		\mathbb E[Z_{\le h}]
		=\sum_{\ell=3}^h\mathbb E[Z_\ell]
		=\sum_{\ell=3}^h
		\binom n\ell\frac{(\ell-1)!}{2}
		\left(\frac Ln\right)^\ell
		\le\sum_{\ell=3}^h\frac{L^\ell}{2\ell}
		=O_{L,h}(1).
		\]
		Since $L$ and $h$ are fixed, Markov's inequality gives
		\[
		\mathbb P(Z_{\le h}>\sqrt n)
		\le
		\frac{\mathbb E[Z_{\le h}]}{\sqrt n}
		=O_{L,h}(n^{-1/2})
		=o(1).
		\]
		The lemma follows.
	\end{proof}
	We now prove Theorem~\ref{thm:counting-rainbow-HC} by following the sampling strategy described above: we apply Lemma~\ref{lem:counting-large-matching} to construct a large rainbow forest in the sampled system $\mathcal{G}_F$, use Lemma~\ref{lem:counting-directed-path} and property~\ref{prop:uniform-E} to connect its components into a long rainbow path, and apply Lemma~\ref{lem:absorbing-quant} to complete this path to a transversal Hamilton cycle. The number of edges of $F$ retained in this construction is then converted into a counting bound via a union bound.
	\begin{proof}[Proof of Theorem~\ref{thm:counting-rainbow-HC}]
		Fix $0<\alpha<1/2$ and $\varepsilon>0$, and put
		$\delta=\min\{\alpha,\varepsilon\}/32$,
		$\gamma=\tau=\delta$,
		$\lambda=(1-2\alpha)/2$,
		$t=\lfloor(\alpha-2\delta)n\rfloor$, and
		$h=\lceil2/\delta\rceil$.
		Choose $\theta>0$ sufficiently small that
		$8h\theta$ is less than both $\delta$ and the absorption
		constant in Lemma~\ref{lem:absorbing-quant}, and set
		$k=\lceil\theta n\rceil$.
		Let $K_{\abs}=K_{\abs}(\alpha,\gamma)>0$ and $K_1=K_1(\theta)$
		denote the perturbation constant from
		Lemma~\ref{lem:absorbing-quant} and the constant in
		Lemma~\ref{lem:uniform-connection}, respectively.
		Choose $L>0$ so that
		$L\lambda\delta/16>\log4+2$, and choose
		$C=C(\alpha,\varepsilon)$ sufficiently large so that
		$C\ge\max\{K_{\abs},K_1\}$.  Let $\{G_i:i\in[n]\}$ be a graph system on the same vertex set $V=[n]$ satisfying $\delta(G_i)\ge\alpha n$ for every $i\in[n]$, and let $R_1,\ldots,R_n$ be independent samples of $G(n,C/n^2)$. Let $\mathcal H_{\mathrm{A}}=\{G_i\cup R_i:i\in[n]\}$.
		
		The absorption conclusion of
		Lemma~\ref{lem:absorbing-quant} and
		property~\ref{prop:uniform-E} hold simultaneously
		with probability $1-o(1)$.
		It therefore suffices to establish the counting lower
		bound for every realization satisfying both properties.
		We now fix such a realization and choose $A$ and $C_A$
		as in Lemma~\ref{lem:absorbing-quant}.
		
		Let $F\sim G(n,L/n)$ be independent of the random graphs
		$R_i$ for every $i\in[n]$.
		By Lemmas~\ref{lem:counting-sampling} and
		\ref{lem:counting-short-cycles}, w.h.p., the graph $F$ satisfies
		$|\Gamma_i(U)|\ge(\alpha-\delta)n$ for every
		$i\in[n]$ and $U\subseteq V$ with $|U|\ge\lambda n$,
		and contains at most $\sqrt n$ cycles of length at most $h$.
		Partition $C'$ into two sets $J_1,J_2$ whose sizes
		differ by at most one. Since $|C'|=|V'|+1$ and
		$|A|\le\delta n$, we have
		\[
		|J_1|,|J_2|
		\ge\frac{|C'|-1}{2}
		=\frac{|V'|}{2}
		\ge\frac{(1-\delta)n}{2}
		\ge t+1,
		\]
		where the last inequality follows from
		$1/2-\alpha+3\delta/2>0$.
		Moreover,
		$|V'|-2(t-1)\ge(1-2\alpha+3\delta)n
		\ge\lambda n$.
		Applying Lemma~\ref{lem:counting-large-matching}
		with $J=J_1$ and $M_0=\varnothing$, we obtain
		a rainbow matching $M_1$ of size $t$ in
		$\{(G_i\cap F)[V']:i\in J_1\}$.
		Applying the same lemma with $J=J_2$ and $M_0=M_1$
		gives a rainbow matching $M_2$ of size $t$ whose
		edge set is disjoint from $E(M_1)$.
		Consequently, $M_1\cup M_2$ is a simple graph with $2t$ edges, all belonging to $F$, and maximum degree at most $2$.
		
		The components of $M_1\cup M_2$ are paths, isolated
		vertices, and even cycles. By Lemma~\ref{lem:counting-short-cycles},
		at most $\sqrt n$ cycle components have length at most
		$h$, while at most $n/h$ have greater length.
		Delete one edge from each cycle to obtain a collection
		of vertex-disjoint paths and isolated vertices.
		Then subdivide each resulting path into paths with
		at most $h$ vertices by deleting additional edges.
		More precisely, a path on $v$ vertices can be divided
		into paths on at most $h$ vertices by deleting at most
		$\lfloor(v-1)/h\rfloor\le v/h$ edges.
		Since the number of cycle components of length at most
		$h$ is at most $\sqrt n$, and the number of cycle
		components of length greater than $h$ is at most
		$n/h$, the total number of edges deleted in the first
		step is at most $\sqrt n+n/h$.
		The second step requires at most $n/h$ further
		edge deletions.
		Consequently, including all isolated vertices of $V'$,
		we obtain a rainbow forest $\mathcal P$ spanning $V'$,
		whose components are paths on at most $h$ vertices,
		and
		$e(\mathcal P)\ge2t-\sqrt n-2n/h$.
		Let $\kappa$ be the number of components of $\mathcal P$.
		Then $\kappa\ge|V'|/h\ge(1-\delta)n/h\ge2k$,
		where the last inequality follows from the choice of
		$\theta$ and $\delta<1/64$.
		Since $e(\mathcal P)=|V'|-\kappa$, the remaining color set
		$J=C'\setminus\col(\mathcal P)$ satisfies $|J|=\kappa+1$.
		
		Orient each path component $P$ arbitrarily, and let $a_P$ and $b_P$
		denote its initial and terminal vertices, respectively. In particular, if $P$ is an isolated vertex, then $a_P=b_P$. For each $j\in J$, define a directed graph $D_j$ on the
		components of $\mathcal P$ by placing an arc from $P$ to $Q$,
		for distinct components $P$ and $Q$, whenever $b_Pa_Q\in R_j$. If $\mathcal X$ and $\mathcal Y$ are disjoint families of
		$k$ components, then $\{b_P:P\in\mathcal X\}$ and
		$\{a_Q:Q\in\mathcal Y\}$ are disjoint $k$-element vertex sets. Property~\ref{prop:uniform-E} therefore
		gives the hypothesis of Lemma~\ref{lem:counting-directed-path}
		for $\{D_j:j\in J\}$. The directed rainbow path obtained from
		Lemma~\ref{lem:counting-directed-path} contains at least
		$\kappa-2k+1$ components. Replacing its vertices
		by their oriented path components and its arcs by the
		corresponding random edges gives a rainbow path $P$
		in $\mathcal H_{\mathrm{A}}$. The colors used on the connecting arcs are distinct elements of $J$, whereas the colors used on the path components are
		distinct elements of $C'\setminus J$.
		At most $2k-1$ components are omitted. Consequently,
		$|V'\setminus V(P)|\le(2k-1)h$, and $P$ retains at least
		$2t-\sqrt n-2n/h-(2k-1)h$ edges of $F$.
		Moreover, $P$ has at least three vertices, since
		$\kappa-2k+1\ge((1-\delta)/h-2\theta)n-1\ge3$.
		
		Let $x,y$ be the endpoints of $P$, and put
		$U=(V'\setminus V(P))\cup\{x,y\}$ and
		$D=C'\setminus\col(P)$. Since $|C'|=|V'|+1$,
		we have $|D|=|V'|+1-(|V(P)|-1)
		=|V'\setminus V(P)|+2=|U|$.
		Furthermore, $2\le|U|\le(2k-1)h+2
		\le2\theta hn+h+2$.
		Since, by the choice of $\theta$, the bound on $|U|$ satisfies the
		hypothesis of Lemma~\ref{lem:absorbing-quant}, which therefore gives
		a rainbow $x$-$y$ path $P_A$ with vertex set $A\cup U$ and color set
		$C_A\cup D$. The paths $P$ and $P_A$
		intersect exactly in their endpoints, and their color
		sets are disjoint. Consequently, the union of $P$ and $P_A$ is a transversal Hamilton cycle $Q$ containing every edge of $P$.
		
		Since $2/h\le\delta$ and $8h\theta<\delta$, we obtain
		\begin{align*}
			|E(Q)\cap E(F)|
			&\ge2t-\sqrt n-\frac{2n}{h}-(2k-1)h\\
			&\ge(2\alpha-4\delta)n
			-\sqrt n-2-\delta n-2\theta hn-h\\
			&\ge(2\alpha-6\delta)n.
		\end{align*}
		Thus every $F$ satisfying
		the two conclusions of Lemmas~\ref{lem:counting-sampling}
		and~\ref{lem:counting-short-cycles} yields a Hamilton
		cycle with at least
		$s=\lfloor(2\alpha-6\delta)n\rfloor$ edges in $F$.
		
		Let $\mathscr Q$ be the family of Hamilton cycles
		admitting transversal color assignments in the fixed
		graph system $\mathcal H_{\mathrm{A}}$, with cycles identified by
		their edge sets. For each fixed $Q\in\mathscr Q$,
		the random variable $|E(Q)\cap E(F)|$ has distribution
		$\operatorname{Bin}(n,L/n)$. Hence
		\begin{equation}\label{eq:E_Q}
			\mathbb P(|E(Q)\cap E(F)|\ge s)
			\le\binom ns\left(\frac{L}{n}\right)^s\le2^n\left(\frac{L}{n}\right)^s
		\end{equation}
		Let $\mathcal E_{\mathrm{hc}}$ denote the event that $F$ satisfies the two
		conclusions of Lemmas~\ref{lem:counting-sampling}
		and~\ref{lem:counting-short-cycles}. These lemmas give
		$\mathbb P(\mathcal E_{\mathrm{hc}})\ge1/2$. Furthermore, for every
		$F\in\mathcal E_{\mathrm{hc}}$, the preceding construction yields some
		$Q\in\mathscr Q$ with $|E(Q)\cap E(F)|\ge s$. Consequently,
		$\mathcal E_{\mathrm{hc}}\subseteq\bigcup_{Q\in\mathscr Q}
		\{|E(Q)\cap E(F)|\ge s\}$, and hence
		\begin{equation}\label{eq:double}
			\frac12
			\le \mathbb P(\mathcal E_{\mathrm{hc}})
			\le \mathbb P\Bigl(\bigcup_{Q\in\mathscr Q}
			\{|E(Q)\cap E(F)|\ge s\}\Bigr)
			\le \sum_{Q\in\mathscr Q}
			\mathbb P\bigl(|E(Q)\cap E(F)|\ge s\bigr).
		\end{equation}
		Combining~\eqref{eq:E_Q} and~\eqref{eq:double}, we obtain
		\[
		\frac12
		\le N_{\mathrm{hc}}(\mathcal H_{\mathrm{A}})
		2^n\left(\frac Ln\right)^s.
		\]
		It follows that,
		\begin{align*}
			\log N_{\mathrm{hc}}(\mathcal H_{\mathrm{A}})
			&\ge s\log(n/L)-(n+1)\log2\\
			&\ge(2\alpha-6\delta)n\log n
			-O_{\alpha,\varepsilon}(n)\\
			&\ge(2\alpha-7\delta)n\log n\\
			&\ge(2\alpha-\varepsilon)n\log n,
		\end{align*}
		as required.
	\end{proof}
	
	\subsection{Counting transversal perfect matchings}
	\label{subsec:counting-PM}
	
	The proof of Theorem~\ref{thm:counting-rainbow-perfect-matching}
	uses the same sampling argument. We first find a large rainbow
	matching in the sampled graph system and then extend it to a
	transversal perfect matching.
	
	\begin{proof}[Proof of Theorem~\ref{thm:counting-rainbow-perfect-matching}]
		Fix $0<\alpha<1/2$ and $\varepsilon>0$, and let $n$ be even. Let $\mathcal C=[n/2]$.
		Put $\delta=\min\{\alpha,\varepsilon\}/32$,
		$\gamma=\tau=\delta$,
		$\lambda=(1-2\alpha)/2$, and
		$t=\lfloor(\alpha-2\delta)n\rfloor$.
		Let $\theta>0$ be a sufficiently small constant in the absorption
		range of Lemma~\ref{lem:matching-absorbing}, and set
		$k=\lceil\theta n\rceil$.
		Let $K_{\abs}^{\mathrm{pm}}=K_{\abs}^{\mathrm{pm}}(\alpha,\gamma)>0$
		and $K_1=K_1(\theta)$ denote, respectively, the perturbation
		constant from Lemma~\ref{lem:matching-absorbing}, and the constant in
		Lemma~\ref{lem:uniform-connection}.
		Choose $L>0$ sufficiently large so that
		$L\lambda\delta/16>\log4+2$, and choose
		$C=C(\alpha,\varepsilon)$ sufficiently large so that
		$C\ge\max\{K_{\abs}^{\mathrm{pm}},K_1\}$. Let $\{G_i:i\in\mathcal C\}$ be a graph system on the same vertex set $V=[n]$ satisfying $\delta(G_i)\ge\alpha n$ for every $i\in\mathcal C$, and let $R_1,\ldots,R_{n/2}$ be independent samples of $G(n,C/n^2)$. Let $\mathcal H_{\mathrm{A}}=\{G_i\cup R_i:i\in\mathcal C\}$.
		
		By monotonicity and a union bound, the absorption conclusion of
		Lemma~\ref{lem:matching-absorbing} and property~\ref{prop:uniform-E}
		hold simultaneously with probability $1-o(1)$. Let $F\sim G(n,L/n)$ be independent of the random graphs
		$R_i$ for every $i\in\mathcal C$.
		By Lemma~\ref{lem:counting-sampling}, w.h.p., the following holds:
		\begin{equation}\label{eq:neighborhood-condition}
			|\Gamma_i(U)|\ge(\alpha-\delta)n
			\quad\text{for every } i\in\mathcal C
			\text{ and every } U\subseteq V \text{ with } |U|\ge\lambda n.
		\end{equation}
		Consequently, it suffices to show that, whenever both perturbation
		properties hold and $F$ satisfies
		\eqref{eq:neighborhood-condition}, there
		exists a transversal perfect matching containing at least $t$ edges of $F$.
		We now fix such a realization and choose $A$ and $C_A$
		as in Lemma~\ref{lem:matching-absorbing}.
		
		Put
		$V'=V\setminus A$ and $J=\mathcal C\setminus C_A$.
		Since $|C_A|=|A|/2$, we have $|V'|=2|J|$.
		Moreover, $|A|\le\gamma n=\delta n$, and hence
		$|J|\ge(1-\delta)n/2\ge t+1$ and
		$|V'|-2(t-1)\ge(1-2\alpha+3\delta)n
		\ge\lambda n$.
		Lemma~\ref{lem:counting-large-matching}, applied with
		$M_0=\varnothing$, yields a rainbow matching $M_1$
		of size $t$ in $\{(G_i\cap F)[V']:i\in J\}$.
		In particular, all edges of $M_1$ belong to $F$,
		and its vertex and color sets are contained in
		$V'$ and $J$, respectively.
		Set $W=V'\setminus V(M_1)$ and
		$J'=J\setminus\col(M_1)$.
		Since $|W|=2|J'|$, Lemma~\ref{lem:matching-almost-covering}
		yields a rainbow matching $M_2$ in
		$\{R_i[W]:i\in J'\}$.
		Let $U=W\setminus V(M_2)$ and
		$D=J'\setminus\col(M_2)$, we have
		$|U|=2|D|$ and $|D|\le k-1<\theta n$.
		By the choice of $\theta$, the set $D$ satisfies
		the size condition required in Lemma~\ref{lem:matching-absorbing}.
		Consequently, that lemma gives a rainbow perfect matching
		$M_3$ on $A\cup U$ with color set $C_A\cup D$.
		The matchings $M_1,M_2,M_3$ are pairwise vertex-disjoint
		and color-disjoint. Their union is therefore a transversal
		perfect matching of $\mathcal H_{\mathrm{A}}$ containing all $t$
		edges of $M_1$, and hence at least $t$ edges of $F$.
		
		For each fixed perfect matching $M$, the random variable
		$|E(M)\cap E(F)|$ has distribution
		$\operatorname{Bin}(n/2,L/n)$. Thus
		\begin{equation}\label{eq:E_M}
			\mathbb P\bigl(|E(M)\cap E(F)|\ge t\bigr)
			\le\binom{n/2}{t}\left(\frac Ln\right)^t
			\le2^{n/2}\left(\frac Ln\right)^t.
		\end{equation}
		By Lemma~\ref{lem:counting-sampling}, the condition
		\eqref{eq:neighborhood-condition} holds w.h.p., and hence with
		probability at least $1/2$. For every realization of $F$ satisfying
		\eqref{eq:neighborhood-condition}, the preceding construction produces
		a transversal perfect matching containing at least $t$ edges of $F$.
		Let $\mathcal E_{\mathrm{pm}}$ denote the event that \eqref{eq:neighborhood-condition}
		holds. Then $\mathbb P(\mathcal E_{\mathrm{pm}})\ge1/2$, and every $F\in\mathcal E_{\mathrm{pm}}$
		satisfies $|E(M)\cap E(F)|\ge t$ for some perfect matching edge set
		$M$ admitting a compatible color assignment in $\mathcal H_{\mathrm{A}}$. Hence
		$\mathcal E_{\mathrm{pm}}\subseteq\bigcup_{M}\{|E(M)\cap E(F)|\ge t\}$,
		where the union is over all such perfect matching edge sets. Therefore
		\begin{equation}\label{eq:double_pm}
			\frac12
			\le \mathbb P(\mathcal E_{\mathrm{pm}})
			\le \mathbb P\Bigl(\bigcup_{M}
			\{|E(M)\cap E(F)|\ge t\}\Bigr)
			\le \sum_{M}
			\mathbb P\bigl(|E(M)\cap E(F)|\ge t\bigr).
		\end{equation}
		Combining~\eqref{eq:E_M} and~\eqref{eq:double_pm}, we obtain
		\[
		\frac12
		\le N_{\mathrm{pm}}(\mathcal H_{\mathrm{A}})
		2^{n/2}\left(\frac Ln\right)^t,
		\]
		and hence
		\begin{align*}
			\log N_{\mathrm{pm}}(\mathcal H_{\mathrm{A}})
			&\ge t\log(n/L)-(n/2+1)\log2\\
			&\ge(\alpha-2\delta)n\log n
			-O_{\alpha,\varepsilon}(n)\\
			&\ge(\alpha-3\delta)n\log n\\
			&\ge(\alpha-\varepsilon)n\log n,
		\end{align*}
		as required.
	\end{proof}
	\section{Transversal vertex-pancyclicity}\label{sec:rainbow-pancyclicity}
	This section is devoted to the proof of
	Theorem~\ref{thm:vertex-pancyclic}.
	We divide the proof into two cases according to
	the cycle length. For short cycles, we directly
	construct rainbow cycles through a prescribed vertex
	using deterministic rainbow paths and random edges.
	For long cycles, we restrict the graph system to
	suitable vertex subsets containing the prescribed
	vertex and apply the quantitative Hamiltonicity
	result in Lemma~\ref{lem:quant-HC}.
	The exponential failure bound in this lemma
	allows us to obtain the desired conclusion
	simultaneously for all vertices and cycle lengths.
	
	\begin{proof}[Proof of Theorem~\ref{thm:vertex-pancyclic}]
		Fix $0<\alpha<1/2$ and put $\beta=\alpha/8$. Let $K=K(\alpha/2)$ and $m_0=m_0(\alpha/2)$ be the constants supplied by Lemma~\ref{lem:quant-HC} with minimum degree parameter $\alpha/2$. Choose $C\ge\max\{1,K/\beta^2\}$ and assume $\beta n\ge m_0$. We divide the possible cycle lengths into the ranges $3\le\ell\le\beta n$ and $\beta n<\ell\le n$. 
		
		\medskip
		{\noindent \bf Case 1: Short cycles ($3\le \ell\le \beta n$).}
		\medskip
		
		Fix $v\in V$ and an integer $3\le\ell\le\beta n$.
		Using only the deterministic graph system
		$\{G_i:i\in[n]\}$, we first construct a rainbow path
		$P$ of length $\ell-3$ starting at $v$, and let $u$
		denote its last vertex. When $\ell=3$, we take $P$
		to consist of the single vertex $v$, so that $u=v$.
		At each step of the greedy construction, the path contains
		at most $\ell-2\le\beta n$ vertices and uses fewer than
		$\ell-2$ colors.
		Thus an unused color $i\in[n]$ is available, and the
		last vertex $u$ of the path has at least
		\[
		\begin{aligned}
			|N_{G_i}(u)\setminus V(P)|
			\ge\alpha n-|V(P)|
			\ge\alpha n-\beta n
			=\frac{7\alpha n}{8}
		\end{aligned}
		\]
		neighbors outside $V(P)$. Upon completing $P$, choose distinct colors
		$c_1,c_2\in[n]\setminus\col(P)$ and let
		$s=\lfloor\alpha n/8\rfloor$.
		Since
		$|N_{G_{c_1}}(v)\setminus V(P)|,
		|N_{G_{c_2}}(u)\setminus V(P)|\ge7\alpha n/8$
		and $7\alpha n/8-s\ge s$, there exist disjoint sets
		$X\subseteq N_{G_{c_1}}(v)\setminus V(P)$ and
		$Y\subseteq N_{G_{c_2}}(u)\setminus V(P)$
		with $|X|=|Y|=s$; fix such sets $X$ and $Y$.
		Let $J=[n]\setminus(\col(P)\cup\{c_1,c_2\})$.
		Since $P$ uses $\ell-3$ colors, we have
		$|J|=n-\ell+1\ge n/2$.
		
		If $xy\in E(R_j)$ for some $(x,y,j)\in X\times Y\times J$,
		then $P$ together with the edges $uy$, $xy$, and $xv$
		forms a cycle $Q$ of length $\ell$ containing $v$.
		Assigning colors $c_2$, $j$, and $c_1$ to these three edges,
		respectively, extends the coloring of $P$ to a rainbow
		coloring of $Q$.
		
		For each fixed pair $(v,\ell)$, the choices of
		$P,c_1,c_2,X,Y$ and $J$ depend only on the deterministic
		graph system and are therefore independent of the
		random perturbations. Moreover, since $X\cap Y=\varnothing$,
		the events $\{xy\in R_j\}$ for
		$(x,y,j)\in X\times Y\times J$ are mutually independent.
		Each such event occurs with probability $C/n^2$.
		Since $s\ge\alpha n/10$, we have
		\[
		\begin{aligned}
			\mathbb P\bigl(
			R_j\cap\{xy:x\in X,\ y\in Y\}=\varnothing
			\text{ for every }j\in J
			\bigr)
			&=\left(1-\frac{C}{n^2}\right)^{s^2|J|}\\
			&\le\exp\left(-\frac{Cs^2|J|}{n^2}\right)\\
			&\le\exp\left(-\frac{C\alpha^2n}{200}\right).
		\end{aligned}
		\]
		A union bound over all choices of $v\in V$ and
		$3\le\ell\le\beta n$ shows that the probability that
		the required rainbow cycle fails to exist for some
		choice of $v$ and $\ell$ is at most
		\[
		n^2\exp\left(-\frac{C\alpha^2n}{200}\right)
		=o(1).
		\]
		
		\medskip
		{\noindent \bf Case 2: Long cycles ($\beta n<\ell\le n$).}
		\medskip
		
		Fix $v\in V$ and an integer $\beta n<\ell\le n$. We first show that there exists a set $W\subseteq V$ with $v\in W$, $|W|=\ell$, and
		\begin{equation}\label{eq:pancyclic-induced-degree}
			\delta(G_i[W])\ge\frac{\alpha\ell}{2}
			\qquad\text{for every }i\in[n].
		\end{equation}
		Choose an $\ell$-element subset $\widetilde W$ of $V$ uniformly at random, subject to $v\in\widetilde W$.
		
		Fix $i\in[n]$ and $u\in V$, and consider the conditional distribution given $u\in\widetilde W$. If $u=v$, then
		\[
		\deg_{G_i[\widetilde W]}(v)
		\sim \operatorname{Hypergeometric}
		\bigl(n-1,\deg_{G_i}(v),\ell-1\bigr).
		\]
		If $u\ne v$, let $a_{i,u}=\mathbf 1_{\{uv\in E(G_i)\}}$. Conditional on $u\in\widetilde W$, we have
		\[
		\deg_{G_i[\widetilde W]}(u)-a_{i,u}
		\sim \operatorname{Hypergeometric}
		\bigl(n-2,\deg_{G_i}(u)-a_{i,u},\ell-2\bigr).
		\]
		In either case, let $Y_{i,u}$ denote the displayed hypergeometric random variable, and write
		$\mu_{i,u}\coloneqq\mathbb E[Y_{i,u}\mid u\in\widetilde W]$.
		Since $\delta(G_i)\ge\alpha n$, we have
		\[
		\mu_{i,u}\ge
		\begin{cases}
			\dfrac{(\ell-1)\alpha n}{n-1},&u=v,\\[6pt]
			\dfrac{(\ell-2)(\alpha n-1)}{n-2},&u\ne v.
		\end{cases}
		\]

		Since $\ell>\beta n$ and $\alpha,\beta$ are fixed positive constants, the preceding bounds imply that $\mu_{i,u}\ge 3\alpha\ell/4$ uniformly over all $i,u$, and $\ell$. Together with $\deg_{G_i[\widetilde W]}(u)\ge Y_{i,u}$, Lemma~\ref{lem:chernoff_hyper} with $\lambda=1/3$ yields
		\begin{align*}
			\mathbb P\left(\deg_{G_i[\widetilde W]}(u)<\frac{\alpha\ell}{2}
			\,\middle|\,u\in\widetilde W\right)
			\le
			\mathbb P\left(Y_{i,u}\le\frac{2\mu_{i,u}}{3}
			\,\middle|\,u\in\widetilde W\right)
			\le \exp\left(-\frac{\mu_{i,u}}{18}\right)
			\le \exp\left(-\frac{\alpha\ell}{24}\right).
		\end{align*}
		Since $\mathbb P(u\in\widetilde W)\le 1$ for every $u\in V$, a union bound over all $i\in[n]$ and $u\in V$ gives
		\begin{align*}
			\mathbb P\left(\exists\,i\in[n],\ u\in\widetilde W:
			\deg_{G_i[\widetilde W]}(u)<\frac{\alpha\ell}{2}\right)
			\le n^2\exp\left(-\frac{\alpha\ell}{24}\right)
			\le n^2\exp\left(-\frac{\alpha\beta n}{24}\right)
			=o(1).
		\end{align*}
		Consequently, for every fixed pair $(v,\ell)$, there exists a set
		$W=W(v,\ell)$ satisfying~\eqref{eq:pancyclic-induced-degree}. 
		
		For each $i\in[\ell]$, set $H_i=G_i[W]$ and $S_i=R_i[W]$.
		Then $\{H_i:i\in[\ell]\}$ is a graph system on $W$
		satisfying $\delta(H_i)\ge\alpha\ell/2$ for every $i\in[\ell]$.
		Since $W$ is chosen independently of the random perturbations,
		$S_1,\ldots,S_\ell$ are independent samples of
		$G(\ell,C/n^2)$ on $W$. By the choice of $C$ and
		the inequality $\ell>\beta n$, we have
		\[
		\frac{C}{n^2}
		\ge\frac{C\beta^2}{\ell^2}
		\ge\frac{K}{\ell^2}.
		\]
		Hence, by monotone coupling, there exist independent random
		graphs $\widehat S_i\sim G(\ell,K/\ell^2)$, $i\in[\ell]$,
		such that $\widehat S_i\subseteq S_i$ for every $i\in[\ell]$.
		Since $\ell>\beta n\ge m_0$, Lemma~\ref{lem:quant-HC},
		applied after relabeling the vertices of $W$, implies that the
		probability that the graph system $\{H_i\cup S_i:i\in[\ell]\}$
		contains no transversal Hamilton cycle is at most $\exp(-\ell/2)\le\exp(-\beta n/4)$.
		Since $v\in W$, every transversal Hamilton cycle in
		$\{H_i\cup S_i:i\in[\ell]\}$ is a rainbow cycle of length $\ell$
		containing $v$ in the original perturbed graph system $\{G_i\cup R_i:i\in[n]\}$.
		A union bound over all pairs $(v,\ell)$ with $v\in V$
		and $\beta n<\ell\le n$ therefore gives
		\[
		\mathbb P\bigl(\text{some required long rainbow cycle is absent}\bigr)
		\le n^2\exp(-\beta n/4)
		=o(1).
		\]
		
		Combining the two cases, the probability that the randomly
		perturbed graph system $\{G_i\cup R_i:i\in[n]\}$ fails to be transversal
		vertex-pancyclic is at most
		\[
		n^2\exp\left(-\frac{C\alpha^2n}{200}\right)
		+n^2\exp(-\beta n/4)
		=o(1).
		\]
		This completes the proof.
	\end{proof}
	\section{Transversal $(\boldsymbol{\ell},\boldsymbol{I})$-factors with long cycles}
	\label{sec:long-cycle-factors}
	In this section, we prove Theorem~\ref{thm:long-cycle-factors}.
	The proof is based on a uniform extension of
	Lemma~\ref{lem:quant-HC}, which guarantees the existence
	of transversal Hamilton cycles simultaneously in all
	sufficiently large induced subsystems satisfying the
	prescribed minimum degree condition. We first establish
	this uniform Hamiltonicity lemma and then use a suitable
	partition of the vertex set to obtain the required
	transversal $(\boldsymbol{\ell},\boldsymbol{I})$-factors.
	\begin{lemma}
		\label{lem:uniform-induced-HC}
		For every $\alpha\in(0,1/2)$ and $\beta\in(0,1)$, there exists a constant $C=C(\alpha,\beta)>0$ such that the following holds. Let $\{G_i:i\in[n]\}$ be a graph system on the same vertex set $V=[n]$, and let $R_1,\dots,R_n$ be independent samples of $G(n,C/n^2)$ on $V$. Then, with probability at least $1-\exp(-n)$, the following property holds simultaneously for every pair of sets $W\subseteq V$ and $I\subseteq[n]$: if $|W|=|I|\ge\beta n$ and $\delta(G_i[W])\ge \alpha|W|$ for every $i\in I$, then the graph system $\{(G_i\cup R_i)[W]:i\in I\}$ contains a transversal Hamilton cycle with color set exactly $I$.
	\end{lemma}
	
	\begin{proof}
		
		Let $K=K(\alpha)>0$ and $m_0=m_0(\alpha)$ be the constants
		supplied by Lemma~\ref{lem:quant-HC}.
		Choose an integer $t$ such that
		$t\beta/4>\log 4+1$, and put $C=tK/\beta^2$.
		
		We expose the perturbation in $t$ independent rounds. For every $i\in[n]$ and $s\in[t]$, independently generate a graph $R_i^{(s)}\sim G(n,K/(\beta^2 n^2))$. Since $1-(1-K/(\beta^2 n^2))^t\le tK/(\beta^2 n^2)=C/n^2$, these graphs can be coupled with independent samples $R_i\sim G(n,C/n^2)$ so that $\bigcup_{s\in[t]}R_i^{(s)}\subseteq R_i$ for every $i\in[n]$. Thus, it suffices to show that for every pair $(W, I)$ with $W\subseteq V$ and $I\subseteq[n]$, the graph system $\bigl\{ \bigl( G_i \cup \bigcup_{s\in[t]} R_i^{(s)} \bigr)[W] : i \in I \bigr\}$ contains a transversal Hamilton cycle with color set exactly $I$.
		
		Fix sets $W\subseteq V$ and $I\subseteq[n]$ satisfying the hypotheses, and write $m=|W|=|I|$. Consequently, we have $m\ge\beta n\ge m_0$. Moreover, $K/(\beta^2 n^2)\ge K/m^2$. By Lemma~\ref{lem:quant-HC} and monotone coupling, for each $s\in[t]$ the probability that the graph system $\bigl\{(G_i\cup R_i^{(s)})[W]:i\in I\bigr\}$ contains no transversal Hamilton cycle is at most $\exp(-m/2)$.
		For each $s\in[t]$, let $\mathcal F_s(W,I)$ be the event that the graph system $\bigl\{(G_i\cup R_i^{(s)})[W]:i\in I\bigr\}$ contains no rainbow Hamilton cycle. For fixed $W$ and $I$, these events are independent because they depend on mutually independent collections of random graphs. If the final system $\{(G_i\cup R_i)[W]:i\in I\}$ contains no transversal Hamilton cycle, then every event $\mathcal F_s(W,I)$ must occur, since $R_i^{(s)}\subseteq R_i$ for every $i$ and $s$. Thus, the probability that the final graph system $\{(G_i\cup R_i)[W]:i\in I\}$ contains no transversal Hamilton cycle is at most $$\prod_{s=1}^t\mathbb P(\mathcal F_s(W,I))\le\exp\left( -\frac{tm}{4}\right) \le\exp\left(-\frac{t\beta n}{4}\right) ,$$ where the first inequality follows from the independence of the $t$ rounds. By a union bound over all at most $4^n$ pairs $(W,I)$, the probability that there exists an eligible pair for which the property fails is at most $4^n\exp(-t\beta n/4) \le \exp(-n)$, where the last inequality holds since $t$ satisfies $t\beta/4 > \log 4 + 1$. This proves the lemma.
	\end{proof}
	
	\begin{proof}[Proof of Theorem~\ref{thm:long-cycle-factors}]
		Let $C=C(\alpha/2,\beta)$ be the constant
		given by Lemma~\ref{lem:uniform-induced-HC}. Let $\mathcal E$ denote the event that
		Lemma~\ref{lem:uniform-induced-HC} holds for all
		admissible choices of vertex and color sets. Since $\mathbb P(\mathcal E)\ge 1-\exp(-n)$, it suffices to establish the existence of the required transversal $(\boldsymbol{\ell},\boldsymbol{I})$-factors on $\mathcal E$.
		
		We first establish the following deterministic partition property. We call a sequence $\boldsymbol{\ell}=(\ell_1,\ldots,\ell_r)$
		\textit{admissible} if $\ell_j\ge\beta n$ for every $j\in[r]$ and
		$\sum_{j=1}^r\ell_j=n$.
		For every integer $r$ with $1\le r\le\lfloor1/\beta\rfloor$ and every
		admissible sequence $\boldsymbol{\ell}=(\ell_1,\ldots,\ell_r)$, there exists a partition
		$V=W_1\cup\cdots\cup W_r$ with $|W_j|=\ell_j$ for every $j\in[r]$
		such that
		\begin{equation}\label{eq:partition-degree-condition}
			\delta(G_i[W_j])\ge\frac{\alpha\ell_j}{2}
			\quad\text{for all } i\in[n] \text{ and } j\in[r].
		\end{equation}
		Fix an integer $r$ with $1\le r\le\lfloor1/\beta\rfloor$
		and an admissible sequence
		$\boldsymbol{\ell}=(\ell_1,\ldots,\ell_r)$.
		Consider a uniformly random ordered partition
		$V=W_1\cup\cdots\cup W_r$ with $|W_j|=\ell_j$
		for every $j\in[r]$.
		Fix $i\in[n]$, $j\in[r]$, and $u\in V$, and put
		$X_{i,j,u}=|N_{G_i}(u)\cap W_j|$.
		Conditional on $u\in W_j$, the random variable
		$X_{i,j,u}$ has distribution
		$\operatorname{Hypergeometric}(n-1,\deg_{G_i}(u),\ell_j-1)$.
		Writing $\mu_{i,j,u}=\mathbb E[X_{i,j,u}\mid u\in W_j]$,
		we have
		\[
		\mu_{i,j,u}
		\ge\frac{(\ell_j-1)\alpha n}{n-1}
		\ge\frac{3\alpha\ell_j}{4},
		\]
		where the final inequality follows for all sufficiently large $n$
		from $\ell_j\ge\beta n$.
		Since $\alpha\ell_j/2\le2\mu_{i,j,u}/3$,
		Lemma~\ref{lem:chernoff_hyper}, applied with
		$\lambda=1/3$, gives
		\[
		\mathbb P\left(
		X_{i,j,u}<\frac{\alpha\ell_j}{2}
		\,\middle|\,u\in W_j
		\right)
		\le\exp\left(-\frac{\mu_{i,j,u}}{18}\right)
		\le\exp\left(-\frac{\alpha\ell_j}{24}\right)
		\le\exp\left(-\frac{\alpha\beta n}{24}\right).
		\]
		Consequently, we have
		\[
		\mathbb P\left(
		u\in W_j,\ 
		X_{i,j,u}<\frac{\alpha\ell_j}{2}
		\right)
		\le\exp\left(-\frac{\alpha\beta n}{24}\right).
		\]
		A union bound over all $i\in[n]$, $j\in[r]$, and $u\in V$
		shows that the probability that
		\eqref{eq:partition-degree-condition} fails is at most
		\[
		n^2r\exp\left(-\frac{\alpha\beta n}{24}\right)
		\le
		\frac{n^2}{\beta}
		\exp\left(-\frac{\alpha\beta n}{24}\right)
		=o(1).
		\]
		Thus, for every admissible sequence $\boldsymbol{\ell}$, there exists
		a partition $V=W_1\cup\cdots\cup W_r$ satisfying
		\eqref{eq:partition-degree-condition}.
		
		Fix an admissible sequence
		$\boldsymbol{\ell}=(\ell_1,\ldots,\ell_r)$ and a partition
		$[n]=I_1\cup\cdots\cup I_r$ with $|I_j|=\ell_j$
		for every $j\in[r]$. Let $W_1,\ldots,W_r$ be the
		corresponding vertex partition. For each $j\in[r]$,
		we have $|W_j|=|I_j|=\ell_j\ge\beta n$ and
		$\delta(G_i[W_j])\ge\alpha|W_j|/2$ for every $i\in I_j$.
		Thus, on the event $\mathcal E$,
		Lemma~\ref{lem:uniform-induced-HC} yields a transversal
		Hamilton cycle $Q_j$ in
		$\{(G_i\cup R_i)[W_j]:i\in I_j\}$ with color set $I_j$.
		Since the vertex sets $W_1,\ldots,W_r$ are pairwise disjoint
		and partition $V$, and the color sets $I_1,\ldots,I_r$
		partition $[n]$, the cycles $Q_1,\ldots,Q_r$ are
		pairwise vertex-disjoint, cover $V$, and together use every color exactly once. Hence they form the required transversal $(\boldsymbol{\ell},\boldsymbol I)$-factor.
	\end{proof}
    \section{Proof of Hamilton-universality}
    \label{sec:proof-universal}
    In this section, we prove Theorems~\ref{thm:universal} and~\ref{cor:shared-universal}. The main challenge is to realize every prescribed Hamilton cycle pattern in the same perturbed graph system, allowing colors to repeat. To this end, we first establish a uniform connection property for each color. We then develop an absorbing structure and construct an almost spanning path, both respecting the prescribed order of colors.
    \subsection{A uniform connection property}
    Fix $0<\theta<1/2$ and let $k=\lceil\theta n\rceil$. We say that a graph system $\mathcal R=\{R_i:i\in[n]\}$ on $V=[n]$ satisfies the \emph{uniform connection property} if the following holds:
\begin{enumerate}[
	label=\textnormal{($\mathsf E_k$)},
	ref=\textnormal{($\mathsf E_k$)},
	leftmargin=2.5em
	]
	\item\label{prop:universal-E}
	For every $c\in[n]$ and every pair of disjoint $k$-element sets $X,Y\subseteq V$, $e_{R_c}(X,Y)>0$.
\end{enumerate}
\begin{lemma}
\label{lem:universal-E}
For every fixed $\theta\in(0,1/2)$, there exists a constant $C_0=C_0(\theta)>0$ such that, if $R_1,\ldots,R_n$ are independent samples of $G(n,C_0/n)$, then the graph system $\mathcal R=\{R_i:i\in[n]\}$ satisfies property~\ref{prop:universal-E} w.h.p., where $k=\lceil\theta n\rceil$.
\end{lemma}

\begin{proof}
	Choose $C_0=C_0(\theta)>0$ such that
	$C_0\theta^2>\log 4+2$.
	Fix a color $c\in[n]$ and two disjoint
	$k$-element subsets $X,Y\subseteq V$.
	Since $R_c\sim G(n,C_0/n)$, we have
	\[
	\begin{aligned}
		\mathbb P\bigl(e_{R_c}(X,Y)=0\bigr)=
		\left(1-\frac{C_0}{n}\right)^{k^2}
		\le\exp\left(-\frac{C_0k^2}{n}\right)
		\le\exp(-C_0\theta^2n).
	\end{aligned}
	\]
	Since there are at most $n4^n$ choices of $(c,X,Y)$, the union bound yields
	\[
	\begin{aligned}
		\mathbb P\bigl(\mathcal R\text{ fails }
		\ref{prop:universal-E}\bigr)
		\le n4^n\exp(-C_0\theta^2n)
		\le n\exp(-2n)=o(1).
	\end{aligned}
	\]
	Thus, $\mathcal R$ satisfies property~\ref{prop:universal-E} w.h.p.
\end{proof}

The uniform connection property yields the following two useful consequences.

\begin{lemma}
\label{lem:universal-connect}
Let $\mathcal G=\{G_i:i\in[n]\}$ and $\mathcal R=\{R_i:i\in[n]\}$ be two graph systems on the same vertex set $V=[n]$. Suppose that $\mathcal R$ satisfies property~\ref{prop:universal-E}, where $k=\lceil\theta n\rceil$. Then the following statements hold.
\begin{enumerate}[
	label=\textnormal{(\roman*)},
	leftmargin=2.5em
	]
	\item For every $c\in[n]$ and every $k$-element subset $X\subseteq V$, at most $k-1$ vertices in $V\setminus X$ have no neighbor in $X$ in $R_c$.
	
	\item Let $u,v\in V$ be distinct vertices, let $Z\subseteq V\setminus\{u,v\}$, and let $a,b,c\in[n]$. If
	\[
	\deg_{G_a}(u,Z)\ge 2k
	\qquad\text{and}\qquad
	\deg_{G_c}(v,Z)\ge 2k,
	\]
	then there exist distinct vertices $x,y\in Z$ such that
	\[
	ux\in E(G_a),\qquad
	xy\in E(R_b),\qquad
	yv\in E(G_c).
	\]
	In particular, the path $uxyv$ realizes the prescribed color word $(a,b,c)$ in $\mathcal H=\{G_i\cup R_i:i\in[n]\}$.
\end{enumerate}
\end{lemma}

\begin{proof}
	For (i), suppose that at least $k$ vertices of $V\setminus X$ have no neighbor in $X$ under $R_c$. Choosing any $k$ of these vertices as a set $Y$, we obtain $e_{R_c}(X,Y)=0$, contradicting property~\ref{prop:universal-E}.
	
	For (ii), choose a $k$-element subset $X\subseteq N_{G_a}(u,Z)$. Since $\deg_{G_c}(v,Z)\ge 2k$ and $|X|=k$, there exists a $k$-element subset $Y\subseteq N_{G_c}(v,Z)\setminus X$. By property~\ref{prop:universal-E}, there exist $x\in X$ and $y\in Y$ such that $xy\in E(R_b)$. Together with $ux\in E(G_a)$ and $yv\in E(G_c)$, this yields the required path $uxyv$.
\end{proof}
\subsection{Matching tools}
Combining Hall's theorem~\cite{Hall_1935} with property~\ref{prop:universal-E}, we obtain
the following robust matching criterion.
\begin{lemma}
	\label{lem:universal-Hall}
	Let $\mathcal G=\{G_i:i\in[n]\}$ and $\mathcal R=\{R_i:i\in[n]\}$ be two graph systems on the same vertex set $V=[n]$. Put $H_i=G_i\cup R_i$ for each $i\in[n]$, and let $\mathcal H=\{H_i:i\in[n]\}$. Suppose that $\mathcal R$ satisfies property~\ref{prop:universal-E} with $k=\lceil\theta n\rceil$ for some $0<\theta<1/2$. Let $A,B\subseteq V$ be disjoint sets with $|A|=|B|=r$, and let $c\in[n]$. If there exists an integer $d\ge k$ such that $\deg_{G_c}(x,B)\ge d$ for every $x\in A$ and $\deg_{G_c}(y,A)\ge d$ for every $y\in B$, then the bipartite graph $H_c[A,B]$ contains a perfect matching.
\end{lemma}

\begin{proof}
	We verify Hall's condition for the bipartite graph $H_c[A,B]$. Let $X\subseteq A$ and put $s=|X|$. The case $s=0$ is trivial. If $1\le s\le d$, then $|N_{H_c}(X)\cap B|\ge d\ge s$. If $s>r-d$, then $|A\setminus X|<d$, so every vertex of $B$ has a neighbor in $X$ in $G_c$, yielding $N_{H_c}(X)\cap B=B$.
	
	It remains to consider $d<s\le r-d$. Suppose that Hall's condition fails, and let $Y=B\setminus N_{H_c}(X)$. Then $|X|=s>d\ge k$ and $|Y|\ge r-s+1\ge d+1\ge k$. Since there is no edge of $R_c$ between $X$ and $Y$, this contradicts property~\ref{prop:universal-E}. Thus Hall's condition holds, and Hall's theorem guarantees a perfect matching in $H_c[A,B]$.
\end{proof}

\subsection{A fixed-capacity ordered absorber}
\label{subsec:universal-absorber}

We first construct a local replacement gadget. Its role is to allow one of a fixed number of candidate vertices to be inserted into a path without changing the length or the prescribed color word.
\begin{definition}
	\label{def:universal-local-core}
	Let $\mathcal H=\{H_i:i\in[n]\}$ be a graph system on the vertex set $V=[n]$, let $L\subseteq V$ with $|L|=D$, and let $\omega:[h]\to[n]$ be a color word. A triple $(B,p,q)$ with $B\subseteq V\setminus L$, $|B|=h$, and distinct $p,q\in B$ is called a \emph{local core for $(\mathcal H,L,\omega)$} if, for every $w\in L$, there exists a $p$-$q$ path $P_w$ in $\mathcal H$ of length $h$ realizing $\omega$ such that $V(P_w)=B\cup\{w\}$.
\end{definition}
\begin{figure}[tbp]
	\centering
	\begingroup
	
	\definecolor{abs1}{HTML}{2864B0}
	\definecolor{abs2}{HTML}{CB681C}
	\definecolor{abs3}{HTML}{78529A}
	\definecolor{abs4}{HTML}{94613D}
	\definecolor{abs5}{HTML}{5D843F}
	\definecolor{abs6}{HTML}{00867A}
	\definecolor{abs7}{HTML}{BE3D52}
	\definecolor{abs8}{HTML}{486D99}
	\definecolor{abs9}{HTML}{AB7114}
	\definecolor{abs10}{HTML}{52865C}
	\definecolor{abs11}{HTML}{8346AC}
	\definecolor{abs12}{HTML}{7B7C2B}
	\definecolor{abs13}{HTML}{9D6D40}
	\definecolor{abs14}{HTML}{B74F85}
	\definecolor{abs15}{HTML}{3F679A}
	\definecolor{abs16}{HTML}{D34A2F}
	\definecolor{abs17}{HTML}{00749F}
	
	\captionsetup[subfigure]{position=bottom,justification=centering,
		singlelinecheck=false,font=small,labelfont=bf}
	
	\begin{subfigure}[b]{\linewidth}
		\centering
		\resizebox{\linewidth}{!}{%
			\begin{tikzpicture}[
				x=1cm,y=1cm,
				line cap=round,line join=round,
				font=\fontsize{11}{13}\selectfont,
				core/.style={circle,draw=black!70,fill=blue!7,
					line width=.75pt,minimum size=7mm,inner sep=0pt},
				place/.style={core,draw=orange!80!black,fill=orange!14},
				candidate/.style={core,draw=green!45!black,fill=green!10},
				intern/.style={circle,fill=black!58,draw=none,
					minimum size=1.65mm,inner sep=0pt},
				edge/.style={line width=1.25pt},
				Jbox/.style={draw=black!72,line width=.85pt,
					dash pattern=on 4pt off 2.6pt,rounded corners=3pt},
				Bbox/.style={draw=black,line width=1.05pt,
					dash pattern=on 6pt off 3.5pt,rounded corners=5pt},
				elab/.style={font=\scriptsize,inner sep=0pt},
				jname/.style={font=\small,text=black}
				]
				
				\draw[Bbox] (-.72,1.52) rectangle (25.92,-5.88);
				\draw[Jbox] (3.12,-.66) rectangle (8.88,.66);
				\draw[Jbox] (11.52,-.66) rectangle (17.28,.66);
				\draw[Jbox] (19.92,-.66) rectangle (25.68,.66);
				
				\node[core] (p1) at (0,0) {$p_1$};
				\node[place] (z1) at (1.8,0) {$z_1$};
				\node[core] (q1) at (3.6,0) {$q_1$};
				\node[intern] (r1) at (5.2,0) {};
				\node[intern] (s1) at (6.8,0) {};
				\node[core] (p2) at (8.4,0) {$p_2$};
				\node[place] (z2) at (10.2,0) {$z_2$};
				\node[core] (q2) at (12.0,0) {$q_2$};
				\node[intern] (r2) at (13.6,0) {};
				\node[intern] (s2) at (15.2,0) {};
				\node[core] (p3) at (16.8,0) {$p_3$};
				\node[place] (z3) at (18.6,0) {$z_3$};
				\node[core] (q3) at (20.4,0) {$q_3$};
				\node[intern] (r3) at (22.0,0) {};
				\node[intern] (s3) at (23.6,0) {};
				\node[core] (u) at (25.2,0) {$u$};
				\node[core] (v) at (12.6,-5.15) {$v$};
				
				\node[candidate] (w1) at (1.8,3.35) {$w_1$};
				\node[candidate] (w2) at (10.2,3.35) {$w_2$};
				\node[candidate] (w3) at (18.6,3.35) {$w_3$};
				
				\node[jname] at (6.0,.96) {$J_1$};
				\node[jname] at (14.4,.96) {$J_2$};
				\node[jname] at (22.8,.96) {$J_3$};
				
				\draw[edge,draw=abs1] (p1)--(z1);
				\draw[edge,draw=abs2] (z1)--(q1);
				\draw[edge,draw=abs1] (p1)--(w1);
				\draw[edge,draw=abs2] (w1)--(q1);
				\node[elab,text=abs1] at (0.90,.43) {$\omega(1)$};
				\node[elab,text=abs2] at (2.70,.43) {$\omega(2)$};
				
				\draw[edge,draw=abs6] (p2)--(z2);
				\draw[edge,draw=abs7] (z2)--(q2);
				\draw[edge,draw=abs6] (p2)--(w2);
				\draw[edge,draw=abs7] (w2)--(q2);
				\node[elab,text=abs6] at (9.30,.43) {$\omega(6)$};
				\node[elab,text=abs7] at (11.10,.43) {$\omega(7)$};
				
				\draw[edge,draw=abs11] (p3)--(z3);
				\draw[edge,draw=abs12] (z3)--(q3);
				\draw[edge,draw=abs11] (p3)--(w3);
				\draw[edge,draw=abs12] (w3)--(q3);
				\node[elab,text=abs11] at (17.70,.43) {$\omega(11)$};
				\node[elab,text=abs12] at (19.50,.43) {$\omega(12)$};
				
				\draw[edge,draw=abs3] (q1)--(r1);
				\draw[edge,draw=abs4] (r1)--(s1);
				\draw[edge,draw=abs5] (s1)--(p2);
				\node[elab,text=abs3] at (4.40,.40) {$\omega(3)$};
				\node[elab,text=abs4] at (6.00,.40) {$\omega(4)$};
				\node[elab,text=abs5] at (7.60,.40) {$\omega(5)$};
				
				\draw[edge,draw=abs8] (q2)--(r2);
				\draw[edge,draw=abs9] (r2)--(s2);
				\draw[edge,draw=abs10] (s2)--(p3);
				\node[elab,text=abs8] at (12.80,.40) {$\omega(8)$};
				\node[elab,text=abs9] at (14.40,.40) {$\omega(9)$};
				\node[elab,text=abs10] at (16.00,.40) {$\omega(10)$};
				
				\draw[edge,draw=abs13] (q3)--(r3);
				\draw[edge,draw=abs14] (r3)--(s3);
				\draw[edge,draw=abs15] (s3)--(u);
				\node[elab,text=abs13] at (21.20,.40) {$\omega(13)$};
				\node[elab,text=abs14] at (22.80,.40) {$\omega(14)$};
				\node[elab,text=abs15] at (24.40,.40) {$\omega(15)$};
				
				\draw[edge,draw=abs16]
				(u.south) .. controls (24.85,-.95) and (20.85,-1.18) .. (z3.south);
				\draw[edge,draw=abs16]
				(u.south) .. controls (24.55,-1.75) and (14.15,-2.05) ..
				node[pos=.54,sloped,above=2pt,text=abs16,font=\scriptsize] {$\omega(16)$}
				(z2.south);
				\draw[edge,draw=abs16]
				(u.south) .. controls (23.85,-2.75) and (4.25,-3.02) .. (z1.south);
				
				\draw[edge,draw=abs17] (z1.south)--(v.west);
				\draw[edge,draw=abs17]
				(z2.south)--node[pos=.58,sloped,below=2pt,text=abs17,font=\scriptsize]
				{$\omega(17)$}(v.north);
				\draw[edge,draw=abs17] (z3.south)--(v.east);
				
				\node[font=\small] at (12.6,-6.28) {$B$};
			\end{tikzpicture}%
		}
		\caption{The underlying graph of the ordered absorber. The black dashed boundary indicates the fixed vertex set $B$, while $w_1,w_2,w_3$ are candidate vertices outside $B$. Each boxed subgraph $J_i$ is a three-edge path consisting of four vertices.}
		\label{fig:ordered-absorber-a}
	\end{subfigure}
	
	\vspace{.55em}
	
	\begin{subfigure}[b]{\linewidth}
		\centering
		\resizebox{\linewidth}{!}{%
			\begin{tikzpicture}[
				x=.84cm,y=1cm,
				line cap=round,line join=round,
				font=\scriptsize,
				fixed/.style={circle,draw=black!65,fill=blue!7,thick,
					minimum size=3.8mm,inner sep=.15pt},
				holder/.style={fixed,fill=orange!14,draw=orange!80!black},
				chosen/.style={fixed,fill=green!10,draw=green!45!black},
				moved/.style={fixed,fill=yellow!40,draw=orange!80!black},
				intern/.style={circle,fill=black!58,draw=none,
					inner sep=0pt,minimum size=1.25mm},
				e/.style={line width=1.05pt},
				pathlabel/.style={font=\small,anchor=east}
				]
				
				\def\dx{.76}
				\foreach \i in {0,...,17}{
					\coordinate (a\i) at ({\i*\dx},0);
					\coordinate (b\i) at ({\i*\dx},-1.42);
					\coordinate (c\i) at ({\i*\dx},-2.84);
				}
				
				\node[pathlabel] at (-.62,0) {$P_{w_1}$};
				\node[pathlabel] at (-.62,-1.42) {$P_{w_2}$};
				\node[pathlabel] at (-.62,-2.84) {$P_{w_3}$};
				
				\foreach \i/\j/\col in {
					0/1/abs1,1/2/abs2,2/3/abs3,3/4/abs4,4/5/abs5,
					5/6/abs6,6/7/abs7,7/8/abs8,8/9/abs9,9/10/abs10,
					10/11/abs11,11/12/abs12,12/13/abs13,13/14/abs14,
					14/15/abs15,15/16/abs16,16/17/abs17}{
					\draw[e,draw=\col] (a\i)--(a\j);
					\draw[e,draw=\col] (b\i)--(b\j);
					\draw[e,draw=\col] (c\i)--(c\j);
				}
				
				\node[fixed]  at (a0)  {$p_1$};
				\node[chosen] at (a1)  {$w_1$};
				\node[fixed]  at (a2)  {$q_1$};
				\foreach \i in {3,4,8,9,13,14}{\node[intern] at (a\i) {};}
				\node[fixed]  at (a5)  {$p_2$};
				\node[holder] at (a6)  {$z_2$};
				\node[fixed]  at (a7)  {$q_2$};
				\node[fixed]  at (a10) {$p_3$};
				\node[holder] at (a11) {$z_3$};
				\node[fixed]  at (a12) {$q_3$};
				\node[fixed]  at (a15) {$u$};
				\node[moved]  at (a16) {$z_1$};
				\node[fixed]  at (a17) {$v$};
				
				\node[fixed]  at (b0)  {$p_1$};
				\node[holder] at (b1)  {$z_1$};
				\node[fixed]  at (b2)  {$q_1$};
				\foreach \i in {3,4,8,9,13,14}{\node[intern] at (b\i) {};}
				\node[fixed]  at (b5)  {$p_2$};
				\node[chosen] at (b6)  {$w_2$};
				\node[fixed]  at (b7)  {$q_2$};
				\node[fixed]  at (b10) {$p_3$};
				\node[holder] at (b11) {$z_3$};
				\node[fixed]  at (b12) {$q_3$};
				\node[fixed]  at (b15) {$u$};
				\node[moved]  at (b16) {$z_2$};
				\node[fixed]  at (b17) {$v$};
				
				\node[fixed]  at (c0)  {$p_1$};
				\node[holder] at (c1)  {$z_1$};
				\node[fixed]  at (c2)  {$q_1$};
				\foreach \i in {3,4,8,9,13,14}{\node[intern] at (c\i) {};}
				\node[fixed]  at (c5)  {$p_2$};
				\node[holder] at (c6)  {$z_2$};
				\node[fixed]  at (c7)  {$q_2$};
				\node[fixed]  at (c10) {$p_3$};
				\node[chosen] at (c11) {$w_3$};
				\node[fixed]  at (c12) {$q_3$};
				\node[fixed]  at (c15) {$u$};
				\node[moved]  at (c16) {$z_3$};
				\node[fixed]  at (c17) {$v$};
				
			\end{tikzpicture}%
		}
		\caption{The three alternative paths obtained by choosing one candidate vertex. In $P_{w_i}$, the vertex $w_i$ replaces $z_i$ in the $i$th local position, and the displaced $z_i$ is used in the final segment $u z_i v$. Edge colours are shown without repeating the color labels. The internal vertices of each $J_i$ are represented by small dots.}
		\label{fig:ordered-absorber-b}
	\end{subfigure}
	
	\caption{The ordered absorber for the candidate set
		$L=\{w_1,w_2,w_3\}$ in the illustrative case
		$D=3$ and $h=17$.
		Panel~(a) shows the underlying graph, where $B$ is the
		fixed vertex set and the green vertices
		$w_1,w_2,w_3$ form the candidate set $L$, disjoint from $B$.
		Panel~(b) shows the three possible paths
		$P_{w_1},P_{w_2},P_{w_3}$.
		For each $w_i\in L$, the corresponding path uses all
		vertices of $B$ together with exactly the candidate vertex
		$w_i$, and has the same endpoints and realizes the same
		prescribed color sequence $\omega$.
		Edge hues distinguish the positions of the prescribed
		word schematically; the actual prescribed colors may repeat.}
	\label{fig:ordered-absorber-ab}
	\endgroup
\end{figure}

\begin{lemma}
	\label{lem:universal-local}
	Fix $0<\alpha<1/2$, and let $D=256$ and $h=5D+2$. There exists a constant $\theta_{\mathrm{loc}}=\theta_{\mathrm{loc}}(\alpha)>0$ such that the following holds for every $0<\theta\le\theta_{\mathrm{loc}}$.
	Let $\mathcal G=\{G_i:i\in[n]\}$ and $\mathcal R=\{R_i:i\in[n]\}$ be two graph systems on the same vertex set $V=[n]$, with $\delta(G_i)\ge\alpha n$ for every $i\in[n]$. Put $H_i=G_i\cup R_i$ for each $i\in[n]$, and let $\mathcal H=\{H_i:i\in[n]\}$. Suppose that $\mathcal R$ satisfies property~\ref{prop:universal-E}, where $k=\lceil\theta n\rceil$.
	Then, for every set $F\subseteq V$ with $|F|\le\alpha n/20$, every set $L\subseteq F$ with $|L|=D$, and every color word $\omega:[h]\to[n]$, there exist a set $B\subseteq V\setminus F$ with $|B|=h$ and two distinct vertices $p,q\in B$ such that $(B,p,q)$ is a local core for $(\mathcal H,L,\omega)$.
\end{lemma}

\begin{proof}
Set $\theta_{\mathrm{loc}}=\alpha^2/2000$.
Write $a=\omega(h-1)$ and $b=\omega(h)$. Choose $u\in V\setminus F$, and put $A_0=N_{G_a}(u)\setminus F$. Then $|A_0|\ge\alpha n-|F|\ge19\alpha n/20$.

For every $z\in A_0$, at least $\alpha n-|F|-1\ge19\alpha n/20-1$ neighbors of $z$ in $G_b$ lie outside $F\cup\{u\}$. Thus
\[
\sum_{v\in V\setminus(F\cup\{u\})}|N_{G_b}(v)\cap A_0|
=\sum_{z\in A_0}|N_{G_b}(z)\cap (V\setminus(F\cup\{u\}))|\ge |A_0|(\alpha n-|F|-1)\ge\frac{\alpha^2n^2}{2}.
\]
Therefore, there exists $v\in V\setminus(F\cup\{u\})$ such that $|N_{G_b}(v)\cap A_0|\ge \alpha^2n/2$. Fix
$ T\subseteq A_0\cap N_{G_b}(v) $ with  $|T|=\left\lfloor\frac{\alpha^2n}{8}\right\rfloor$.
In particular, we have $T\cap (F\cup\{u,v\})=\emptyset$.

Write $L=\{w_1,\ldots,w_D\}$. For $i\in[D]$, write $c_i=\omega(5i-4)$ and $d_i=\omega(5i-3)$. We choose $p_i,q_i,z_i$ successively. Suppose that $p_j,q_j,z_j$ have been chosen for $j<i$. Exclude
\[
F\cup T\cup\{u,v,p_1,q_1,\ldots,p_{i-1},q_{i-1}\}.
\]
Since $|F|\le\alpha n/20$ and $|T|\le\alpha^2n/8\le\alpha n/16$, each of the two available deterministic neighborhoods of $w_i$ has size at least
$\alpha n-|F|-|T|-2D-2>2k$. Choose a $k$-element set $X_i$ from the available part of $N_{G_{c_i}}(w_i)$, and then choose a $k$-element set $Y_i$ from the available part of $N_{G_{d_i}}(w_i)$ after deleting $X_i$. Thus $X_i$ and $Y_i$ are disjoint and both avoid all excluded vertices. By Lemma~\ref{lem:universal-connect}(i), at most $k-1$ vertices of $T$ have no neighbor in $X_i$ in $R_{c_i}$, and at most $k-1$ vertices of $T$ have no neighbor in $Y_i$ in $R_{d_i}$. Since $|T|>2(k-1)+D$, we can choose a previously unused $z_i\in T$ having a neighbor in each of $X_i$ and $Y_i$ in the corresponding random graph. Choose such neighbors $p_i\in X_i$ and $q_i\in Y_i$. Thus
\begin{equation}
	p_iw_i\in G_{c_i},\quad w_iq_i\in G_{d_i},\quad
	p_iz_i\in R_{c_i},\quad z_iq_i\in R_{d_i}.
	\label{eq:local-absorbing-edges}
\end{equation}
The choices ensure that all $p_i,q_i,z_i$ are pairwise distinct and avoid $F\cup\{u,v\}$.

Set $p_{D+1}=u$. For each $i\in[D]$, we next construct a three-edge path $J_i$ from $q_i$ to $p_{i+1}$ whose successive colors are $\omega(5i-2),\omega(5i-1),\omega(5i)$. At this stage, forbid $F$, $T$, $u,v$, all $p_j,q_j$, and the interiors of the previously constructed $J_j$. The forbidden set has size at most
\[
|F|+|T|+4D+2\le\frac{\alpha n}{20}+\frac{\alpha n}{16}+4D+2<\frac{\alpha n}{4}
\]
for sufficiently large $n$. Hence each endpoint has more than $2k$ available neighbors in the required deterministic color graph. Lemma~\ref{lem:universal-connect}(ii) gives $J_i$, and its two internal vertices can be chosen outside all previously used vertices. Thus the paths $J_1,\ldots,J_D$ are internally vertex-disjoint, and their internal vertices avoid $F\cup T\cup\{u,v,p_1,q_1,\ldots,p_D,q_D\}$.

Let $B$ consist of $u,v$, all $p_i,q_i,z_i$, and all internal vertices of the paths $J_i$. Then
\[
|B|=2+3D+2D=5D+2=h,
\]
and $B\subseteq V\setminus F$. Put $p=p_1$ and $q=v$.

Fix $j\in[D]$. Starting at $p_1$, use the two-edge path $p_i-w_i-q_i$ when $i=j$, and use $p_i-z_i-q_i$ when $i\ne j$. Between these two-edge paths insert $J_i$ for $i=1,\ldots,D$, where $J_D$ ends at $u$. Finally append the two-edge path $u-z_j-v$. By~\eqref{eq:local-absorbing-edges}, the first two edges in the $i$th position have colors $c_i,d_i$; the path $J_i$ has the next three prescribed colors; and the final two edges have colors $a,b$. Thus the resulting path realizes $\omega$. It uses every vertex of $B$ exactly once, together with $w_j$, and has endpoints $p,q$. This proves the lemma.
\end{proof}

\begin{lemma}
	\label{lem:universal-absorber}
	Fix $0<\alpha<1/2$, and put
	\[
	\mu=\frac{\alpha}{10^8},\qquad
	\eta=\frac{\alpha\mu}{100},\qquad
	M=\lfloor\mu n\rfloor,\qquad
	s=\lfloor\eta n\rfloor.
	\]
	Let $D=256$, $h=5D+2$, and define
	\[
	q=7M-2s,\qquad
	a_0=7M+(h+2)q-2,\qquad
	t_0=a_0+s-1.
	\]
	There exists a constant
	$\theta_{\mathrm{abs}}=\theta_{\mathrm{abs}}(\alpha)>0$
	such that the following holds for every
	$0<\theta\le\theta_{\mathrm{abs}}$.
	
	Let $\mathcal G=\{G_i:i\in[n]\}$ and
	$\mathcal R=\{R_i:i\in[n]\}$ be two graph systems
	on the same vertex set $V=[n]$, with
	$\delta(G_i)\ge\alpha n$ for every $i\in[n]$.
	Put $H_i=G_i\cup R_i$ for each $i\in[n]$,
	and let $\mathcal H=\{H_i:i\in[n]\}$.
	Suppose that $\mathcal R$ satisfies
	property~\ref{prop:universal-E},
	where $k=\lceil\theta n\rceil$.
	Then, for every color word $\chi:[t_0]\to[n]$,
	there exists a set $A\subseteq V$ with $|A|=a_0$
	such that, for every set $U\subseteq V\setminus A$
	with $|U|=s$ and every pair of distinct vertices
	$x,y\in U$, there exists a simple $x$-$y$ path
	$P$ realizing $\chi$ in $\mathcal H$ with
	$V(P)=A\cup U$.
\end{lemma}

\begin{figure}[tbp]
	\centering
	\resizebox{\linewidth}{!}{%
		\begin{tikzpicture}[
			x=1cm,y=1cm, every node/.style={font=\small},
			line cap=round,line join=round,
			coreline/.style={line width=1.28pt,draw=blue!72!black},
			joinline/.style={line width=1.34pt,draw=orange!84!black},
			auxline/.style={line width=1.04pt,draw=black!52},
			endvertex/.style={circle,draw=black!75,fill=white,minimum size=2.9mm,
				line width=.65pt,inner sep=0pt},
			corevertex/.style={circle,fill=blue!72!black,inner sep=0pt,minimum size=1.35mm},
			joinvertex/.style={circle,draw=orange!84!black,fill=orange!84!black,
				inner sep=0pt,minimum size=1.95mm},
			auxvertex/.style={circle,fill=black!55,inner sep=0pt,minimum size=1.45mm},
			endpointlabel/.style={font=\scriptsize,inner sep=.5pt},
			module/.style={font=\scriptsize,inner sep=.3pt},
			topblock/.style={rounded corners=2.4pt,line width=.68pt,
				minimum height=7.7mm,inner xsep=3.2pt,inner ysep=1.6pt,align=center},
			topcore/.style={topblock,draw=blue!54!black,fill=blue!9},
			topjoin/.style={topblock,draw=orange!70!black,fill=orange!10},
			topaux/.style={topblock,draw=black!42,fill=black!4},
			softcore/.style={rounded corners=3.4pt,fill=blue!4,draw=blue!22},
			softjoin/.style={rounded corners=3.4pt,fill=orange!5,draw=orange!25},
			alignmark/.style={draw=black!28,densely dotted,line width=.55pt}
			]
			
			\node[font=\footnotesize\bfseries,anchor=west,text=black!70]
			at (0,2.52) {Decomposition of the color word $\chi$};
			\node[font=\footnotesize\bfseries,anchor=west,text=black!70]
			at (0,0.56) {Realizing path};
			
			\node[topaux,minimum width=1.55cm] (Wpre) at (.90,1.88) {$\chi_{\mathrm{pre}}$};
			\node[topcore,minimum width=1.52cm] (Wb1) at (2.875,1.88) {$\chi_1^{(h)}$};
			\node[topjoin,minimum width=1.44cm] (Wj1) at (4.85,1.88) {$\chi_1^{(3)}$};
			\node[topcore,minimum width=1.52cm] (Wb2) at (6.825,1.88) {$\chi_2^{(h)}$};
			\node[topjoin,minimum width=1.44cm] (Wj2) at (8.80,1.88) {$\chi_2^{(3)}$};
			\node[font=\large,text=black!70] at (10.55,1.88) {$\cdots$};
			\node[topjoin,minimum width=1.78cm] (Wjlast) at (12.475,1.88) {$\chi_{q-1}^{(3)}$};
			\node[topcore,minimum width=1.52cm] (Wblast) at (14.625,1.88) {$\chi_q^{(h)}$};
			\node[topaux,minimum width=1.48cm] (Wsuf) at (16.50,1.88) {$\chi_{\mathrm{suf}}$};
			
			\draw[softcore] (1.65,-.30) rectangle (4.10,.30);
			\draw[softjoin] (3.98,-.30) rectangle (5.67,.30);
			\draw[softcore] (5.60,-.30) rectangle (8.03,.30);
			\draw[softjoin] (7.93,-.30) rectangle (9.62,.30);
			\draw[softjoin] (11.31,-.30) rectangle (13.66,.30);
			\draw[softcore] (13.42,-.30) rectangle (15.83,.30);
			
			\draw[auxline] (0,0)--(.43,0)--(.65,0);
			\draw[auxline] (1.10,0)--(1.39,0)--(1.80,0);
			\node[auxvertex] at (.43,0) {};
			\node[auxvertex] at (1.39,0) {};
			\node[font=\scriptsize,text=black!65] at (.87,0) {$\cdots$};
			
			\draw[coreline] (1.80,0)--(2.40,0)--(2.53,0);
			\draw[coreline] (3.20,0)--(3.37,0)--(3.95,0);
			\node[corevertex] at (2.40,0) {};
			\node[corevertex] at (3.37,0) {};
			\node[font=\scriptsize,text=blue!72!black] at (2.865,0) {$\cdots$};
			
			\draw[joinline] (3.95,0)--(4.55,0)--(5.15,0)--(5.75,0);
			\node[joinvertex] at (4.55,0) {};
			\node[joinvertex] at (5.15,0) {};
			
			\draw[coreline] (5.75,0)--(6.35,0)--(6.48,0);
			\draw[coreline] (7.15,0)--(7.30,0)--(7.90,0);
			\node[corevertex] at (6.35,0) {};
			\node[corevertex] at (7.30,0) {};
			\node[font=\scriptsize,text=blue!72!black] at (6.815,0) {$\cdots$};
			
			\draw[joinline] (7.90,0)--(8.50,0)--(9.10,0)--(9.70,0);
			\node[joinvertex] at (8.50,0) {};
			\node[joinvertex] at (9.10,0) {};
			
			\draw[auxline] (9.70,0)--(9.97,0);
			\draw[auxline] (11.12,0)--(11.40,0);
			\node[font=\scriptsize,text=black!65] at (10.55,0) {$\cdots$};
			
			\draw[joinline] (11.40,0)--(12.12,0)--(12.83,0)--(13.55,0);
			\node[joinvertex] at (12.12,0) {};
			\node[joinvertex] at (12.83,0) {};
			
			\draw[coreline] (13.55,0)--(14.15,0)--(14.28,0);
			\draw[coreline] (14.95,0)--(15.10,0)--(15.70,0);
			\node[corevertex] at (14.15,0) {};
			\node[corevertex] at (15.10,0) {};
			\node[font=\scriptsize,text=blue!72!black] at (14.615,0) {$\cdots$};
			
			\draw[auxline] (15.70,0)--(16.23,0)--(16.77,0)--(17.30,0);
			\node[auxvertex] at (16.23,0) {};
			\node[auxvertex] at (16.77,0) {};
			
			\foreach \xp in {0,1.80,3.95,5.75,7.90,9.70,11.40,13.55,15.70,17.30} {
				\node[endvertex] at (\xp,0) {};
			}
			\node[endpointlabel,above=4.2pt] at (1.80,0) {$a_1$};
			\node[endpointlabel,above=4.2pt] at (3.95,0) {$b_1$};
			\node[endpointlabel,above=4.2pt] at (5.75,0) {$a_2$};
			\node[endpointlabel,above=4.2pt] at (7.90,0) {$b_2$};
			\node[endpointlabel,above=4.2pt] at (9.70,0) {$a_3$};
			\node[endpointlabel,above=4.2pt] at (11.40,0) {$b_{q-1}$};
			\node[endpointlabel,above=4.2pt] at (13.55,0) {$a_q$};
			\node[endpointlabel,above=4.2pt] at (15.70,0) {$b_q$};
			\node[endpointlabel,left=5pt] at (0,0) {$x$};
			\node[endpointlabel,right=5pt] at (17.30,0) {$y$};
			
			\node[endpointlabel,text=orange!84!black,below=4.6pt] at (4.55,0) {$r_1$};
			\node[endpointlabel,text=orange!84!black,below=4.6pt] at (5.15,0) {$s_1$};
			\node[endpointlabel,text=orange!84!black,below=4.6pt] at (8.50,0) {$r_2$};
			\node[endpointlabel,text=orange!84!black,below=4.6pt] at (9.10,0) {$s_2$};
			\node[endpointlabel,text=orange!84!black,below=4.6pt] at (12.12,0) {$r_{q-1}$};
			\node[endpointlabel,text=orange!84!black,below=4.6pt] at (12.83,0) {$s_{q-1}$};
			
			\node[module,text=black!60] at (.90,-.76) {prefix};
			\node[module,text=blue!72!black] at (2.875,-.76) {local core $B_1$};
			\node[module,text=orange!84!black] at (4.85,-.76) {$J_1$};
			\node[module,text=blue!72!black] at (6.825,-.76) {local core $B_2$};
			\node[module,text=orange!84!black] at (8.80,-.76) {$J_2$};
			\node[module,text=black!60] at (10.55,-.76) {$\cdots$};
			\node[module,text=orange!84!black] at (12.475,-.76) {$J_{q-1}$};
			\node[module,text=blue!72!black] at (14.625,-.76) {local core $B_q$};
			\node[module,text=black!60] at (16.50,-.76) {suffix};
			
			\foreach \w/\xc in {Wpre/.90,Wb1/2.875,Wj1/4.85,Wb2/6.825,Wj2/8.80,Wjlast/12.475,Wblast/14.625,Wsuf/16.50} {
				\draw[alignmark] (\w.south) -- (\xc,.72);
			}
		\end{tikzpicture}%
	}
	\caption{Realizing the decomposition of the color word $\chi$. Each blue segment is an $a_i$--$b_i$ path through the local core $B_i$ together with its assigned candidate vertex. Each orange connector $J_i=b_i r_i s_i a_{i+1}$ has exactly two internal vertices and realizes $\chi_i^{(3)}$. The gray prefix joins $x$ to $a_1$, and the gray suffix joins $b_q$ to $y$. Ellipses indicate omitted parts of longer paths or the intermediate blocks of the construction.}
	\label{fig:chi-block-realization-graph-v3}
\end{figure}
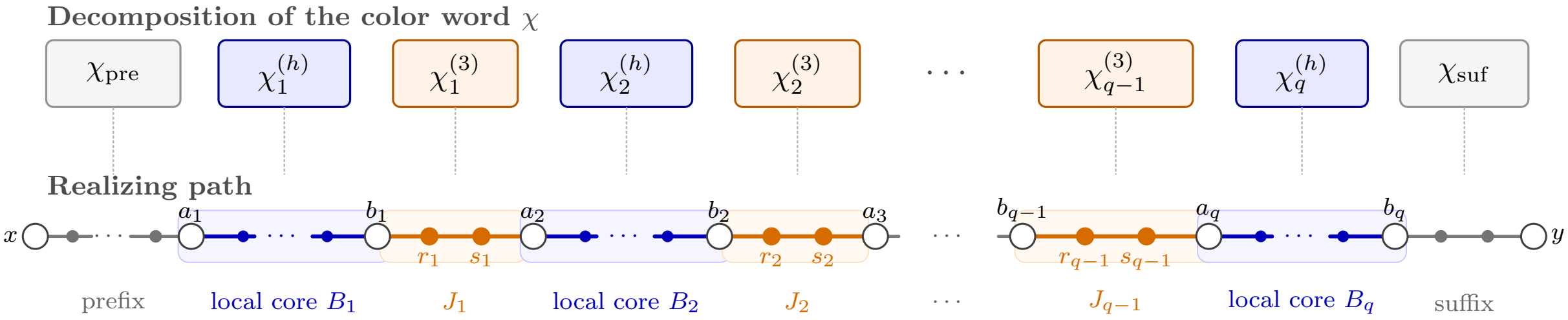

\begin{proof}
Let $\theta_{\mathrm{loc}}$ be the constant supplied by Lemma~\ref{lem:universal-local}. Choose
\begin{equation}
	0<\theta_{\mathrm{abs}}<
	\min\left\{\theta_{\mathrm{loc}},
	\frac{\alpha\mu}{1000}\right\}.
	\label{eq:theta-abs-choice}
\end{equation}
By the definitions of the parameters, for all sufficiently large $n$,
we have
\begin{equation}
	s\ge2,\qquad 2s\le M,\qquad q\ge1,\qquad
	a_0\le8995M<\frac{\alpha n}{100},\qquad t_0<n.
	\label{eq:absorber-parameter-bounds}
\end{equation}

We first choose a reservoir set $Z_0\subseteq V$ of size $2M$ such that
\begin{equation}
	\deg_{G_c}(v,Z_0)\ge\alpha M
	\qquad\text{for every }v\in V\text{ and }c\in[n].
	\label{eq:reservoir-degree}
\end{equation}
Choose $Z_0$ uniformly at random among all $2M$-element
subsets of $V$. For every fixed $v\in V$ and $c\in[n]$, the random variable $X_{v,c}\coloneqq \deg_{G_c}(v,Z_0)$ has a hypergeometric distribution and satisfies
\[
\mathbb E[X_{v,c}]
=\frac{2M}{n}\deg_{G_c}(v)
\ge 2\alpha M.
\]
Applying the lower-tail bound in Lemma~\ref{lem:chernoff_hyper}
with $\lambda=1/2$, we obtain
\[
\begin{aligned}
	\mathbb P(X_{v,c}<\alpha M)
	&\le
	\mathbb P\left(
	X_{v,c}\le\frac12\mathbb E[X_{v,c}]
	\right)
	\le
	\exp\left(
	-\frac{\mathbb E[X_{v,c}]}{8}
	\right)
	\le \exp\left(-\frac{\alpha M}{4}\right).
\end{aligned}
\]
Consequently, a union bound over all pairs $v\in V$ and $c\in[n]$ shows that
\[
\begin{aligned}
	\mathbb P\left(
	\exists\,v\in V,\ c\in[n]:
	\deg_{G_c}(v,Z_0)<\alpha M
	\right)
	\le n^2\exp\left(-\frac{\alpha M}{4}\right)
	\le n^2\exp\left(-\frac{\alpha\mu n}{8}\right)
	=o(1),
\end{aligned}
\]
where the last inequality follows from
$M=\lfloor\mu n\rfloor\ge\mu n/2$.
Thus, the random set $Z_0$ satisfies~\eqref{eq:reservoir-degree} w.h.p.
Fix such a set $Z_0$. Then we have
\[
|V\setminus Z_0|
=n-2M
\ge n-2\mu n
=(1-2\mu)n
\ge 5\mu n
\ge 5M.
\]
Hence, we can choose a set
$Y_0\subseteq V\setminus Z_0$ with $|Y_0|=5M$.

Take the template $\mathcal M$ from Lemma~\ref{lem:template}, with parameter $M$. Label its right class by $Y_0\cup Z_0$, with $Z_0$ as the right flexible set. Choose a fixed set $L_0\subseteq L_{\mathrm{flex}}$ of size $2s$. The remaining left vertices are denoted by $\lambda_1,\ldots,\lambda_q$, where $q=7M-2s$. For each $i\in[q]$, let $L_i\coloneqq N_{\mathcal M}(\lambda_i)$. Clearly $L_i\subseteq Y_0\cup Z_0$. Since $\mathcal M$ is $D$-regular, for any $i\in[q]$, we have $|L_i|=D$.

Fix an arbitrary color word $\chi:[t_0]\to[n]$.
The identity
	\begin{align*}
		3(s-1)+qh+3(q-1)+3
		&=q(h+3)+3s-3\\
		&=7M+(h+2)q+s-3\\
		&=a_0+s-1=t_0
	\end{align*}
allows us to decompose $\chi$ as
\[
\chi
=
\chi_{\mathrm{pre}}\,
\chi_1^{(h)}\,
\chi_1^{(3)}\,
\chi_2^{(h)}\,
\chi_2^{(3)}
\cdots
\chi_{q-1}^{(3)}\,
\chi_q^{(h)}\,
\chi_{\mathrm{suf}},
\]
where $|\chi_{\mathrm{pre}}|=3(s-1)$,
$|\chi_i^{(h)}|=h$ for every $i\in[q]$,
$|\chi_j^{(3)}|=3$ for every $j\in[q-1]$,
and $|\chi_{\mathrm{suf}}|=3$. 
Figure~\ref{fig:chi-block-realization-graph-v3}
illustrates this decomposition and the corresponding
path structure used to realize the subwords of $\chi$.

We construct the local cores successively.
Suppose that, for some $i\in[q]$, pairwise disjoint
local cores $(B_j,a_j,b_j)$ for
$(\mathcal H,L_j,\chi_j^{(h)})$ have already been
constructed for all $j<i$.
Define the forbidden set
\[
F_i=Y_0\cup Z_0\cup\bigcup_{j<i}B_j.
\]
Since $L_i\subseteq Y_0\cup Z_0\subseteq F_i$
and $|F_i|\le 7M+qh\le a_0<\alpha n/20$,
where the last inequality follows from
\eqref{eq:absorber-parameter-bounds},
we may apply Lemma~\ref{lem:universal-local} with
$F=F_i$, $L=L_i$, and
$\omega=\chi_i^{(h)}$.
This yields a local core $(B_i,a_i,b_i)$
for $(\mathcal H,L_i,\chi_i^{(h)})$ with
$B_i\subseteq V\setminus F_i$.
Proceeding inductively, we obtain pairwise
disjoint local cores $B_1,\ldots,B_q$,
all disjoint from $Y_0\cup Z_0$.

Next, we successively construct three-edge paths $J_1,\ldots,J_{q-1}$, where each $J_i$ connects $b_i$ to $a_{i+1}$ and realizes the prescribed subword $\chi_i^{(3)}$ for $i\in[q-1]$. For every $i\in[q-1]$, let
\[
S_i=Y_0\cup Z_0\cup\bigcup_{j=1}^q B_j
\cup\bigcup_{j<i}\mathrm{int}(J_j),
\]
where $\mathrm{int}(J_j)$ denotes the set of internal vertices of $J_j$. By~\eqref{eq:absorber-parameter-bounds}, we have
\[
|S_i|\le 7M+qh+2(i-1)
\le a_0<\frac{\alpha n}{100}.
\]
Hence, for every $c\in[n]$ and $x\in\{b_i,a_{i+1}\}$,
\[
\deg_{G_c}(x,V\setminus S_i)
\ge\alpha n-|S_i|
>\frac{99\alpha n}{100}>2k,
\]
where the last inequality follows from $k=\lceil\theta n\rceil$ and $\theta\le\theta_{\mathrm{abs}}<\alpha\mu/1000$. Applying Lemma~\ref{lem:universal-connect}(ii) with $Z=V\setminus S_i$ and the three colors prescribed by $\chi_i^{(3)}$, we obtain a three-edge $b_i$-$a_{i+1}$ path $J_i$ realizing $\chi_i^{(3)}$ such that $\mathrm{int}(J_i)\cap S_i=\varnothing$. Consequently, the connectors have pairwise disjoint interiors, all disjoint from $Y_0\cup Z_0$ and the local cores.

Define
\[
A=Y_0\cup Z_0\cup\bigcup_{i=1}^q B_i
\cup\bigcup_{i=1}^{q-1}\mathrm{int}(J_i).
\]
By the pairwise disjointness of the constituent sets, we have
$|A|=7M+qh+2(q-1)=a_0$.
Note that $A$ is now fixed and depends only on the prescribed color word $\chi$ and the preceding construction, not on the set of vertices to be absorbed.

Now fix an arbitrary set $U\subseteq V\setminus A$ with $|U|=s$ and distinct vertices $x,y\in U$. Enumerate $U\setminus\{x,y\}$ as $w_1,\ldots,w_{s-2}$. We successively connect $x,w_1,\ldots,w_{s-2},a_1$ by $s-1$ three-edge paths realizing the consecutive length-three subwords of $\chi_{\mathrm{pre}}$ in order, and connect $b_q$ to $y$ by a three-edge path realizing $\chi_{\mathrm{suf}}$. The two internal vertices of each of these $s$ connections are chosen from the unused vertices of $Z_0$.
Since each connection uses two distinct vertices of $Z_0$, the set $Z_{\mathrm{used}}$ of reservoir vertices used by these $s$ connections satisfies $|Z_{\mathrm{used}}|=2s$. By~\eqref{eq:reservoir-degree}, at each step, every endpoint has at least $\alpha M-2s$ neighbors in the unused part of $Z_0$ in each required deterministic color graph. Moreover, by the definitions of $M,s,\eta$ and~\eqref{eq:theta-abs-choice}, we have $\alpha M-2s\ge 49\alpha\mu n/50-\alpha\ge 2k$.
Thus, Lemma~\ref{lem:universal-connect}(ii) can be applied successively to construct all $s$ connections with pairwise disjoint interiors in $Z_0$.

Since $L_0\subseteq L_{\mathrm{flex}}$, $Z_{\mathrm{used}}\subseteq Z_0=R_{\mathrm{flex}}$, and $|L_0|=|Z_{\mathrm{used}}|=2s\le M$, Lemma~\ref{lem:template} guarantees a perfect matching in $\mathcal M-(L_0\cup Z_{\mathrm{used}})$. This matching assigns each $\lambda_i$ to a distinct vertex $z_i\in L_i$, and the vertices $z_1,\ldots,z_q$ exhaust $Y_0\cup(Z_0\setminus Z_{\mathrm{used}})$. For each $i\in[q]$, take the $a_i$-$b_i$ path on $B_i\cup\{z_i\}$ guaranteed by the local core $(B_i,a_i,b_i)$, and concatenate these paths using the connectors $J_1,\ldots,J_{q-1}$. The resulting $a_1$-$b_q$ path has vertex set exactly $A\setminus Z_{\mathrm{used}}$ and realizes the word $\chi_1^{(h)}\chi_1^{(3)}\cdots\chi_{q-1}^{(3)}\chi_q^{(h)}$.

Finally, concatenating the $x$-$a_1$ path, the $a_1$-$b_q$ path constructed above, and the $b_q$-$y$ path yields a simple $x$-$y$ path with vertex set $(U\cup Z_{\mathrm{used}})\cup(A\setminus Z_{\mathrm{used}})=A\cup U$, realizing the entire color word $\chi$. Since $A$ was constructed independently of the choice of $U,x,y$, the proof is complete.
\end{proof}
\subsection{Uniform ordered almost-spanning paths}
\label{subsec:universal-path}

The next lemma supplies the long path needed after the absorbing set has been removed. Its statement is uniform over all large vertex subsets. This uniformity is important because the absorbing set constructed in Subsection~\ref{subsec:universal-absorber} depends on the prescribed color word and on the realized random perturbation.

\begin{lemma}
	\label{lem:universal-path}
	Fix $\beta,\varepsilon,\nu\in(0,1)$. There exists a constant $\theta_{\mathrm{path}}=\theta_{\mathrm{path}}(\beta,\varepsilon,\nu)>0$ such that the following holds for every $0<\theta\le\theta_{\mathrm{path}}$. Let $\{G_i:i\in[n]\}$ and $\{R_i:i\in[n]\}$ be two graph systems on the common vertex set $V=[n]$, and put $H_i=G_i\cup R_i$ for each $i\in[n]$. Suppose that $\{R_i:i\in[n]\}$ satisfies $(\mathsf E_k)$, where $k=\lceil\theta n\rceil$.
	Then, simultaneously for every $W\subseteq V$ with $N=|W|\ge\nu n$ and $\delta(G_c[W])\ge\beta N$ for all $c\in[n]$, every integer $1\le t\le(1-\varepsilon)N$, and every color word $f:[t]\to[n]$, there exists a simple path $P=v_0v_1\cdots v_t$ in $W$ satisfying
	\[
	v_{j-1}v_j\in E(H_{f(j)})
	\qquad\text{for every }j\in[t].
	\]
\end{lemma}
\begin{proof}
	Set $\sigma=\varepsilon/4$, and choose a fixed integer $K$ such that $\rho\coloneqq 16/(\beta K)<\varepsilon/10$. Choose $\theta_{\mathrm{path}}>0$ sufficiently small that
	\begin{equation}
		k=\lceil\theta n\rceil
		\le \min\left\{\frac{\beta\sigma\nu n}{64K},
		\frac{\nu n}{64K}\right\}
		\label{eq:path-k-bound}
	\end{equation}
	whenever $0<\theta\le\theta_{\mathrm{path}}$.
	
	Fix an eligible set $W\subseteq V$, write $N=|W|$, and fix an integer $1\le t\le(1-\varepsilon)N$ and a color word $f:[t]\to[n]$. Throughout the proof, the threshold $k=\lceil\theta n\rceil$ is defined relative to $n$, not $N$. Since any two disjoint $k$-element subsets of $W$ are also disjoint $k$-element subsets of $V$, property $(\mathsf E_k)$ applies directly within $W$.
	
	Put
	\begin{equation}
		m=\left\lfloor\frac{(1-\rho)N}{K}\right\rfloor,
		\qquad z=N-Km.
		\label{eq:path-partition-sizes}
	\end{equation}
	Then $m\ge N/(2K)$, $z\ge\rho N$, and $m,z=\Theta(n)$, since $N\ge\nu n$ and $K,\rho,\nu$ are fixed. We first find a partition
	$W=Z\cup W_1\cup\cdots\cup W_K$,
	where $|Z|=z$ and $|W_j|=m$ for every $j\in[K]$,
	such that
	\begin{equation}
		\deg_{G_c}(v,W_j)\ge\frac{\beta m}{2},
		\qquad
		\deg_{G_c}(v,Z)\ge\frac{\beta z}{2}
		\qquad
		\text{for all }v\in W,\ c\in[n],\ j\in[K].
		\label{eq:path-partition-degrees}
	\end{equation}
	
	To obtain such a partition, choose one uniformly at random among all partitions with the prescribed part sizes. For fixed $v\in W$, $c\in[n]$, and a specified part $S$ of size $r\in\{m,z\}$, the set $S$ is uniformly distributed among the $r$-element subsets of $W$. Thus, $X\coloneqq \deg_{G_c}(v,S)$ has a hypergeometric distribution and satisfies $\mathbb E[X]=(r/N)\deg_{G_c}(v,W)\ge\beta r$. Applying Lemma~\ref{lem:chernoff_hyper} with $\lambda=1/2$, we obtain 
	\[\mathbb P\left( X<\frac{\beta r}{2}\right) \le\exp\left( -\frac{\mathbb E[X]}{8}\right) \le\exp\left( -\frac{\beta r}{8}\right) .\] 
	A union bound over all vertices, colors, and parts shows that the probability of a violation of~\eqref{eq:path-partition-degrees} is at most $n^2(K+1)\exp(-\beta\min\{m,z\}/8)=o(1)$. Fix a partition satisfying~\eqref{eq:path-partition-degrees}. This random choice is used only to establish existence and requires no independence assumptions on the graph system.
	
	If $t<K-1$, the minimum degree condition allows us to construct a path realizing $f$ greedily using only deterministic edges. We therefore assume that $t\ge K-1$ and set
	\begin{equation}
		q=\left\lfloor\frac{t+3}{K+2}\right\rfloor,
		\qquad b=t+3-q(K+2).
		\label{eq:path-block-parameters}
	\end{equation}
	Then $q\ge1$, $0\le b<K+2$, and
	\begin{equation}
		t=b+q(K-1)+3(q-1).
		\label{eq:path-length-decomposition}
	\end{equation}
	Using $t\le(1-\varepsilon)N$ and $\rho<\varepsilon/10$, together with~\eqref{eq:path-partition-sizes} and~\eqref{eq:path-block-parameters}, we obtain
	\begin{equation}
		\frac qm
		\le \frac{K(1-\varepsilon)}{(K+2)(1-\rho)}+o(1)
		<1-\sigma.
		\label{eq:path-block-density}
	\end{equation}
	In particular, $q\le(1-\sigma)m$. By~\eqref{eq:path-length-decomposition}, we can decompose $f$, in order, as
	\begin{equation}
		f=f_{\mathrm{pre}}\,f_1\,g_1\cdots
		f_{q-1}\,g_{q-1}\,f_q,
		\label{eq:path-word-decomposition}
	\end{equation}
	where $|f_{\mathrm{pre}}|=b$, $|f_i|=K-1$ for every $i\in[q]$, and $|g_i|=3$ for every $i\in[q-1]$. Each subword is indexed starting at $1$. If $b=0$, the prefix is empty; if $q=1$, there are no connector subwords and the decomposition reduces to $f=f_{\mathrm{pre}}f_1$.
	
	We next construct vertex-disjoint paths $P_1,\ldots,P_q$ such that each $P_i$ meets every part $W_j$ in exactly one vertex and realizes $f_i$ when traversed from $W_1$ to $W_K$. For this purpose, consider the following auxiliary random process, defined on every outcome, including those on which a required perfect matching does not exist.
	
	At the start of round $i\in[q]$, let $W_j^{(i)}$ be the current subset of $W_j$, so that $|W_j^{(i)}|=m_i\coloneqq m-i+1$ for every $j\in[K]$. Consider the bipartite graphs $H_{f_i(j)}[W_j^{(i)},W_{j+1}^{(i)}]$ for $j\in[K-1]$. If all of them have perfect matchings, choose one in each graph by a fixed deterministic rule. Their union decomposes into exactly $m_i$ vertex-disjoint paths traversing the parts $W_1^{(i)},\ldots,W_K^{(i)}$ in order. Indeed, starting from any vertex of $W_1^{(i)}$ and following the unique matching edge to each successive part produces one such path, and these paths partition every current part. Choose one of these paths uniformly at random, save it as $P_i$, and delete its vertex from each part. If at least one required perfect matching does not exist, mark the run as failed and instead delete one uniformly random vertex independently from each current part. In either case, continue until all $q$ rounds have been completed.
	
	Figure~\ref{fig:matching-chain} illustrates a successful round. Each matching edge between $W_j^{(i)}$ and $W_{j+1}^{(i)}$ lies in $H_{f_i(j)}$, so every matching chain, and hence the selected path $P_i$, realizes $f_i$ from left to right. Selecting one chain uniformly deletes exactly one vertex from each part.
	
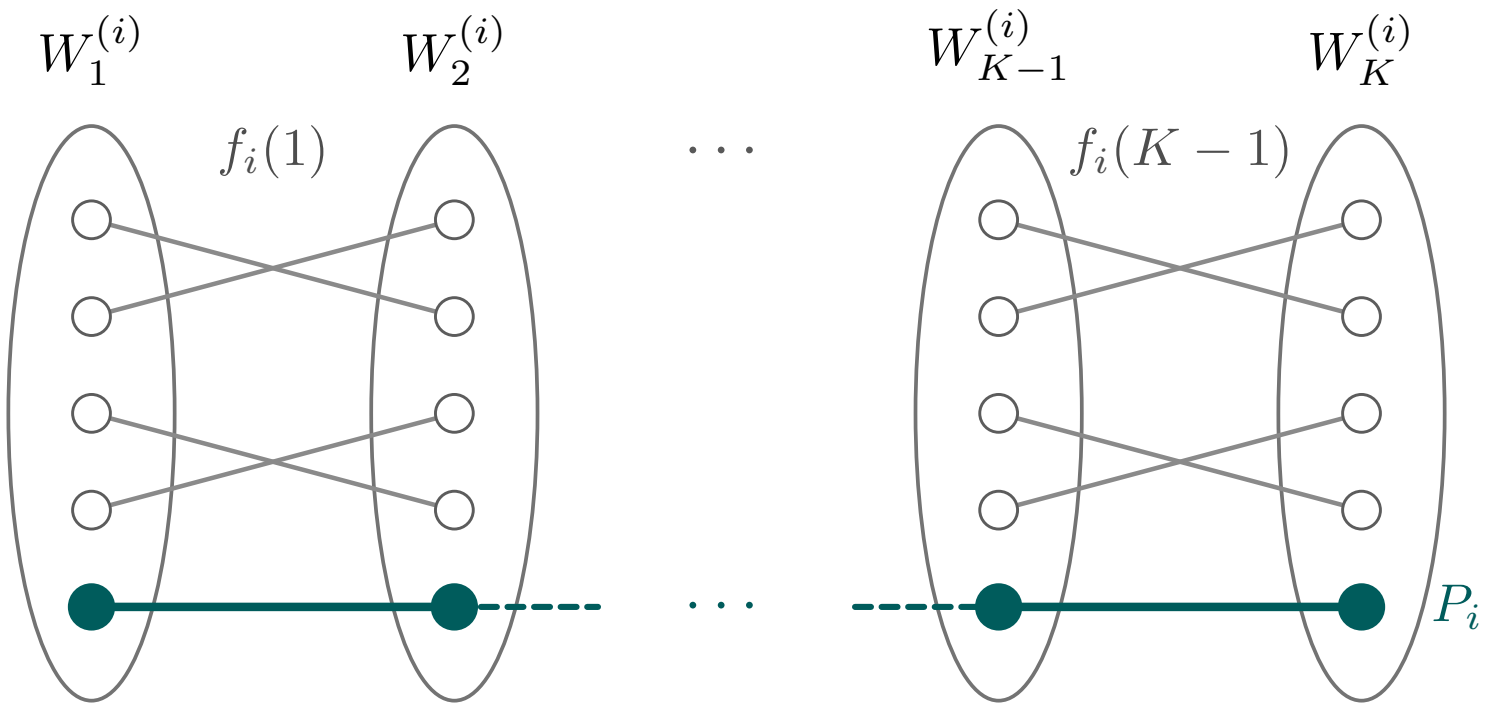
\begin{figure}[tbp]
	\centering
	\begin{tikzpicture}[
		x=1cm,y=1cm,
		line cap=round,line join=round,
		mc part/.style={
			ellipse,draw=black!55,line width=.70pt,
			minimum width=11mm,minimum height=38mm,
			inner sep=0pt,outer sep=0pt
		},
		mc dot/.style={
			circle,draw=black!64,fill=white,
			line width=.55pt,minimum size=2.5mm,
			inner sep=0pt,outer sep=0pt
		},
		mc selected dot/.style={
			circle,draw=teal!72!black,
			fill=teal!72!black,
			line width=.65pt,minimum size=2.9mm,
			inner sep=0pt,outer sep=0pt
		},
		mc edge/.style={
			draw=black!46,line width=.85pt
		},
		mc selected edge/.style={
			draw=teal!72!black,line width=1.6pt
		},
		mc guide/.style={
			draw=teal!72!black,
			line width=1.15pt,densely dashed
		},
		mc name/.style={
			font=\small,inner sep=1pt
		},
		mc word/.style={
			font=\small,inner sep=1pt,text=black!70
		}
		]
		
		\foreach \j/\xx/\lab in {
			1/0/1,
			2/2.4/2,
			3/6.0/{K-1},
			4/8.4/K
		}{
			\node[mc part] at (\xx,0) {};
			
			\node[mc name,anchor=south]
			at (\xx,2.13) {$W_{\lab}^{(i)}$};
			
			\foreach \r/\yy in {
				1/1.28,2/.64,3/0,4/-.64,5/-1.28
			}{
				\coordinate (mc-\j-\r) at (\xx,\yy);
			}
		}
		
		\node[mc word] at (1.20,1.73) {$f_i(1)$};
		\node[mc word] at (7.20,1.73) {$f_i(K-1)$};
		
		\node[font=\large,text=black!65]
		at (4.20,1.73) {$\cdots$};
		
		\draw[mc edge] (mc-1-1)--(mc-2-2);
		\draw[mc edge] (mc-1-2)--(mc-2-1);
		\draw[mc edge] (mc-1-3)--(mc-2-4);
		\draw[mc edge] (mc-1-4)--(mc-2-3);
		
		\draw[mc edge] (mc-3-1)--(mc-4-2);
		\draw[mc edge] (mc-3-2)--(mc-4-1);
		\draw[mc edge] (mc-3-3)--(mc-4-4);
		\draw[mc edge] (mc-3-4)--(mc-4-3);
		
		\draw[mc selected edge] (mc-1-5)--(mc-2-5);
		\draw[mc selected edge] (mc-3-5)--(mc-4-5);
		
		\draw[mc guide] (mc-2-5)--(3.35,-1.28);
		\draw[mc guide] (5.05,-1.28)--(mc-3-5);
		
		\node[font=\large,text=teal!72!black]
		at (4.20,-1.28) {$\cdots$};
		
		\foreach \j in {1,2,3,4}{
			\foreach \r in {1,2,3,4}{
				\node[mc dot] at (mc-\j-\r) {};
			}
			\node[mc selected dot] at (mc-\j-5) {};
		}
		
		\node[
		mc name,
		text=teal!72!black,
		anchor=west
		] at (8.82,-1.28) {$P_i$};
		
	\end{tikzpicture}
	
	\caption{
		A successful round of the matching-chain process.
		The first two and last two parts of
		$W_1^{(i)},\ldots,W_K^{(i)}$ are shown;
		the intervening parts are omitted.
		Each displayed pair of consecutive parts is
		joined by a perfect matching in the graph
		of the prescribed color shown above it.
		The highlighted chain $P_i$ traverses all
		$K$ parts, meeting each in exactly one
		vertex and realizing the color word $f_i$.
		The dashed stubs and ellipsis indicate an
		omitted portion of this path, not an edge
		between $W_2^{(i)}$ and $W_{K-1}^{(i)}$.
		Five vertices per displayed part are shown
		schematically.
	}
	\label{fig:matching-chain}
\end{figure}
	
	The key observation is that each part retains a uniform marginal distribution throughout the process. Let $\mathcal F_i$ denote the full history before round $i$, including all previous deletions and failure marks. Conditional on $\mathcal F_i$, the vertex deleted from any specified part $W_j^{(i)}$ is uniform in that part. When the required matchings exist, this follows because their chains partition every part and one chain is chosen uniformly; otherwise, it follows from the dummy-deletion rule. Consequently, each $W_j^{(i)}$ is marginally a uniformly random $m_i$-element subset of $W_j$. Indeed, this holds initially, and for any fixed set $T\subseteq W_j$ with $|T|=m_i-1$, the induction step gives
	\begin{equation}
		\begin{aligned}
			\mathbb P(W_j^{(i+1)}=T)
			&=\sum_{v\in W_j\setminus T}
			\mathbb P(W_j^{(i)}=T\cup\{v\})\frac1{m_i}\\
			&=\frac{m-m_i+1}{m_i\binom{m}{m_i}}
			=\frac1{\binom{m}{m_i-1}}.
		\end{aligned}
		\label{eq:path-uniform-deletion}
	\end{equation}
	No independence between different parts is needed, and we do not condition on previous rounds being successful.
	
	By the marginal uniformity established in~\eqref{eq:path-uniform-deletion}, for every fixed $v\in W$, $c\in[n]$, $j\in[K]$, and $i\in[q]$, the random variable $X\coloneqq \deg_{G_c}(v,W_j^{(i)})$ is hypergeometric. Moreover, \eqref{eq:path-partition-degrees} gives $\mathbb E[X]=(m_i/m)\deg_{G_c}(v,W_j)\ge\beta m_i/2$. Since $m_i\ge m-q+1\ge\sigma m$ by~\eqref{eq:path-block-density}, Lemma~\ref{lem:chernoff_hyper}, applied with $\lambda=1/2$, yields
	\begin{equation}
		\mathbb P\left(\deg_{G_c}(v,W_j^{(i)})<\frac{\beta m_i}{4}\right)
		\le \exp\left(-\frac{\beta m_i}{16}\right)
		\le \exp\left(-\frac{\beta\sigma m}{16}\right).
		\label{eq:path-degree-tail}
	\end{equation}
	Let $\mathcal D$ be the event that
	\begin{equation}
		\deg_{G_c}(v,W_j^{(i)})\ge\frac{\beta m_i}{4}
		\qquad
		\text{for all }v\in W,\ c\in[n],\ j\in[K],\ i\in[q].
		\label{eq:path-residual-degrees}
	\end{equation}
	A union bound using~\eqref{eq:path-degree-tail} gives $\mathbb P(\mathcal D^c)\le Kn^3\exp(-\beta\sigma m/16)=o(1)$, where the probability is taken only over the auxiliary process.
	
	By $m\ge N/(2K)\ge\nu n/(2K)$ and~\eqref{eq:path-k-bound}, we have $\beta m_i/4\ge\beta\sigma\nu n/(8K)\ge k$. Set $d_i\coloneqq \lceil\beta m_i/4\rceil$. On $\mathcal D$, every required deterministic bipartite graph $G_{f_i(j)}[W_j^{(i)},W_{j+1}^{(i)}]$ has minimum degree at least $d_i\ge k$ on both sides. Lemma~\ref{lem:universal-Hall} therefore guarantees a perfect matching in each corresponding graph $H_{f_i(j)}[W_j^{(i)},W_{j+1}^{(i)}]$. Thus, no round can fail on $\mathcal D$. Since $\mathbb P(\mathcal D)>0$, we may fix a run with no failed round, obtaining the required paths $P_1,\ldots,P_q$.
	
	It remains to join consecutive paths and add the prefix. Since $q\le m\le N/K$ and $b<K+2$, these operations require at most $2(q-1)+b\le2N/K+K+1<3N/K$ vertices of $Z$. On the other hand, \eqref{eq:path-partition-degrees} and $z\ge\rho N$ give $\deg_{G_c}(v,Z)\ge\beta z/2\ge\beta\rho N/2=8N/K$ for every $v\in W$ and $c\in[n]$. Hence, throughout these operations, every required deterministic neighborhood contains more than $5N/K>2k$ unused vertices of $Z$, where the last inequality follows from~\eqref{eq:path-k-bound}.
	
	For each $i\in[q]$, let $u_i\in W_1$ and $v_i\in W_K$ be the initial and terminal vertices of $P_i$, respectively. For every $i\in[q-1]$, apply Lemma~\ref{lem:universal-connect}(ii) to obtain a three-edge $v_i$-$u_{i+1}$ path $Q_i$ realizing $g_i$, with both internal vertices chosen from the unused part of $Z$. If $b>0$, starting from $u_1$, extend the resulting path backwards using the colors $f_{\mathrm{pre}}(b),\ldots,f_{\mathrm{pre}}(1)$ in this order, choosing a fresh vertex of $Z$ at each step. The same degree bound guarantees every extension. Denote the added prefix path, oriented towards $u_1$, by $Q_{\mathrm{pre}}$; it realizes $f_{\mathrm{pre}}$. If $b=0$, let $Q_{\mathrm{pre}}$ be the trivial path consisting of $u_1$. 
	Figure~\ref{fig:path-word-assembly} illustrates
	how the paths $Q_{\mathrm{pre}},P_1,\ldots,P_q$
	and the connectors $Q_1,\ldots,Q_{q-1}$
	are concatenated to realize the prescribed
	color word $f$.

	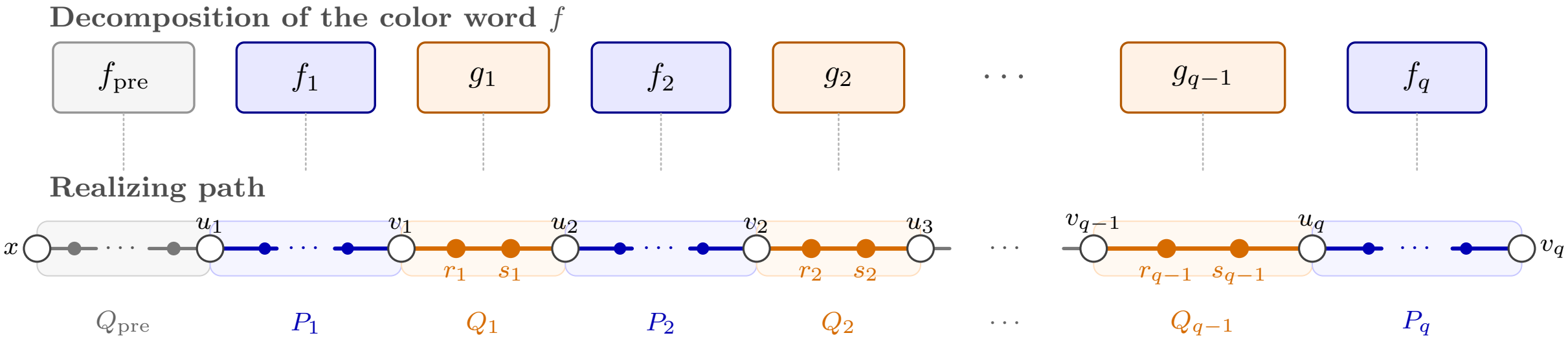
\begin{figure}[tbp]
		\centering
		\resizebox{\linewidth}{!}{%
			\begin{tikzpicture}[
				x=1cm,y=1cm,every node/.style={font=\small},
				line cap=round,line join=round,
				coreline/.style={
					line width=1.25pt,draw=blue!71!black
				},
				joinline/.style={
					line width=1.35pt,draw=orange!84!black
				},
				auxline/.style={
					line width=1.05pt,draw=black!53
				},
				endvertex/.style={
					circle,draw=black!75,fill=white,
					minimum size=2.9mm,line width=.65pt,
					inner sep=0pt
				},
				corevertex/.style={
					circle,fill=blue!71!black,
					inner sep=0pt,minimum size=1.35mm
				},
				joinvertex/.style={
					circle,draw=orange!84!black,
					fill=orange!84!black,
					inner sep=0pt,minimum size=1.95mm
				},
				auxvertex/.style={
					circle,fill=black!53,
					inner sep=0pt,minimum size=1.5mm
				},
				endpointlabel/.style={
					font=\scriptsize,inner sep=.5pt
				},
				module/.style={
					font=\scriptsize,inner sep=.3pt
				},
				topblock/.style={
					rounded corners=2.4pt,line width=.68pt,
					minimum height=7.7mm,inner xsep=3.2pt,
					inner ysep=1.6pt,align=center
				},
				topcore/.style={
					topblock,draw=blue!54!black,fill=blue!9
				},
				topjoin/.style={
					topblock,draw=orange!70!black,fill=orange!10
				},
				topaux/.style={
					topblock,draw=black!42,fill=black!4
				},
				softcore/.style={
					rounded corners=3.4pt,fill=blue!4,draw=blue!22
				},
				softjoin/.style={
					rounded corners=3.4pt,fill=orange!5,draw=orange!25
				},
				softaux/.style={
					rounded corners=3.4pt,fill=black!3,draw=black!18
				},
				alignmark/.style={
					draw=black!28,densely dotted,line width=.55pt
				}
				]
				
				\node[
				font=\footnotesize\bfseries,
				anchor=west,text=black!70
				] at (0,2.52)
				{Decomposition of the color word $f$};
				
				\node[topaux,minimum width=1.55cm]
				(Wpre) at (.95,1.88) {$f_{\mathrm{pre}}$};
				
				\node[topcore,minimum width=1.52cm]
				(Wf1) at (2.95,1.88) {$f_1$};
				
				\node[topjoin,minimum width=1.44cm]
				(Wg1) at (4.90,1.88) {$g_1$};
				
				\node[topcore,minimum width=1.52cm]
				(Wf2) at (6.85,1.88) {$f_2$};
				
				\node[topjoin,minimum width=1.44cm]
				(Wg2) at (8.80,1.88) {$g_2$};
				
				\node[font=\large,text=black!65]
				at (10.65,1.88) {$\cdots$};
				
				\node[topjoin,minimum width=1.80cm]
				(Wglast) at (12.80,1.88) {$g_{q-1}$};
				
				\node[topcore,minimum width=1.52cm]
				(Wflast) at (15.15,1.88) {$f_q$};
				
				\draw[softaux]
				(0,-.30) rectangle (1.90,.30);
				
				\draw[softcore]
				(1.90,-.30) rectangle (4.00,.30);
				
				\draw[softjoin]
				(4.00,-.30) rectangle (5.80,.30);
				
				\draw[softcore]
				(5.80,-.30) rectangle (7.90,.30);
				
				\draw[softjoin]
				(7.90,-.30) rectangle (9.70,.30);
				
				\draw[softjoin]
				(11.60,-.30) rectangle (14.00,.30);
				
				\draw[softcore]
				(14.00,-.30) rectangle (16.30,.30);
				
				\node[
				font=\footnotesize\bfseries,
				anchor=west,text=black!70
				] at (0,.65) {Realizing path};
				
				\draw[auxline]
				(0,0)--(.41,0)--(.65,0);
				
				\draw[auxline]
				(1.23,0)--(1.50,0)--(1.90,0);
				
				\node[auxvertex] at (.41,0) {};
				\node[auxvertex] at (1.50,0) {};
				
				\node[font=\scriptsize,text=black!65]
				at (.94,0) {$\cdots$};
				
				\draw[coreline]
				(1.90,0)--(2.50,0)--(2.63,0);
				
				\draw[coreline]
				(3.27,0)--(3.41,0)--(4.00,0);
				
				\node[corevertex] at (2.50,0) {};
				\node[corevertex] at (3.41,0) {};
				
				\node[font=\scriptsize,text=blue!71!black]
				at (2.95,0) {$\cdots$};
				
				\draw[joinline]
				(4.00,0)--(4.60,0)--(5.20,0)--(5.80,0);
				
				\node[joinvertex] at (4.60,0) {};
				\node[joinvertex] at (5.20,0) {};
				
				\draw[coreline]
				(5.80,0)--(6.40,0)--(6.53,0);
				
				\draw[coreline]
				(7.17,0)--(7.31,0)--(7.90,0);
				
				\node[corevertex] at (6.40,0) {};
				\node[corevertex] at (7.31,0) {};
				
				\node[font=\scriptsize,text=blue!71!black]
				at (6.85,0) {$\cdots$};
				
				\draw[joinline]
				(7.90,0)--(8.50,0)--(9.10,0)--(9.70,0);
				
				\node[joinvertex] at (8.50,0) {};
				\node[joinvertex] at (9.10,0) {};
				
				\draw[auxline]
				(9.70,0)--(10.02,0);
				
				\draw[auxline]
				(11.27,0)--(11.60,0);
				
				\node[font=\scriptsize,text=black!65]
				at (10.65,0) {$\cdots$};
				
				\draw[joinline]
				(11.60,0)--(12.40,0)--(13.20,0)--(14.00,0);
				
				\node[joinvertex] at (12.40,0) {};
				\node[joinvertex] at (13.20,0) {};
				
				\draw[coreline]
				(14.00,0)--(14.62,0)--(14.76,0);
				
				\draw[coreline]
				(15.54,0)--(15.69,0)--(16.30,0);
				
				\node[corevertex] at (14.62,0) {};
				\node[corevertex] at (15.69,0) {};
				
				\node[font=\scriptsize,text=blue!71!black]
				at (15.15,0) {$\cdots$};
				
				\foreach \xp in {
					0,1.90,4.00,5.80,7.90,
					9.70,11.60,14.00,16.30
				}{
					\node[endvertex] at (\xp,0) {};
				}
				
				\node[endpointlabel,left=5pt]
				at (0,0) {$x$};
				
				\node[endpointlabel,above=4.3pt]
				at (1.90,0) {$u_1$};
				
				\node[endpointlabel,above=4.3pt]
				at (4.00,0) {$v_1$};
				
				\node[endpointlabel,above=4.3pt]
				at (5.80,0) {$u_2$};
				
				\node[endpointlabel,above=4.3pt]
				at (7.90,0) {$v_2$};
				
				\node[endpointlabel,above=4.3pt]
				at (9.70,0) {$u_3$};
				
				\node[endpointlabel,above=4.3pt]
				at (11.60,0) {$v_{q-1}$};
				
				\node[endpointlabel,above=4.3pt]
				at (14.00,0) {$u_q$};
				
				\node[endpointlabel,right=5pt]
				at (16.30,0) {$v_q$};
				
				\node[
				endpointlabel,text=orange!84!black,below=4.8pt
				] at (4.60,0) {$r_1$};
				
				\node[
				endpointlabel,text=orange!84!black,below=4.8pt
				] at (5.20,0) {$s_1$};
				
				\node[
				endpointlabel,text=orange!84!black,below=4.8pt
				] at (8.50,0) {$r_2$};
				
				\node[
				endpointlabel,text=orange!84!black,below=4.8pt
				] at (9.10,0) {$s_2$};
				
				\node[
				endpointlabel,text=orange!84!black,below=4.8pt
				] at (12.40,0) {$r_{q-1}$};
				
				\node[
				endpointlabel,text=orange!84!black,below=4.8pt
				] at (13.20,0) {$s_{q-1}$};
				
				\node[module,text=black!60]
				at (.95,-.82) {$Q_{\mathrm{pre}}$};
				
				\node[module,text=blue!71!black]
				at (2.95,-.82) {$P_1$};
				
				\node[module,text=orange!84!black]
				at (4.90,-.82) {$Q_1$};
				
				\node[module,text=blue!71!black]
				at (6.85,-.82) {$P_2$};
				
				\node[module,text=orange!84!black]
				at (8.80,-.82) {$Q_2$};
				
				\node[module,text=black!60]
				at (10.65,-.82) {$\cdots$};
				
				\node[module,text=orange!84!black]
				at (12.80,-.82) {$Q_{q-1}$};
				
				\node[module,text=blue!71!black]
				at (15.15,-.82) {$P_q$};
				
				\foreach \w/\xc in {
					Wpre/.95,
					Wf1/2.95,
					Wg1/4.90,
					Wf2/6.85,
					Wg2/8.80,
					Wglast/12.80,
					Wflast/15.15
				}{
					\draw[alignmark]
					(\w.south)--(\xc,.85);
				}
				
			\end{tikzpicture}%
		}
		
		\caption{
			Realization of the color word decomposition
			$f=f_{\mathrm{pre}}f_1g_1f_2g_2\cdots g_{q-1}f_q$.
			Each blue path $P_i$ joins $u_i\in W_1$ to
			$v_i\in W_K$ and realizes $f_i$.
			Each orange connector $Q_i=v_i r_i s_i u_{i+1}$
			has three edges, its two internal vertices
			lie in $Z$, and it realizes $g_i$.
			The gray prefix $Q_{\mathrm{pre}}$ realizes
			$f_{\mathrm{pre}}$.
			Ellipses indicate omitted internal vertices
			or intermediate blocks.
			The figure is schematic for $q\ge4$;
			when $q<4$, the unnecessary blocks are omitted,
			and when $b=0$, the prefix is trivial.
		}
		\label{fig:path-word-assembly}
	\end{figure}

	Concatenating $Q_{\mathrm{pre}},P_1,\ldots,P_q$ in this order, with $Q_i$ joining $P_i$ to $P_{i+1}$ for every $i\in[q-1]$, gives a simple path realizing $f$ by~\eqref{eq:path-word-decomposition}. It has $qK+2(q-1)+b=t+1$ vertices by~\eqref{eq:path-length-decomposition}, and hence exactly $t$ edges. Since $W,t,f$ were arbitrary and the argument uses only the fixed property $(\mathsf E_k)$ of the graph system $\{R_i:i\in[n]\}$, the conclusion holds simultaneously for all eligible choices of $W,t,f$.
\end{proof}
\subsection{Completion of the proof}
\label{subsec:universal-completion}
\begin{proof}[Proof of Theorem~\ref{thm:universal}]
	Fix $0<\alpha<1/2$, and let $\eta,M,s,a_0,t_0$ be as defined in Lemma~\ref{lem:universal-absorber}. Set
	\[
	\beta=\frac{\alpha}{2},\qquad
	\nu=1-\frac{\alpha}{100},\qquad
	\varepsilon=\frac{\eta}{4}.
	\]
	Let $\theta_{\mathrm{abs}}$ and $\theta_{\mathrm{path}}$ be the constants supplied by Lemmas~\ref{lem:universal-absorber} and~\ref{lem:universal-path}, respectively, where the latter is applied with parameters $\beta,\varepsilon,\nu$. Choose a fixed $\theta>0$ such that $\theta<\min\{\theta_{\mathrm{abs}},\theta_{\mathrm{path}},1/2\}$, and put $k=\lceil\theta n\rceil$.

	Let $C=C(\alpha)>0$ be chosen according to Lemma~\ref{lem:universal-E} for the fixed $\theta$. Then the random graph system $\mathcal R=\{R_i:i\in[n]\}$ satisfies property~\ref{prop:universal-E} w.h.p. Condition on this event, and let $\mathcal H=\{H_i:i\in[n]\}$, where $H_i=G_i\cup R_i$ for each $i\in[n]$. We show that $\mathcal H$ is Hamilton-universal.

	Let $f:[n]\to[n]$ be arbitrary, and define its prefix $\chi:[t_0]\to[n]$ by $\chi(j)=f(j)$ for every $j\in[t_0]$. Applying Lemma~\ref{lem:universal-absorber} to $\chi$, we obtain a set $A\subseteq V$ with $|A|=a_0$ satisfying the stated absorbing property. Put $W=V\setminus A$ and $N=|W|=n-a_0$. By~\eqref{eq:absorber-parameter-bounds}, we have $N\ge\nu n$. Moreover, for every $c\in[n]$,
	\[
	\delta(G_c[W])
	\ge\delta(G_c)-|A|
	\ge\alpha n-a_0
	\ge\frac{\alpha}{2}N
	=\beta N.
	\]
	
	The remaining color word has length $t=n-t_0=N-s+1$. Since $s=\lfloor\eta n\rfloor$ and $\varepsilon=\eta/4$, for sufficiently large $n$ we have $s-1\ge\eta n-2\ge\varepsilon N$, and hence $t\le(1-\varepsilon)N$. Define the suffix $\psi:[t]\to[n]$ by $\psi(j)=f(t_0+j)$ for every $j\in[t]$. Thus, Lemma~\ref{lem:universal-path} applies to $W$ and $\psi$, yielding a simple $t$-edge path $Q$ in $W$ realizing $\psi$. Let $y$ and $x$ be its initial and terminal vertices, respectively, and set
	\[
	U=(W\setminus V(Q))\cup\{x,y\}.
	\]
	Since $|V(Q)|=t+1=N-s+2$, we have $|U|=s$. By the absorbing property of $A$, there exists a simple $x$-$y$ path $P$ realizing $\chi$ with $V(P)=A\cup U$.
	By construction, $V(P)\cap V(Q)=\{x,y\}$ and $V(P)\cup V(Q)=V$, so $P\cup Q$ forms a Hamilton cycle. Traversing $P$ from $x$ to $y$ and then $Q$ from $y$ to $x$ realizes the prescribed pattern $f$, as the two paths realize $\chi$ and $\psi$ in the required order. Since this argument holds for every $f:[n]\to[n]$ under property~\ref{prop:universal-E}, the perturbed graph system $\mathcal H$ is Hamilton-universal w.h.p.
\end{proof}
The preceding proof also yields Theorem~\ref{cor:shared-universal}, since the argument in the proof of Lemma~\ref{lem:universal-E} does not require independence across colors, and hence property~\ref{prop:universal-E} holds w.h.p.\ even when $R_1=\cdots=R_n=R$, where $R\sim G(n,C/n)$.
    \section*{AI declaration}
    The authors independently proposed the perturbation models studied in this paper and developed the main ideas underlying the proofs. During the preparation of this work, the authors used GPT-6 to discuss and refine proof strategies, improve the counting results, and polish the exposition and language of the manuscript. The authors' original approach to proving the counting results was based on the method in~\cite{BradshawHalaszStacho}. GPT-6 also assisted in adapting the rainbow DFS algorithm of Aigner-Horev and Hefetz~\cite{AH_2021}, originally developed for edge-colored graphs, to the setting of randomly perturbed graph systems. The authors have checked all statements, proofs, and references and take full responsibility for the content of this paper.
	\bibliographystyle{siamplain}
	\bibliography{Rainbow_HC}
	
\end{document}